\documentclass[12pt, reqno]{amsart}
\usepackage{amsmath, amstext, amsbsy, amssymb, amscd}
\usepackage[mathscr]{eucal}

  \usepackage[a4paper, margin=2.5cm]{geometry}

 \usepackage{xypic}

 \usepackage{times}
\usepackage[all]{xy}
  \usepackage{amsmath, amsthm, amsfonts,extarrows}
\usepackage{mathtools,leftidx}
\usepackage{dsfont}
\usepackage{bm}
\usepackage{tikz}
\usetikzlibrary{arrows,backgrounds,shadows,decorations.markings,matrix}
\renewcommand\appendix{\setcounter{secnumdepth}{-2}}

\usepackage{hyperref}

\usepackage[toc,page]{appendix}
\renewcommand{\appendixpagename}{\Large\bfseries{Appendix}}

\renewcommand{\baselinestretch}{1.25}  

\newcommand {\comment}[1]{{\marginpar{*}\scriptsize{\bf Comments:}\scriptsize{\ #1 \ }}}

\newtheorem{theorem}{Theorem}[section]
\newtheorem{lemma}[theorem]{Lemma}

\theoremstyle{definition}
\newtheorem{definition}[theorem]{Definition}
\newtheorem{example}[theorem]{Example}

\newtheorem{proposition}[theorem]{Proposition}
\newtheorem{corollary}[theorem]{Corollary}

\theoremstyle{remark}
\newtheorem{remark}[theorem]{Remark}

\numberwithin{equation}{section}

\newcommand{\hp}{\mathrm{HP}}

  \newcommand{\cF}{{\mathcal F}}
  \newcommand{\cE}{{\mathcal E}}
   \newcommand{\cN}{{\mathcal N}}
  \newcommand{\cU}{{\mathcal U}}
   \newcommand{\cV}{{\mathcal V}}
    \newcommand{\cW}{{\mathcal W}}
  \newcommand{\cG}{{\mathcal G }}
  \newcommand{\cC}{{\mathcal C }}
\newcommand{\cT}{{\mathcal T }}
 \newcommand{\ccR}{{\mathcal R}}
\newcommand{\XX}{{\mathfrak X}}
\newcommand{\hh}{\mathrm{HH}}
  \newcommand{\C}{{\mathbb C}}
  \newcommand{\R}{{\mathbb R}}
  \newcommand{\Z}{{\mathbb Z}}
  \newcommand{\Q}{{\mathbb Q}}
  \newcommand{\N}{{\mathbb  N}}
\renewcommand{\S}{{\mathcal S}}
  \newcommand{\Ch}{{\mathrm{Ch}}}
  \newcommand{\Td}{{\mathrm{Td}}}
\newcommand{\rig}{{\mathrm{rig}}}
\newcommand{\id}{\mathsf{id}}
\newcommand{\W}{\overline{\mathscr{W}}}
 \renewcommand{\cL}{\mathcal L}
\newcommand{\fix}{\mathrm{Fix}}
\newcommand{\ho}{\mathsf{H}}
  \newcommand{\<}{\langle}
  \renewcommand{\>}{\rangle}
\newcommand{\lr}[1]{\left(#1\right)}
 \newcommand{\p}{\partial}
\newcommand{\df}{\mathsf{d}}
  \newcommand{\T}{{\mathfrak T}}
\newcommand{\f}[2]{\frac{#1}{#2}}
    \newcommand{\disp}{\displaystyle}
\newcommand{\M}[2]{\overline{\mathcal{M}}_{#1, #2}}
\newcommand{\wt}{\mathsf{wt}}
\newcommand{\ad}{\mathsf{ad}}
  \newcommand{\nin}{\noindent}
\newcommand{\K}{\mathbf{K}}
\newcommand{\e}{\mathsf{e}}
\newcommand{\ha}{\alpha}
\newcommand{\hb}{\beta}
\newcommand{\ainfty}{$\mathsf{A_\infty}$-}
\renewcommand{\hom}{\mathrm{Hom}}
  \def\cancel#1#2{\ooalign{$\hfil#1\mkern1mu/\hfil$\crcr$#1#2$}}
\def\Dirac{\mathpalette\cancel D}
\def\dirac{\mathpalette\cancel\partial}
\newcommand{\linfty}{$\mathsf{L_\infty}$-}
\newcommand{\jac}{\mathrm{Jac}}
\newcommand{\abs}[1]{\lvert#1\rvert}
\newcommand{\pd}[2]{\frac{\partial#1}{\partial#2}}
\newcommand{\ks}{\mathsf{KS}}
\newcommand{\blankbox}[2]{%
  \parbox{\columnwidth}{\centering
    \setlength{\fboxsep}{0pt}%
    \fbox{\raisebox{0pt}[#2]{\hspace{#1}}}%
  }%
}

\begin{document}

\title{orbifold Landau-Ginzburg mirror symmetry for $x^p+y^q$}



  \author[Weiqiang He, Si Li]{Weiqiang He, Si Li}

\maketitle

\begin{abstract}
 The Landau--Ginzburg/Landau--Ginzburg closed string mirror symmetry predicts the equivalence of FJRW theory for invertible singularities $W$ with the maximal diagonal symmetry $G_W$ and the Saito-Givenral theory of $W^T$. In this paper we study a matrix factorization version of orbifold Landau-Ginzburg mirror symmetry for the plane curve
singularities $W=x^p+y^q$, $p,q\geq 2$, and every admissible diagonal
symmetry group $G\subset G_W$. The $A$-model we study here is the Polishchuk--Vaintrob theory, constructed via matrix factorization and conjecturally equivalent to FJRW theory. The $B$-model is constructed from the noncommutative unfolding
of the dual orbifold. We identify this $B$-model with Tu's categorical
Saito theory and establish genus-zero mirror symmetry through WDVV
reconstruction and explicit computations of four-point invariants
involving broad and twisted sectors. We further prove generic
semisimplicity, which yields the all-genus correspondence by
Givental--Teleman reconstruction.
\end{abstract}

\tableofcontents
\section{Introduction}

Landau--Ginzburg  mirror symmetry predicts an equivalence between the closed string theory of the
$A$-model of a pair $(W,G)$ and the $B$-model of its dual pair
$(W^T,G^T)$. For an invertible polynomial $W$, the duality is given by
the Berglund--H\"ubsch--Henningson construction \cite{BH,BHe}, and the corresponding isomorphism of
state spaces was established by 
Krawitz \cite{Krawitz}.

The first mathematical construction of closed string theory of Landau–Ginzburg A-model for general $(W, G)$ was introduced by Fan, Jarvis and Ruan \cite{FJR} based on an earlier idea of Witten [33], which is known as FJRW theories. Besides that, there are two purely algebraic construction introduced by Polishchuk-Vaintrob\cite{PV2} and Kiem-Li\cite{KL}. Conjecturally the three theories are isomorphic, this conjecture
has been verified only in some special cases (see \cite{CLL, PV2, HPVS}). On the other hand, when $G^T$ are trivial,  the corresponding Landau-Ginzburg B-model are constructed on the  unfolding of $W^T$ using Saito’s theory of primitive forms \cite{Saito} and Givental’s quantization procedure \cite{Givental}. However, for $G^T$ are  nontrivial, the mirror $B$-model has nontrivial twisted sectors, whose deformations go beyond the ordinary unfolding of the polynomial. There are two approaches to overcome this difficulty, one is using the noncommutative geometry\cite{Tu2, HLL2}, the  other one is using crepant resolution\cite{LW, BR}. Recently, C\u ald\u araru-Tu introduce a categorical construction of Landau–Ginzburg B-model for general $(W^T, G^T)$ in \cite{CT}.

A general all-genus Landau--Ginzburg mirror theorem was
established by He-Li-Shen-Webb~\cite{HLSW}, identifying the
FJRW theory of $(W,G_W)$ with the Saito--Givental theory of $W^T$
for invertible polynomials with no variable of weight $1/2$. Subsequently,  He-Polishchuk-Shen-Vaintrob~\cite{HPVS}
established the corresponding mirror theorem for the Polishchuk--Vaintrob theory without the $1/2$-weight restriction. The above mirror theorems are for $G=G_W$ the maximal symmetry group, which corresponds to $G^T$ trivial in the B-model. The introduction in \cite{HPVS} contains a complete review of the continuous progress and excellent works obtained in the case $G=G_W$ before the general proof. 

In this paper, we explore orbifold B-model cases when $G^T$ are non-trivial. We prove orbifold Landau--Ginzburg mirror symmetry for
the plane curve singularities
\[
    W=x^p+y^q, \qquad p,q\geq 2,
\]
and every admissible diagonal symmetry group $G$. Here admissibility
means $\langle J_W\rangle\subseteq G\subseteq G_W$, where $G_W$ is
the maximal diagonal symmetry group and
$J_W=(e^{2\pi i/p},e^{2\pi i/q})$. In this case $W^T=W$, and the dual
group is cyclic. More precisely, for some $m\mid\gcd(p,q)$, we have
\[
    p=mw_1,\qquad q=mw_2,\qquad
    G^T=\langle(\zeta_m,\zeta_m^{-1})\rangle,
    \qquad \zeta_m=e^{2\pi i/m}.
\]

We use the Polishchuk--Vaintrob theory \cite{PV2} on the $A$-side.
On the $B$-side, we study the miniversal noncommutative unfolding of
the curved crossed-product algebra
$\mathbb{C}[x,y]_W[G^T]$, following \cite{HLL2}. Its Gauss--Manin--Getzler connection and higher residue pairing, together
with a choice of good basis, determine a noncommutative primitive form
and genus-zero invariants. We also identify this construction with
Tu's categorical Saito theory \cite{Tu2}.

Our main result is the following (Theorem~\ref{main thm}).

\begin{theorem}
Let $W=x^p+y^q$ and let $G$ be an admissible diagonal symmetry group.
For the good basis in Proposition~\ref{canonical basis}, the normalized mirror map
$\Phi:\mathscr{H}_{W,G}\longrightarrow \mathscr{H}_{W,G^T}$ of Lemma~\ref{mirror map} satisfies
\[
    \big\langle\alpha_1,\ldots,\alpha_n\big\rangle^A
    =(-1)^{n-1}
    \big\langle\Phi(\alpha_1),\ldots,\Phi(\alpha_n)\big\rangle^B
\]
for every $n\geq 3$ and $\alpha_1,\ldots,\alpha_n\in \mathscr{H}_{W,G}$.
\end{theorem}

We illustrate the main steps for the proof. We first identify the Frobenius algebra structures. Using WDVV reconstruction, selection rules, and an
embedding property, we reduce the remaining comparison to the known
mirror theorem for the maximal group and two families of four-point
invariants. These invariants involve broad sectors on the $A$-side and twisted
sectors on the $B$-side. We compute them explicitly using Koszul
matrix factorizations and homological perturbation, respectively. 

In the appendix (Theorem \ref{semisimple theorem}), we prove that the associated Frobenius manifolds are
generically semisimple. Together with the genus-zero comparison,
Givental--Teleman reconstruction \cite{Teleman} for these homogeneous
theories yields the corresponding all-genus mirror symmetry, with
the higher genus B- model theory obtained by applying Givental’s quantization procedure on categorical Satio theory \cite{Givental}.

Besides our work, J.Tu \cite{Tu2} verifies the orbifold LG mirror conjecture for $(W=x_1^5+x_2^5+\cdots+x_5^5, \<J_W\>)$ in the marginal deformation direction. 
\subsection*{AI disclosure} This collaboration began in 2019, and all main results and their
proofs were completed in 2025. The use of AI in this work was limited to literature searches
and the preparation of the introduction. 

\subsection*{Acknowledgements.}
W. H. would like to thank Jeremy Gu$\acute{e}$r$\acute{e}$, Yefeng Shen and Arkardy Vaintrob for many helpful discussions,  Junwu Tu for his patient explanation for categorical Saito's theory, especially thank Alexander Polishchuk for his idea for calculating specific Polishchuk-Vaintrob invariants in Section \ref{inhomogenous cal}. W.H. and S.L. would like to thank Yifan Li for his contribution in the early stage of this work.  W. H. is supported by National Key Research and Development Program of China
(2023YFA1009802) and NSFC No.2422104. S.~L. is supported by NSFC No.12571068.

\section{Preliminaries}

\subsection{Mirror construction}

Let $W:\C^N\to\C$ be a weighted-homogeneous polynomial of weights
$q_1,\ldots,q_N$, so that
\[
W(\lambda^{q_1}x_1,\ldots,\lambda^{q_N}x_N)
=\lambda W(x_1,\ldots,x_N).
\]
We call $W$ \textit{invertible} if it has an isolated critical point at
the origin and consists of $N$ monomials with an invertible exponent
matrix. Its maximal diagonal symmetry group is
\[
G_W=\{(\lambda_1,\ldots,\lambda_N)\in(\C^\times)^N
\mid W(\lambda_1x_1,\ldots,\lambda_Nx_N)=W(x_1,\ldots,x_N)\}.
\]
This group contains the exponential grading element
$J_W=(e^{2\pi i q_1},\ldots,e^{2\pi i q_N})$.
A subgroup $G\subseteq G_W$ is called \textit{admissible} if it contains
$J_W$, and \textit{Calabi--Yau} if $G\subseteq SL(N,\C)$.

Suppose $W$ is an invertible polynomial
$$
W=\sum_{i=1}^{N}\prod_{j=1}^{N}x_j^{a_{ij}}.
$$
Berglund-H\"{u}bsch \cite{BH} propose the mirror construction of invertible polynomials 
$$
W=\sum_{i=1}^{N}\prod_{j=1}^{N}x_j^{a_{ij}}.
$$
determined by the \emph{exponent matrix}
\begin{equation}  \label{eq:exp-matrix}
E_W=(a_{ij}).
\end{equation}
The mirror partner of $W$  is the \emph{dual polynomial}
\begin{equation}
 \label{eq:dual_poly}
W^T:=\sum_{i=1}^n\prod_{j=1}^nx_j^{a_{ji}}
\end{equation}
with the transposed exponent matrix $E_{W^T}=E_W^T$.

Later Berglund and Henningson~\cite{BHe} extended this mirro construction to include admissible groups of symmetries $G$.
Notice that $G_W$ and $G$ are finite Abelian groups, the element in $G$ is of the form
\[g=(e^{2\Theta_1 \pi \sqrt{-1}}, e^{2\Theta_2 \pi \sqrt{-1}}, \ldots, e^{2\Theta_N \pi \sqrt{-1}}), \quad \Theta_i\in \Q\cap [0, 1).\]
We define $\Theta:G\rightarrow \Q^N$ as
\[\Theta(g):=(\Theta_1, \Theta_2, \ldots, \Theta_N).\]
The the mirror part $G^T$ of $G$ is defined as
\begin{equation}\label{def:G^T}
	G^T:=\{h\in G_{W^T}|\Theta(h)\cdot E_W\cdot \Theta(g)^T\in\Z, \, \text{for any } g\in G\}
\end{equation}

\begin{lemma}\label{G mirror}
\begin{enumerate}
\item $(G^T)^T=G$.
	\item If $G_1\subseteq G_2$, then $G_2^T\subseteq G_1^T$.
	\item $G$ is admissible if and only if $G^T$ is Calabi-Yau.
\end{enumerate}
	\end{lemma}
	\begin{proof}
		The first two statements are easily to seen from the definition of $G^T$ \eqref{def:G^T}. The last statement is by the fact $\Theta(J_W)=(q_1, \ldots, q_N)=(1, 1, \ldots, 1)\cdot (E_W^T)^{-1}$.
	\end{proof}
\begin{example}\label{main example}
	In this paper, we mainly consider the case that $W=x^{mw_1}+y^{mw_2}$, $m, w_1, w_2\in \Z_+$, $G=\<J_W, (e^{2\pi i\over w_1}, 1), (1, e^{2\pi i\over w_2})\>$. Then we have $W^T=x^{mw_1}+y^{mw_2}=W$, and $G^T=\<(e^{2\pi i\over m}, e^{-{2\pi i\over m}})\>=\Z_m$.
	
	Notice that, for $W$ is of Fermat type with two variables, all admissible groups $G$ is of the above form. In fact, by Lemma \ref{G mirror}, if $G$ is admissible, then $G^T$ is a finite abelian subgroup of $SL(2, \C)$, which means that $G^T=\Z_m$ for some $m\in \Z_+$.
	\end{example}
	
	\subsection{Mirror symmetry on state space}Recall that $G\subset (\mathbb{C}^{\times})^N$, which naturally acts on $V=\C^N$. For a polynomial $W=W(x_1, \ldots, x_N)$, its Jacobi ring is defined as
	\[Jac(W):=\C[x_1, \ldots, x_N]/\<\partial_{x_1}W, \ldots, \partial_{x_N}W\>\] 
 The state space $\mathscr{H}_{W, G}$ of LG model $(W,G)$ is a vector space defined as
 \begin{equation}\label{def:state space}
 	 \mathscr{H}_{W, G}:=\bigoplus_{g\in G}(Jac(W_g)\Omega_g)^G.
 \end{equation}
  where $W_g$ is the restriction of $W$ on the fix locus $V_g$ of $g\in G$, $\Omega_{g}$ is the volume form of the fix locus.
  
   \textbf{Notation:} Denote $\mathscr{H}_{g}$ as the summand $(Jac(W_g)\Omega_g)^G$ in $\mathscr{H}_{W, G}$. Following \cite{Krawitz}, we use $\omega|\Theta(g)\>$ to denote an element in $\mathscr{H}_{g}$, where $\omega\in Jac(W_g)\Omega_g$.

  \subsubsection{Mirror map}
 In \cite{Krawitz}, Krawitz prove that, for arbitrary invertible polynomials $W$ and admissible groups $G$, there is an isomorphism of state spaces 
 \[\mathscr{H}_{W, G}\simeq \mathscr{H}_{W^T, G^T}\]

No we consider the case $W=x^{mw_1}+y^{mw_2}$, $G=\<J_W, (e^{2\pi i\over w_1}, 1), (1, e^{2\pi i\over w_2})\>$. We define a set $\mathscr{I}$ by
$$\mathscr{I}=\{(k_1,k_2.c)\in \Z^3|0\leq k_i\leq w_i-1, 0\leq c\leq m-1, (k_i, c)\neq (w_i-1, m-1), \text{for }i=1,2\}.$$
 Then by \eqref{def:state space}, 
	\[\mathscr{H}_{W, G}=\mathscr{H}_{e}\bigoplus \mathscr{H}_{g\neq e},\]
	where $\mathscr{H}_{e}=\bigoplus_{1\leq a\leq m-1}\C\cdot x^{w_1a-1}y^{w_2(m-a)-1}dxdy|(0, 0)\>$, \\$\mathscr{H}_{g\neq e}=\oplus_{g\neq e}\mathscr{H}_{g}=\bigoplus_{(k_1, k_2, c)\in \mathscr{I}}\C \cdot1|(\frac{k_1m+c+1}{mw_1}, \frac{k_2m+c+1}{mw_2})\>$.
	
	On the other hand, \[\mathscr{H}_{W^T, G^T}=\mathscr{H}^\prime_{e}\bigoplus \mathscr{H}_{g\neq e}^\prime,\]\\ where 
	$\mathscr{H}_{e}^\prime=\bigoplus_{(k_1, k_2, c)\in \mathscr{I}}\C\cdot x^{k_1m+c}y^{k_2m+c}dxdy|(0, 0)\>$, $\mathscr{H}_{g\neq e}^\prime=\bigoplus_{1\leq a\leq  m-1}\C \cdot1|(\frac{a}{m}, \frac{m-a}{m})\>$.
	
	Notice that 
	\[\dim \mathscr{H}_{e}=\dim\mathscr{H}_{g\neq e}^\prime=m-1,\quad \dim \mathscr{H}_{g\neq e}=\dim\mathscr{H}_{e}^\prime=mw_1w_2-w_1-w_2+1.\] 
	The following lemma is a special case of \cite[Theorem 3.6]{Krawitz} and its proof is straightforward.
	\begin{lemma}\label{mirror map}
		Define the mirror map 
	\[\Phi: \mathscr{H}_{W, G}\rightarrow \mathscr{H}_{W^T, G^T}\] as
		\begin{align*}
			&\Phi(x^{aw_1-1}y^{(m-a)w_2-1}dxdy|(0,0)\>)=\frac{(\exp\frac{a\pi\sqrt{-1}}{m}+1)(\exp\frac{(m-a)\pi\sqrt{-1}}{m}+1)}{m^2w_1w_2}\cdot 1|(\frac{a}{m}, \frac{m-a}{m})\>,\\
			&\Phi(1|(\frac{k_1m+l+1}{mw_1}, \frac{k_2m+l+1}{mw_2})\>)=x^{k_1m+l}y^{k_2m+l}dxdy|(0, 0)\>.
		\end{align*}
		Then $\Phi$ is a isomorphism.
		\end{lemma}
	
	\begin{remark}
		The mirror map $\Phi$ is slightly different from that in \cite{Krawitz} by an additional scaling $\frac{(\exp\frac{a\pi\sqrt{-1}}{m}+1)(\exp\frac{(m-a)\pi\sqrt{-1}}{m}+1)}{m^2w_1w_2}$. 
	\end{remark}

\subsection{Matrix factorization}
 Let $X$ be a stack,  and $W$ be a function on $X$. A matrix factorization of potential $W$ on $X$ consists of a $\Z_2$-graded vector bundle $E=E_0\oplus E_1$ together with an odd degree homomorphisms $\delta$
   such that
   $$\delta^2=W\cdot id.$$
Matrix factorizations on $X$ with potential $W$ together with morphism between them forms a category, which is denoted by $MF(X, W)$.

Suppose $G$ is a finite group acting on $X$, and $L$, $E$ are $G$-equivariant, $W$ and $\delta_E$ are $G$-invariant. Then $(E, \delta)$ and the $G$-invariant homomorphism between them still form a category. It is called the category of G- equivariant matrix factorization, which we denote by $MF_G(X, W)$.
\subsubsection{Koszul natrix factorization}
 Let $W$ be a function on a stack $X$. $V$ be a vector bundle on $X$, and let $\alpha\in H^0(X, V)$, $\beta\in H^0(X, V^\vee)$ be a global section satisfying $\beta(\alpha)=W$.
 
 The Koszul matrix factorization $\{\alpha, \beta\}$ of $W$ consists of a $\mathbb{Z}_2$ graded vector bundle $E=E_0\oplus E_1$, where
 $$E_0=\bigoplus \bigwedge^{even}V, \quad E_1=\bigoplus \bigwedge^{odd}V,$$
 together with morphism $\delta:=\iota(\beta)+\alpha\wedge\cdot$.
 
\subsubsection{Hochschild homology}Analog to dg algebra , one can define Hochschild homology of dg category $MF_G(X, W)$. By \cite[Theorem 2.5.4]{PV1}(or \cite{Seg}), for $X=\mathbb{A}^N$, the Hochschild homology $\hh(MF_G(X, W))$ is isomorphic to the state space of $(W, G)$.
\begin{theorem}\label{Hochschild homology of mf}
	\[\hh_*(MF_G(\mathbb{A}^N, W))\simeq \bigoplus_{g\in G}(Jac(W_g)\Omega_g)^G.\]
	Especially, for $G=\{1\}$, 
	\[\hh_*(MF(\mathbb{A}^N, W))\simeq JacW\cdot\Omega.\]
\end{theorem}
Now we consider an action $g\in GL(N ,\C)$ on $\mathbb{A}^N$, such that $W$ is $g$-invariant. We have the following endofunctor
\begin{align*}
	g^*: MF(\mathbb{A}^N, W)&\rightarrow MF(\mathbb{A}^N, W)\\
	\overline{E}&\mapsto g^*(\overline{E})
\end{align*}
which induces a $g$-action on $\hh(MF(\mathbb{A}^N, W))\simeq JacW\cdot\Omega$.
 The following result is directly induced by the definition of Hochschild homology.
\begin{corollary}\label{action on Hoch}
	For arbitrary  $f(\mathbf{x})d\mathbf{x}\in JacW\cdot\Omega$,
	$g(f(\mathbf{x})d\mathbf{x})=f(g\cdot \mathbf{x})d(g\cdot \mathbf{x})$.
	\end{corollary}

\subsubsection{Chern character} By \cite{PV1}, one can define Chern character map $$\Ch: Obj(MF_G(\mathbb{A}^N, W))\rightarrow \hh(MF_G(\mathbb{A}^N, W)),$$
which can be calculated by explicit formula. In the following, we only need the formula in the case $G$ is trivial\cite[Equation (0.2)]{PV1}. 
\begin{proposition}\label{Chern character}
	For the matrix factorization  $\overline{E}=(E,\delta_E)$, 
	\begin{equation}
\label{super-trace}
\Ch(\overline{E})=\mathrm{str}(\partial_N\delta_E\cdots\partial_1\delta_E) \cdot dx_1dx_2\ldots dx_N \in Jac(W)\Omega.
\end{equation}
(here $\mathrm{str}$ denotes the supertrace of an endomorphism of a $\Z_2$-graded vector bundle).
\end{proposition}

For the case in Example \ref{main example}, one important observation is that the broad part of the state space is spanned by Chern character of some Koszul matrix factorizations. 

Set $\zeta_a=\exp(\frac{(1+2a)\pi\sqrt{-1}}{m})$, $0\leq a\leq m-1$. Note that $\zeta_a^m=-1$ for any $a$. Consider the following $G$-equivariant matrix factorization $E_a$ on $\C^2$ with potential $W=x^{mw_1}+y^{mw_2}$,
\begin{equation}\label{E mf}
E_{a}:=\{\delta_0, \delta_1\}=\{x^{(m-1)w_1}+\zeta_a x^{(m-2)w_1}y^{w_2}+\cdots +\zeta_a^{m-1}y^{(m-1)w_2}, x^{w_1}-\zeta_a y^{w_2}\}
\end{equation}
\begin{lemma}\label{state-Chern character}
	For $W=x^{mw_1}+y^{mw_2}$, $G=\<J_W, (e^{2\pi i\over k}, 1), (1, e^{2\pi i\over l})\>$, the broad sector $\mathscr{H}_{e}\subset \mathscr{H}_{W, G}$ is spanned by $\Ch(E_a)$, $0\leq a\leq m-1$.
Furthermore, we have
  \begin{equation}\label{sum vanishing}
    \sum_{0\leq a\leq m-1} \Ch(E_a)=0.
  \end{equation}
\end{lemma}
\begin{proof}
By \eqref{super-trace} , for $0\leq a\leq m-1$, the Chern character of $E_{a}$ is \begin{align}\label{ch}
  &\Ch(E_{a})=str(\partial_y\delta\circ\partial_x\delta)dxdy\nonumber\\
  &=-mw_1w_2(\zeta_a x^{{w_1}(m-1)-1}y^{{w_2}-1}+\zeta_a^2x^{{w_1}(m-2)-1}y^{2{w_2}-1}+\cdots +\zeta_a^{m-1}x^{{w_1}-1}y^{{w_2}(m-1)-1})dxdy.
\end{align}

 The first satement is by the Van der Monte formula,
$$\det\left(
       \begin{array}{cccc}
         \zeta_1 & \zeta_1^2 & \cdots & \zeta_1^{m-1} \\
         \zeta_2 & \zeta_2^2 & \cdots & \zeta_2^{m-1} \\
         \cdots& \cdots & \cdots & \cdots \\
         \zeta_{m-1} & \zeta_{m-1}^{2} & \cdots & \zeta_{m-1}^{2} \\
       \end{array}
     \right)=\prod_{0\leq a\leq m-1}\zeta_a\prod_{0\leq j<i\leq m-1}(\zeta_i-\zeta_j)\neq 0
$$
The second statement is by the following elementary equality,
\begin{equation}\label{average vanishing}
   \sum_{0\leq a\leq m-1}\exp(\frac{2ab\pi\sqrt{-1}}{m})=0, \quad \text{for }1\leq b\leq m-1.
\end{equation}
\end{proof}

\subsubsection{From Koszul matrix factorization to complex}
The following result is useful in the following argument (Proposition 1.6.3(ii) in \cite{PV2})
\begin{proposition}\label{mf-cpx}
  Assume $X$ is a FCDRP stack and $\{\alpha, \beta\}$ is a Koszul matrix factorization on $X$ with potential $f$, $i:X^\prime\hookrightarrow X$ is the embedding of the zero locus of $\beta$. If $\beta$ is regular and $f$ is not a zero divisor, then for any matrix factorization $P\in MF(X, -f)$, we have a quasi-isomorphism in $QMF(X, 0)$
  \begin{equation*}
    q:P\otimes \{\alpha, \beta\}\rightarrow i_*i^*P
  \end{equation*}
\end{proposition}
\begin{remark}
  One can see Definition 3.1 in \cite{PV3} for the definition of FCDRP stack. The only property we need for FCDRP stack is that the rigidifeid moduli space of $W$-spin curves $\S^{rig}$ and the total space of some tautological bundle $X$ on $\S^{rig}$ (See Section \ref{Pre:fmf}) is a FDCRP stack \cite{PV2}.
\end{remark}

\subsection{A model: Polishchuk-Vaintrob theory}
\subsubsection{Moduli space of spin curves and rigidification}

Fix a LG pair $(W, G)$, there is a fact in \cite{FJR, PV2} that one can find a Laurent polynomial $\widetilde{W}$, which is a quasi homogenous perturbation of $W$, and satisfies
$$G_{\widetilde{W}}=G.$$

It is easy to check that
\begin{lemma}\label{potential pertubation}
  For $(W, G)$ in Example \ref{main example}, we can take $\widetilde{W}=x^{mk}+y^{ml}+x^{mk+k}y^{-l}$.
\end{lemma}

  Assume $\widetilde{W}=W_1+\cdots+W_m$, where $W_i$ is a monomial. The moduli space $\W_{g,n,G}$ classifies all $\widetilde{W}$-spin curves
  $$(\cC; p_1, \ldots, p_n; \cL_1, \ldots, \cL_N; \phi_1, \ldots, \phi_r),$$
  Here $(\cC; p_1, \ldots, p_n)$ is an genus $g$ orbifold nodal curve with $n$ marked points. All points on $\cC$ are smooth except marked points and nodal points. $\cL_i$ are line bundles on the curve $\cC$, and
  \begin{equation}\label{W-spin iso}
  	\phi_j: W_j(\cL_1, \ldots, \cL_N)\xrightarrow{\sim} \omega_{\cC, log}:=\omega_{\cC}(p_1+\cdots+p_n)
  \end{equation}
  are isomorphism.

Note that $\cC$ is one dimensional, the local group $G_i$ of each marked point $p_i$ is a cyclic group, denote $\zeta_i$ its generator.
  The moduli space $\W_{g, n}$ have the following decomposition
  $$\W_{g, n, G}=\bigsqcup_{\gamma_i\in G}\W_{g, n, G}(\gamma_1, \cdots, \gamma_n)$$
  where $\gamma_i$ is the orbifold action of $\zeta_i$ on the fiber $\cL_1\oplus\cdots\oplus \cL_N|_{p_i}$.

A rigidification of a $\widetilde{W}$-spin structure on an orbicurve $\C$ at a marked point $p_i$ is a trivialization of $\cL_j|_{p_i}$, $1\leq i \leq N$ at $p_i$ compatible with the canonical trivialization of $\omega_{\cC}(p_1+\cdots+p_n)$. The moduli space of rigidified $\widetilde{W}$-structure is denoted by $\W^{rig}_{g,n,G}$

\begin{remark}
  In \cite{PV2}, Polishchuk-Vaintrob mainly consider the moduli space of $\Gamma$-spin curve, which is isomorphic to $\W_{g,n,G}$ by \cite[Proposition 3.2.2]{PV2}. The same result holds for the rigidified $\Gamma$-spin curve.
\end{remark}

\subsubsection{Fundamental matrix factorization}\label{Pre:fmf}
Let $\S^{rig}$ be the moduli space $\W^{rig}_{g, n, G}(\overline{\gamma})$, we define:
  $$\mathbb{A}^{\overline{\gamma}}:=\bigoplus_{i=1}^n \mathbb{A}^{\gamma_i}, \quad W_{\overline{\gamma}}:=\sum_{i=1}^n W_{\gamma_i}.$$

  Consider the universal curve $\pi: \mathscr{C}\rightarrow \S^{rig}$ with marked section $\Sigma_i$, and the universal bundle $\mathscr{L}_j$ on $\mathscr{C}$. Fix a point $s\in \S^{rig}$,  the fiber of $\mathscr{L}_j$ on each $\cC=\mathscr{C}_s$ is $\cL_j$. 
  The rigidification corresponding to $s$ is a tivialization of $L_j$ on each broad marked point $p_i$. So we have a restriction map
  $$H^0(\cC, \cL_j)\rightarrow \cL_j|_{p_i}\simeq \C$$
  Then on the moduli space $\S^{rig}$, we have a morphism
  $$Z_j(i): \pi_*\mathscr{L}_j\rightarrow \pi_*(\mathscr{L}_j|_{\Sigma_i})\simeq \mathcal{O}_{\S^{rig}}.$$

  In \cite[Section 4]{PV2}, the authors prove that, for $1\leq i \leq N$, there exist a morphism between two vector bundles $\beta_i: A_i\rightarrow B_i$ on $\S^{rig}$, satisfying  the following properties:
  \begin{enumerate}
  	\item $\beta_i: A_i\rightarrow B_i$ is a resolution of the coherent sheaf $R\pi^\bullet \mathscr{L}_i$.
  	\item The morphism $Z_j(i)$ can be lifted to a morphism $A_i\rightarrow \mathcal{O}_{\S^{rig}}$, which means the following diagram commutes \[
\xymatrix{
 0\ar[r]& \pi_*\mathscr{L}_i \ar[dr]_{Z_j(i)} \ar[r]   & A_i \ar[d]  \\
        &      {}  & \mathcal{O}_{\S^{rig}}             }
\]
  	      The lift is still denoted by $Z_j(i)$.
  	\item Set $A=\oplus_{i=1}^N A_i$ ,$B=\oplus_{i=1}^N B_i$. We have a projection 
  	 $$p: X:=\mathrm{Tot}(A)\rightarrow \S^{rig},$$ 
  	 \and a morphism  
  	 $$Z: X\rightarrow \mathbb{A}^{\gamma}$$
  	 obtained by assembling all the morphisms $Z_j(i)$ on all the board marked point of all $\cL_j$.
  	 The  morphisms $\sum_{i=1}^N\beta_i$ induces a section $\beta$ of bundle $p^*B$. Furthermore, there exists another section $\alpha$ of $p^*B^\vee$ such that $\alpha(\beta)=-Z^*W_{\overline{\gamma}}$.
  	 \end{enumerate}
  	 \begin{remark}
  	 	The construction of the section $\alpha$ above is highly nontrivial. Roughly speaking,  the isomorphism $\phi_j: W_j(\cL_1, \ldots, \cL_N)\simeq \omega_{C, log}$ induces a morphism on derived category 
\[W_j(R\pi_*\cL_1, \ldots, R\pi_*\cL_N)\rightarrow R\pi_*\omega_{C/\S^{rig}}\simeq \mathcal{O}_{\S^{rig}}\]$\alpha$ is an algebraic geometric realization of the above morphism.
  	 \end{remark}
  	 
  	 \begin{definition}\label{def of fmf}
  	 	The Koszul matrix factorization $\{\alpha, \beta\}$ on $X$ is called \textit{fundamental matrix factorization}. We denote it by $\mathbf{P}^{rig}_g(\overline{\gamma})$.
  	 \end{definition}
\subsubsection{From fundamental matrix factorization to A-model invariants} Recall that we have the following data
$$ \xymatrix{& &\mathbf{P}^{rig}_g(\overline{\gamma})\in MF(X, -Z^*W_{\overline{\gamma}})\ar@/_/[dl]\\
                & X \ar[dr]^{p}  \ar[dl]_{Z}           \\
  \mathbb{A}^{\overline{\gamma}} & &    \S^{rig}       }
$$
Consider the Fourier-Mukai transformation with the kernel $\mathbf{P}^{rig}_g(\overline{\gamma})$:
\begin{align*}
  F^{\overline{\gamma}}: MF(\mathbb{A}^{\overline{\gamma}}, W_{\overline{\gamma}})\rightarrow MF(\S^{rig}, 0)\\
  U \mapsto p_*(Z^*(U)\otimes \mathbf{P}^{rig}_g(\overline{\gamma})).
\end{align*}
After pushing forward $F$ to the Hochschild homology, we obtain a morphism
\[F_*^{\overline{\gamma}}: \hh_{*}(MF(\mathbb{A}^{\overline{\gamma}}, W_{\overline{\gamma}}))\rightarrow \hh_{*}(MF(\S^{rig}, 0)).\]
By Kunneth theorem and Theorem \ref{Hochschild homology of mf}, 
\[\hh_{*}(MF(\mathbb{A}^{\overline{\gamma}}, W_{\overline{\gamma}}))=\otimes_{i=1}^n\hh_{*}(MF(\mathbb{A}^{\gamma_i}, W_{\gamma_i}))\simeq\otimes_{i=1}^n Jac(W_{\gamma_i})\Omega_{\gamma_i}.\]
By Hochschild-Kostant-Rosenberg theorem, 
\[\hh_{*}(MF(\S^{rig}, 0))\simeq H^{*}(\S^{rig}, \C).\]
Combining the above two isomorphism, we have
\begin{equation}\label{F_gamma}
	F_*^{\overline{\gamma}}:\otimes_{i=1}^n\mathscr{H}_{\gamma_i}\hookrightarrow \otimes_{i=1}^n Jac(W_{\gamma_i})\Omega_{\gamma_i}\rightarrow H^{*}(\S^{rig}, \C)
\end{equation}

Assembling all $F_*^{\overline{\gamma}}$, we obtain a map
\begin{equation}\label{virtual witten class}
    c^{PV}_{vir}: \mathscr{H}_{W, G}^{\otimes n}\rightarrow H^*(\S^{rig}, \C).
\end{equation}

For $\alpha_i\in \mathscr{H}_{W, G}$, $1\leq i\leq n$, the Polishchuk-Vaintrob invariant is defined as (Td is the Todd class)
\[\<\alpha_1, \alpha_2, \ldots, \alpha_n\>_{g, n}^{PV}:=\frac{1}{\deg st}\int_{\S^{rig}}\mathrm{Td}(R\pi^\bullet\oplus_{i=1}^N\mathscr{L}_i)^{-1}\cup c^{PV}_{vir}(\alpha_1\otimes \alpha_2\otimes\cdots\otimes\alpha_n),\]
where Td is the Todd class, and $st: \S^{rig}\rightarrow \overline{\mathcal{M}}_{0, n}$ is the forgetful morphism.

The A model invariants we consider here are defined as the genus 0 Polishchuk-Vaintrob invariants.
\[\<\alpha_1, \alpha_2, \ldots, \alpha_n\>^A:=\<\alpha_1, \alpha_2, \ldots, \alpha_n\>_{0, n}^{PV}.\]

\begin{remark}\label{rig ind}
For any $\gamma\in G\subseteq (\C^\times)^N$, the group $G/\<\gamma\>$ acts effectively on $\mathrm{Fix}(\gamma)\subseteq \mathbb{A}^N$. 
	By \cite[Section 3.2]{PV2}, there is a natural $\prod_{i=1}^n G/\<\gamma_i\>$-action on $\S^{rig}$ induced by the $G/\<\gamma\>$ on the rigidification on each marked point $p_i$. And $A$ is an equivariant vector bundle over $\S^{rig}$, which means that the $G(\overline{\gamma})$-action on $\S^{rig}$ can be lifted to $X$. 
	
	By \cite[Section 4]{PV2}, the morphism $Z$ is $\prod_{i=1}^n G/\<\gamma_i\>$-invariant. Furthermore, the fundamental matrix factorization is $\prod_{i=1}^n G/\<\gamma_i\>$-equivariant. So the map $c_{vir}^{PV}$ is $\prod_{i=1}^n G/\<\gamma_i\>$-invariant.
	
	Suppose $\S_0$ are a connected component of $\S^{rig}$, and $\alpha_i\in \mathscr{H}_{\gamma_i}$, then for any $h\in\prod_{i=1}^n G/\<\gamma_i\>$, we have
	\begin{equation}
		\int_{\S_0}\mathrm{Td}(R\pi^\bullet\oplus_{i=1}^N\mathscr{L}_i)^{-1}\cup c^{PV}_{vir}(\alpha_1\otimes \alpha_2\otimes\cdots\otimes\alpha_n)=\int_{h(\S_0)}\mathrm{Td}(R\pi^\bullet\oplus_{i=1}^N\mathscr{L}_i)^{-1}\cup c^{PV}_{vir}(\alpha_1\otimes \alpha_2\otimes\cdots\otimes\alpha_n).
	\end{equation}
\end{remark}

\subsection{B-model:  universal noncommutative unfolding of singularities}
In \cite{HLL2}, the authors explore the variation of Hodge structures associated to the orbifold Landau-Ginzburg B-model whose
superpotential has two variables. Associated to a triple $(A,W,G)$, where $A=\C[x, y]$  with a compatible $G$-action and $W$ is a $G$-invariant element of $A$, we consider a curved algebra $A_W[G] \coloneqq A \rtimes \mathds{C}[G]$ with $W$ as a curvature. In \cite{HLL2}, we study the miniversal deformation of $A_W[G]$ and the (variation of) semi-infinte Hodge structure on the deformation space.

\subsubsection{Hochshchild (co)chain and Gerstenhaber brace}
For a $\mathds{Z}$ or $\mathds{Z}_2$-graded vector space $A$, we denote by $sA$ its suspension, where $\lr{sA}_k \coloneqq \lr{A[-1]}_k = A_{k-1}$. We use the Koszul sign convention and regard $s$ as a degree $1$ element. Given two graded vector spaces $A$ and $M$, the spaces of Hochschild (co)chains and compact type Hochschild (co)chains are defined as

\begin{align*}
C^\bullet (A,M) \coloneqq \prod_{p\geqslant 0}\hom(\lr{sA}^{\otimes p},sM)[1],\quad& C^\bullet_c (A,M) \coloneqq \bigoplus_{p\geqslant 0}\hom(\lr{sA}^{\otimes p},sM)[1],\\
C_\bullet (A,M) \coloneqq \bigoplus_{p\geqslant 0}sM\otimes\lr{sA}^{\otimes p}[1],\quad\qquad& C_\bullet^c (A,M) \coloneqq \prod_{p\geqslant 0}sM\otimes\lr{sA}^{\otimes p}[1].
\end{align*}

We will write $[a_1| \cdots | a_p]$ for an element in $(sA)^{\otimes p}$, $m[a_1|\cdots |a_p]$ an element in $M\otimes (sA)^{\otimes p}$ and $\phi[a_1|\cdots |a_p]$ the value of $\phi\in C^p(A,M)$ acting on $[a_1| \cdots | a_p]$.

\begin{remark}For each $\phi\in C^p(A,M)$, we can associate $\phi\circ s^{\otimes p}\in \hom(A^{\otimes p},M)$ as
\[
\phi\circ s^{\otimes p}(a_1\otimes\cdots\otimes a_p)\coloneqq (-1)^{\sum\limits_{k=1}^{p-1}(p-k)|a_k|} \phi[a_1|\cdots|a_p].
\]
This fixes our sign conventions for Hochschild (co)chains.
\end{remark}

There are two different gradings for these (co)chains, the tensor grading and the internal grading, which are determined by the grading of $A$ and $M$. We denote by $\abs{\cdot}$ the internal grading. For example, for a homogeneous (with respect to both gradings) cochain $\phi\in C^p(A,M)$,

\begin{equation}
\abs{\phi} = \abs{\phi [a_1|\cdots| a_p]}  - \abs{a_1} - \cdots - \abs{a_p}+p.
\end{equation}

In \cite{VG95}, Gerstenhaber introduced the brace structure by higher operations, the braces on (compact type) Hochschild cochians. For homogeneous $\phi\in C^p(A,B)$ and $\phi_k\in C^{p_k}(B,C)$, we can define for $m = p+p_1+\cdots +p_n-n$,
\begin{align}
&\phi\{\phi_1,\cdots,\phi_n\}[a_1|\cdots |a_m]\nonumber\\ \coloneqq &(-1)^{\sum\limits_{k=1}^n\epsilon_{i_k}(\abs{\phi_k}+1)}\phi[a_1|\cdots |a_{i_k}|\phi_k[a_{i_{k}+1}|\cdots|a_{i_k+p_k}]|\cdots|a_m],
\end{align}
where
\[
\epsilon_i = \sum_{j=1}^i |a_j|-i.
\]
Notice that there is a one-shifted Lie algebraic structure on (compact type) Hochschild cochains $C^\bullet(A,A)$ (or $C^\bullet_c(A,A)$). It is defined \cite{G63} as the commutator of Gerstenhaber product (the brace operation with only one input),

\begin{equation}
\{\phi_1,\phi_2\} \coloneqq \phi_1\{\phi_2\}-(-1)^{(\abs{\phi_1}+1)(\abs{\phi_2}+1)}\phi_2\{\phi_1\}.
\end{equation}

For simplifying the notation, we set $\xi=e^{2\pi \sqrt{-1}\over m}$. In this note, we will work with $2$-dimensional orbifold Landau-Ginzburg models $(A_W,G)$. Here $A_W$ is denoted for a curved algebra $(A,W)$, where $A = \mathds{C}[x,y]$ and $W=x^{mw_1}+y^{mw_2}$. $G=\Z/m\Z$ with unit $\e$ and generator $\sigma$ acts diagonally on $\mathds{C}^2$ as $\sigma(x, y)=(\xi x,\xi^{-1}y)$, which can be extended to an equivariant action on $A$. (See \cite{Krawitz,FJR,HLL} for details.) We will regard $A_W$ as a $\mathds{Z}/2\mathds{Z}$-graded \ainfty algebra concentrated in degree zero with $b_0 = -W$, $b_2[a_1|a_2] = (-1)^{|a_1|}a_1a_2=a_1a_2$ and $b_i = 0, \forall i\neq 0,2$. 
Similarly, the $G$-twisted curved algebra $A_W[G]$ is also regarded as a curved algebra on $A\otimes_{\mathds{C}} \mathds{C}[G]$ with $b_0 = -W\e$ and $b_2[a_1g_1|a_2g_2] = a_1{}^{g_1}a_2g_1g_2$ (Thus, $A_W[G] = A[G]_{W\e}$).

For an \ainfty algebra $A$, we can define boundary operators on the
(compact type) Hochschild (co)chains as follows. For $a_0[a_1|\cdots|a_p]\in C_p(A,A)$ (or $C_p^c(A,A)$),
\begin{align}
\p_{b}(a_0[a_1|\cdots |a_p]) \coloneqq &\sum_{l =1}^{p+1}\sum_{k=p+1-l}^p (-1)^{\varepsilon_k(\varepsilon_p-\varepsilon_k)} b_l[a_{k+1}|\cdots |a_0|\cdots][a_{k+l-p}|\cdots |a_k]\nonumber\\
&+ \sum_{l=0}^{p}\sum_{k=0}^{p-l}(-1)^{\varepsilon_k}a_0[\cdots|b_l[a_{k+1}|\cdots |a_{k+l}]| \cdots|a_p],
\end{align}
where
\begin{equation}
\varepsilon_k \coloneqq \abs{a_0}+\cdots + \abs{a_k} +k+1,
\end{equation}
and for $\phi \in C^p(A,A)$ (or $C^p_c(A,A)$),
\begin{equation}
\delta_b(\phi) \coloneqq \{b,\phi\}.
\end{equation}
In our cases,
\begin{equation}
\p_{b} = \p_{b_0}+\p_{b_2},
\end{equation}
with
\begin{equation}
\begin{dcases}
\p_{b_2}(a_0[a_1|\cdots |a_p]) \coloneqq &a_{0}a_1[a_2|\cdots |a_p]+(-1)^{p} a_pa_0[a_1|\cdots |a_{p-1}]\nonumber\\
&+ \sum_{k=0}^{p-2}(-1)^{k+1}a_0[a_1|\cdots|a_{k+1}a_{k+2}|\cdots|a_p],\\
\p_{b_0}(a_0[a_1|\cdots |a_p]) \coloneqq &\sum_{k=0}^{p-1}(-1)^{k}a_0[a_1|\cdots|a_k|W| a_{k+1}|\cdots|a_p].
\end{dcases}
\end{equation}
and
\begin{equation}
\delta_b\phi = \delta_{b_0}\phi+\delta_{b_2}\phi \coloneqq (-1)^{p-1}\phi\{W\} + \{b_2,\phi\}.
\end{equation}
The (compact type) Hochschild homology and cohomology are defined as the homology and cohomology of the (compact type) chains and cochains with differentials $\delta_b$ and $\p_b$ respectively.

While $A$ is augmented, we may consider the reduced Hochschild (co)chains defined on $\bar{A} = A/\mathds{C}$ (see \cite{L13} for details).

\subsubsection{Deformation Theory}\label{deform thy}

As we have shown in \cite{HLL}, we can define higher operations on the $G$-twisted version of (compact type) Hochschild cochains. Thus, there is a Gerstenhaber algebra structure on
$\hh^\bullet_c(A_W,A_W[G])^G$, which is isomorphic to $\hh^\bullet_c(A_W[G],A_W[G])$.

\begin{theorem}\label{thm: non-obs}
Consider orbifold LG B-models $(A,W,G)$ with $A=\mathds{C}[x,y]$, $W$ invertible and finite $G\subset \mathrm{SL}(2,\mathds{C})$ (the Calabi-Yau condition) acting diagonally on $\mathds{C}^2$. Then the shifted dgLa (differential graded Lie algebra)
\[(C^\bullet_c(A,A[G])^G,\delta_b, \{\,,\,\})\]
is homological abelian.
\end{theorem}

\begin{proof} It is a  corollary of homotopy transformation theorem. See Theorem 3.1 in \cite{HLL2} for details.
\end{proof}

We can solve the Maurer-Cartan equation
\begin{equation}
\delta_b(\phi) +\f{1}{2}\{\phi,\phi\}=0,
\end{equation}
by the quasi-isomorphism defined above with homotopy transfer. With respect to the tensor grading, the homotopies on Hochschild and Koszul cochains are all of degree $-1$ , and the homotopy on polyvector fields shall not give terms of degree greater than $2$. Therefore, Maurer-Cartan elements are in the form of $\phi=\phi_0+\phi_2\in C^{\text{even}}_c(A_W,A_W[G])^G$, where $\phi_0$ gives a deformation of $b_0$ and $\phi_2$ gives a deformation of $b_2$. The miniversal deformation space of $A_W[G]$ is denoted by $\mathrm{Def}(A_W,G)$.

\begin{corollary}
Under the same assumption as Theorem \ref{thm: non-obs}, a basis of $\hh^\bullet_c(A_W,A_W[G])^G$ will give a parametrization of a formal neighbourhood of the origin in $\mathrm{Def}(A_W,G)$.
\end{corollary}

Notice that there is a decomposition,
\[\hh^\bullet_c(A_W,A_W[G])^G = \Big(\bigoplus_{g \neq \e }\hh^\bullet_c(A_W,A_Wg)\Big)^G\oplus \hh^\bullet_c(A_W,A_W\e)^G.\]
We call the first summand the twisted sector and the second the untwisted sector.

We can identify the formal neighbourhood of the origin in $\mathrm{Def}(A_W,G)$ with $\mathrm{Spec}(\mathds{C}[[\bm{\tau},\bm{s}]])$, where variables $\bm{\tau}$ parameterize deformations in the untwisted sector and $\bm{s}$ parameterize deformations in the twisted sectors.  Let $\mathcal{A}(\bm{\tau},\bm{s})$ denote the corresponding deformed curved algebra, with $b(\bm{\tau},\bm{s})$ the deformed \ainfty-products. Miniversality says that the following Kodaira-Spencer map is an isomorphism
\begin{align*}\ks\colon \text{Span}_{\mathds{C}}\Big\{{\pd{}{\bm{\tau}}}, {\pd{}{\bm{s}}}\Big\} &\to \hh^\bullet_{c}(A_W,A_W[G])^G,\\
v\quad\quad&\mapsto  \big[v(b(\bm{\tau},\bm{s}))|_{\bm{\tau}=\bm{s}=\bm{0}}\big].
\end{align*}

Also notice that the first order deformation along the untwisted sector deforms the superpotential, while that along the twisted sector deform the product of the semi-direct product polynomial ring $\mathds{C}[x,y][G]$.

Since $\jac(W,G) = \jac(W)^G e\oplus \mathrm{Span}_\mathds{C}\{\sigma, \sigma^2\ldots \sigma^{m-1}\}[-2]$, the formal neighbourhood of the origin in $\mathrm{Def}(A_W,G)$ can be parameterized as $\mathrm{Spec}(\mathds{C}[[\tau_0,\tau_1,\cdots,\tau_{n-1},s_1, \cdots, s_{m-1}]])$ and the deformed curved algebra $\mathcal{A}(\bm{\tau},s)$ is $\mathds{C}[[\bm{\tau},s]][x,y]\otimes \mathds{C}[G]$ with $b(\bm{\tau},\bm{s})$ given by
\begin{equation}\label{formula for b}\begin{dcases}
  b_l(\bm{\tau},\bm{s}) = 0, \text{ if }l\neq 0,2,\\
  b_2(\bm{\tau},\bm{s})  = b_2+ \sum_{i=1}^{m-1}s_i\p_x^{\sigma^i}\p_y^{\sigma^{-i}}+o(\bm{s}),\\
   b_0(\bm{\tau},\bm{s}) =  x^{mw_1} +y^{mw_2} + \sum\limits_{k=0}^{n-1} \tau_k \phi_k+o(\bm{s}, \bm{\tau}).
\end{dcases}\end{equation}
Here $\phi_1, \ldots, \phi_{n-1}$ is a basis of $\jac(W)^G$,  $\p_x^{\sigma^i}$ and $\p_y^{\sigma^{-i}}$ are the quantum differential operators defined in \cite{SW11, HLL}. As a Hochschild cochain,
\begin{align}\label{quantum diff}
 \p_x^{\sigma^i}\p_y^{\sigma^{-i}}[x^{a_1}y^{b_1}|x^{a_2}y^{b_2}] \coloneqq\left\{
                                                                            \begin{array}{ll}
                                                                               \xi^{ia_2}\cdot {\xi^{ia_1}-1\over \xi^i-1}\cdot {\xi^{-ib_2}-1\over \xi^{-i}-1}x^{a_1+a_2-1}y^{b_1+b_2-1}\sigma^i, & \hbox{$a_1\geq 1, b_2\geq 1$;} \\
                                                                               0, & \hbox{otherwise.}
                                                                              \end{array}
                                                                            \right.
\end{align}

By homotopy transform theorem, the higher degree terms in $ b_2(\bm{\tau},\bm{s})$ and $ b_0(\bm{\tau},\bm{s})$ can be calculated by a "sum over tree" formula, see  \cite[Section 6.4]{KS} for detail. By the formula, the $s_is_j$-term in  $ b_2(\bm{\tau},\bm{s})$ is the Hochschild cochain $\widehat{\ho}\{\p_x^{\sigma^i}\p_y^{\sigma^{-i}}, \p_x^{\sigma^j}\p_y^{\sigma^{-j}}\}$,
and we have
\begin{align}\label{second order diff}
\widehat{\ho}\{\p_x^{\sigma^i}\p_y^{\sigma^{-i}}, \p_x^{\sigma^j}\p_y^{\sigma^{-j}}\}
=&  \ho_C\{\p_x^{\sigma^i}\p_y^{\sigma^{-i}}, \p_x^{\sigma^j}\p_y^{\sigma^{-j}}\}([x^{a_1}y^{b_1}|x^{a_2}y^{b_2}])\\
=&\left\{
                                                                                                                   \begin{array}{ll}
                                                                                                                     C_{ij}(a_{\bullet},b_{\bullet})x^{a_1+a_2-2}y^{b_1+b_2-2}\sigma^{i+j}, & \hbox{$a_1\geq 2, b_2\geq 2$;} \\
                                                                                                                     0, & \hbox{otherwise.}
                                                                                                                   \end{array}
                                                                                                                 \right.
\end{align}
Here $C_{ij}(a_{\bullet},b_{\bullet})$ is a constant which is not needed in our calculation.

Henceforth, we will write
\begin{equation}\label{multiplication splitting}
b(\bm{\tau},\bm{s}) = b_2 + ( b_2(\bm{\tau},\bm{s})-b_2) + b_0(\bm{\tau}, \bm{s}),
\end{equation}
with $b_2(\bm{\tau},\bm{s})-b_2=\sum_{i=1}^{m-1}s_i b_{\sigma^{i}}+\cdots =\sum_{i=1}^{m-1}s_i \p_x^{\sigma^i}\p_y^{\sigma^{-i}}+\cdots$. 
\subsubsection{Gauss-Manin-Getzler connection}\label{section:GGM connection}
E. Getzler \cite{G93} introduced higher operations $\bm{b}$ and $\bm{B}$ on $C^\bullet(A,A)$ with values in $\mathrm{End}(C_\bullet(\bar{A},A))$ for any \ainfty algebra $A$, as extensions of Hochschild differential $\p_{b}$ and Connes operator $B$. Here $\bar{A} = \mathds{C}[x,y]/\mathds{C}$. For homogeneous $\phi_1,\cdots,\phi_n\in C^\bullet(A,A)$ and $a_0[a_1|\cdots |a_m]\in C_m(\bar{A},A)$, he defined for $n\geqslant 1$,
\begin{align}\label{formula bm b}
&\bm{b}\{\phi_1,\cdots,\phi_n\}(a_0[a_1|\cdots |a_m])\nonumber\\
\coloneqq &\!\! \sum_{\bm{J}\in\mathcal{J}}\sum_{l\geqslant 1} (-1)^{\eta_{\bm{J}}} b_l[a_{j_0+1}|\cdots|\phi_1[a_{j_1+1}|\cdots]|\cdots |\phi_n[a_{j_n+1}|\cdots]|\cdots|a_0|\cdots][\cdots |a_{j_0}],
\end{align}
where
\[\mathcal{J} = \left\{\bm{J} = (j_0,\cdots,j_n)\left| \begin{dcases}&m-(l-1)-\sum_{k=1}^n \abs{\phi_k}+n\leqslant j_0\leqslant j_1,j_n +\abs{\phi_n}\leqslant m,\\
&j_k+\abs{\phi_k}\leqslant j_{k+1}, \forall 1\leqslant k\leqslant n-1.\end{dcases}\right.\right\}, \]
and
\begin{align}
\eta_{\bm{J}} = \varepsilon_{j_0}(\varepsilon_{m}-1)+\sum_{k=1}^n (\abs{\phi_k}-1)(\varepsilon_{j_k}-\varepsilon_{j_0}),
\end{align}
and
\begin{align}\label{operator B}
&\bm{B}\{\phi_1,\cdots,\phi_n\}(a_0[a_1|\cdots |a_m])\nonumber\\
\coloneqq &\!\! \sum_{\bm{J}\in\mathcal{J}}\sum_{l\geqslant 1} (-1)^{\eta_{\bm{J}}} 1[a_{j_0+1}|\cdots|\phi_1[a_{j_1+1}|\cdots]|\cdots |\phi_n[a_{j_n+1}|\cdots]|\cdots|a_0|\cdots |a_{j_0}].
\end{align}
For $n=0$, $\bm{b}\{\}\coloneqq \p_{b}$ and $\bm{B}\{\} \coloneqq B$. Using $\bm{b}$ and $\bm{B}$, he defined the Gauss-Manin system for formal deformations of an \ainfty algebra.

We will first extend his constructions to the case of $G$-twisted chains $C_\bullet^c(\bar{A},A[G])_G$, which is much smaller than the space of reduced chains $C_\bullet^c(\overline{A[G]},A[G])$. This will greatly simplify the calculation of the connection in practice.

Consider chain maps $\Psi_*$ and $\Gamma_*$ between $C_\bullet^c(A,A[G])_G $ and $ C_\bullet^c(A[G],A[G])$ defined as follows. For $a_0g_0[a_1g_1|\cdots |a_pg_p]\in C_p(A[G],A[G])$ and $a_0g_0[a_1|\cdots|a_p]\in C_p(A,A[G])$,
\begin{align}
\Gamma_*\circ\pi(a_0g_0[a_1|\cdots|a_p])& \coloneqq \f{1}{\abs{G}}\sum_{g\in G} {}^g a_0gg_0g^{-1}[{}^g a_1 e|\cdots | {}^g a_p e],\\
\Psi_*(a_0g_0[a_1g_1|\cdots|a_pg_p]) & \coloneqq \pi\big({}^{g_1\cdots g_p}a_0g_1\cdots g_pg_0[a_1|{}^{g_1}a_2|\cdots|{}^{g_1\cdots g_{p-1}}a_p]\big).
\end{align}
Here, $\pi \colon C_\bullet(A,A[G]) \to C_\bullet(A,A[G])_G$ is the natural projection. One can easily check that $\Gamma_*$ is well-defined.

A Gauss-Manin-Getzler connection is a connection defined in terms of the mixed complex $(C_\bullet, \p ,B)$ of a deformed \ainfty algebra, for example, on
\[\big(C_\bullet^c(\overline{\mathcal{A}(\bm{\tau},\bm{s})},\mathcal{A}(\bm{\tau},\bm{s})),\p_{b(\bm{\tau},\bm{s})},B\big) = \big(C_\bullet^c(\overline{A[G]},A[G])[[\bm{\tau},\bm{s}]],\p_{b(\bm{\tau},\bm{s})},B\big).\]
On twisted chains, we can also define such a mixed complex by defining
\begin{align}
\tilde{\p}_{b(\bm{\tau},\bm{s})}& \coloneqq \Psi_*\circ \p_{b(\bm{\tau},\bm{s})}\circ \Gamma_*,\\
\tilde{B} &\coloneqq \Psi_* \circ B \circ \Gamma_*.
\end{align}
More explicitly, if we write $b(\bm{\tau},\bm{s})\in C^\bullet(A, A[G])$ as
\[ b(\bm{\tau},\bm{s}) = \sum_{h\in G} (b^h_2 h-W^hh),\]
with $b^h_2\in C^2(A,A)[\bm{s}]$ and $W^h\in A[\bm{\tau},\bm{s}]$, we can write
\[\tilde{\p}_{b(\bm{\tau},\bm{s})} = \tilde{\p}_{b_2(\bm{\tau},\bm{s})}+\tilde{\p}_{b_0(\bm{\tau},\bm{s})},\]
where
\begin{align}
&\tilde{\p}_{b_2(\bm{\tau},\bm{s})}\circ \pi(a_0g_0[a_1|\cdots|a_p]) \nonumber\\
=& \sum_{h\in G}\pi\bigg(b_2^h[a_0|{}^{g_0}a_1]hg_0[a_2|\cdots|a_p]+(-1)^p b_2^h[a_p|a_0]hg_0[a_1|\cdots|a_{p-1}]\nonumber\\
&+ \sum_{k=0}^{p-2}(-1)^{k+1}{}^ha_0hg_0[a_1|\cdots|b^h_2[a_{k+1}|a_{k+2}]|{}^ha_{k+3}|\cdots|{}^h a_p]\bigg),
\end{align}
and
\begin{align}
\tilde{\p}_{b_0(\bm{\tau},\bm{s})}\circ \pi(a_0g_0[a_1|\cdots|a_p])=\sum_{h\in G}\pi\bigg(\sum_{k=0}^{p-2}(-1)^{k}{}^ha_0hg_0[\cdots|a_k|W^h|{}^ha_{k+1}|\cdots|{}^h a_p]\bigg).
\end{align}
Similarly,
\begin{align}
\tilde{B}\circ \pi(a_0g_0[a_1|\cdots|a_p]) \coloneqq \pi\bigg(\sum_{k=0}^p(-1)^{k(p-k+1)}1g_0[a_k|\cdots|a_p|a_0|{}^{g_0}a_1|\cdots|{}^{g_0}a_{k-1}]\bigg).
\end{align}
One can directly check that
\[\big(C_\bullet^c(\bar{A},A[G])_G[[\bm{\tau},\bm{s}]],\tilde{\p}_{b(\bm{\tau},\bm{s})},\tilde{B}\big)\]
is a mixed complex. Furthermore, $\Psi_*$ will induce a morphism between mixed complexes,
\[\Psi_*\colon \big(C_\bullet^c(\overline{A[G]},A[G])[[\bm{\tau},\bm{s}]],\p_{b(\bm{\tau},\bm{s})},B\big) \to \big(C_\bullet^c(\bar{A},A[G])_G[[\bm{\tau},\bm{s}]],\tilde{\p}_{b(\bm{\tau},\bm{s})},\tilde{B}\big).\]

\begin{lemma}\cite[Lemma 3.3]{HLL2}\label{lem: chain map compatiablity}
$\tilde{\p}_{b(\bm{\tau},\bm{s})}$ and $\tilde{B}$ defined above can be extended to higher operations $\tilde{\bm{b}}(\bm{\tau},\bm{s})$ and $\tilde{\bm{B}}$ on $C^\bullet_c(A,A[G])^G[[\bm{\tau},\bm{s}]]$ with values in $\mathrm{End}(C^c_\bullet(\bar{A},A[G])_G[[\bm{\tau},\bm{s}]]$, such that these higher operations are also compatible with $\Psi_*$.
\end{lemma}
By Getzler's computation \cite{G93}, there is a connection flat up to homotopy defined as
\begin{align}\label{GGM connection-chain}
\nabla \colon  \mathds{C}[[\bm{\tau},\bm{s}]]\Big[\pd{}{\bm{\tau}}, \pd{}{\bm{s}}\Big] &\to \mathrm{End}_{\mathds{C}}\Big(C^c_\bullet(\overline{A[G]},A[G])[[\bm{\tau},\bm{s}]]((u))\Big),\nonumber\\
\nabla_{v} &\coloneqq v-\f{1}{u}\bm{b}(\bm{\tau},\bm{s})\{v(b(\bm{\tau},\bm{s}))\} - \bm{B}\{v(b(\bm{\tau},\bm{s}))\},
\end{align}
which induces a flat connection on
\[\hp^c_\bullet(\mathcal{A}(\bm{\tau},\bm{s})) \coloneqq \mathrm{H}_\bullet\Big(C^c_\bullet(\overline{A[G]},A[G])[[\bm{\tau},\bm{s}]]((u)),\p_{b(\bm{\tau},\bm{s})}+uB\Big).\]
By \cite{G93}, $\nabla$ is flat up to homotopy on chain level, which means that $\nabla$ is flat on homologies. Thus, there is a flat connection called Geztler-Guass-Manin connection
\begin{align}\label{GGM connection-coh}
\nabla^{GM} \colon  \mathds{C}[[\bm{\tau},\bm{s}]]\Big[\pd{}{\bm{\tau}}, \pd{}{\bm{s}}\Big]  &\to \mathrm{End}_{\mathds{C}}\Big(\hp^c_\bullet(\mathcal{A}(\bm{\tau},\bm{s}))\Big),\nonumber\\
v &\mapsto[\nabla_v(-)].
\end{align}
Furthermore, by \cite{CLT, KS, Shk2}, $\nabla^{GM}$ can be extended to $u$-direction. More explicitly, define
\begin{align}\label{GGM connection-u}
	\nabla_{\partial_u}:=\partial_u+\frac{\Gamma}{2u}+\frac{1}{u^2}\Big(\bm{b}(\bm{\tau},\bm{s})\{b_0(\bm{\tau},\bm{s})\} +u\bm{B}\{b_0(\bm{\tau},\bm{s})\}\Big),
\end{align} 
where $\Gamma(a_0[a_1|\cdots |a_m]):=-na_0[a_1|\cdots |a_m]$.
It induce $\nabla^{GM}_{\partial_u}\in \mathrm{End}_{\mathds{C}}\Big(\hp^c_\bullet(\mathcal{A}(\bm{\tau},\bm{s}))\Big)$.
And $[\nabla^{GM}_{\partial_u}, \nabla^{GM}_{v}]=0$, for any $v\in  \mathds{C}[[\bm{\tau},\bm{s}]]\Big[\pd{}{\bm{\tau}}, \pd{}{\bm{s}}\Big]$.

We can give a similar definition for $\nabla$ on $G$-twisted chains just by replacing $\bm{b}$ and $\bm{B}$ with $\tilde{\bm{b}}$ and $\tilde{\bm{B}}$.  This will also induce a flat connection on
\[\mathrm{H}_\bullet \big(C_\bullet^c(\bar{A},A[G])_G[[\bm{\tau},\bm{s}]]((u)), \tilde{\p}_{b(\bm{\tau},\bm{s})}+u\tilde{B}\big),\]
by the same reason. Lemma \ref{lem: chain map compatiablity} and the fact that $\Psi_*$ is a quasi-isomorphism \cite{HLL} explain why these two constructions define the same flat connection on the periodic cyclic homology compatible with the Hodge filtration.

By \eqref{eq: deformed homotopy}, as a vector space,
\begin{align}
	\hp^c_\bullet(\mathcal{A}(\bm{\tau},\bm{s}))&\simeq\jac(W_g)_G[[\bm{\tau},\bm{s}]]((u))=\mathscr{H}_{W,G}[[\bm{\tau},\bm{s}]]((u))\nonumber\\
	&= \Big(\oplus_{k=0}^{n-1}\mathds{C} [\phi_kdxdy][2] \bigoplus \oplus_{i=i}^{m-1}\mathds{C}[1\sigma^i]\Big)[[\bm{\tau},s]]((u)),
\end{align}
as a $\mathds{Z}_2$-graded $\mathds{C}[[\bm{\tau},s]]((u))$-module with a flat connection $\nabla^{GM}$ defined in \eqref{GGM connection-coh}. Furthermore, the connection $\nabla^{GM}$ can be explicitly calculated via the homotopy retraction \eqref{eq: deformed homotopy}. As a warm up, we will calculate the constant term of $u\nabla^{GM}(1dxdy)$.
 Before that, we mention an easy observation firstly. 
\begin{lemma}\label{R-matrix}
  $$\nabla^{GM}_{v}=v-\frac{1}{u}\cdot R_{v}(\bm{\tau}, \mathbf{s}, u),$$
where $R_{v}(\bm{\tau}, \mathbf{s}, u)\in \mathrm{End}_{\mathds{C}}(\mathscr{H}_{W,G})[[\bm{\tau},\mathbf{s}]][[u]].$
\end{lemma}


By \eqref{multiplication splitting}, the deformed Hochschild differential is
\begin{equation}
\tilde{\p}_{b(\bm{\tau},\bm{s})} = \tilde{\p}_{b_2} + \tilde{\p}_{b_2(\bm{\tau},\bm{s})-b_2} + \tilde{\p}_{b_0(\bm{\tau}, \bm{s})}.
\end{equation}

Using perturbed homotopy retraction \cite{C04} constructed by homotopy retractions defined in the appendix, the chain representations $\alpha_0$ for $[1dxdy]\in \jac(W)\Omega$ can be written in the following forms,
\[
\alpha_0  = \alpha^{(2)}_0 + \alpha^{(4)}_0 +\cdots,
\]
where $\alpha^{(p)}_0\in C_{p}(\bar{A},A[G])_G[\bm{\tau},\bm{s},u]$ are defined as follows. For any $i$ satisfying $0\leqslant i\leqslant m-1$, take $\alpha^{(0)}_0 = 1[x\wedge y]$ (here $[x\wedge y]:=[x|y]-[y|x]$); and for $l\geqslant 2$, we define
  \begin{align}\label{repr formula}
  \alpha^{(2l)}_0 = \sum_{k\geqslant 0}\big(-(\ho_C+\Phi \ho_K\Upsilon)(\tilde{\p}_{b_2(\bm{\tau},\bm{s})-b_2})\big)^k(-\ho_C-\Phi \ho_K\Upsilon)(\tilde{\p}_{b_0(\bm{\tau}, \bm{s}) }+u\tilde{B})\alpha^{(2l-2)}_0.
  \end{align}
  
  For any $v\in\mathds{C}[[\bm{\tau},\bm{s}]]\Big[\pd{}{\bm{\tau}}, \pd{}{\bm{s}}\Big]$, $\nabla^{GM}_v [1dxdy]=P_{cyclic}(\nabla_v\alpha_0)$, where $P_{cyclic}$ is defined in \eqref{proj}.   
  For $v=\pd{}{\tau_i}$, by \eqref{GGM connection-chain}, 
  \[u\nabla_{\pd{}{\tau_i}} \coloneqq u\pd{}{\tau_i}-\bm{b}(\bm{\tau},\bm{s})\{\pd{}{\tau_i}(b(\bm{\tau},\bm{s}))\} - u\bm{B}\{\pd{}{\tau_i}(b(\bm{\tau},\bm{s}))\}.\]
It is easy to check $\big(u\pd{}{\tau_i}- u\bm{B}\{\pd{}{\tau_i}(b(\bm{\tau},\bm{s}))\}\big)(\alpha_0)|_{u=0}=0$. And 
\[-\bm{b}(\bm{\tau},\bm{s})\{\pd{}{\tau_i}(b(\bm{\tau},\bm{s}))\}(\alpha_0^{(\geq 4)})|_{\bm{\tau}=\bm{s}=0}\in C_{\geq 3}^c(\bar{A},A[G])_G.\]
Its image under $P_{cyclic}$ in \eqref{proj} vanishes, equivalently, its cohomology class vanishes. Furthermore,
\[-\bm{b}(\bm{\tau},\bm{s})\{\pd{}{\tau_i}(b(\bm{\tau},\bm{s}))\}(1[x\wedge y])|_{\bm{\tau}=\bm{s}=0}=-b_2\{\phi_i\}(1[x\wedge y])=-\phi_i[x\wedge y],\]
and $P_{cyclic}(\phi_i[x\wedge y])|_{u=\bm{\tau}=\bm{s}=0}=-\phi_idxdy$. So $u\nabla^{GM}_{\partial_{\tau_i}}[1dxdy]|_{u=\bm{\tau}=\bm{s}=0}=-[\phi_idxdy]$.
The calculation of $u\nabla^{GM}_{\partial_{s_i}}[1dxdy]$ is similar, and we have
\begin{lemma}\label{leading term of primitive}
	\begin{align*}
		u\nabla^{GM}_{\partial_{\tau_i}}[1dxdy]|_{u=\bm{\tau}=\bm{s}=0}=-[\phi_idxdy], \quad u\nabla^{GM}_{\partial_{s_j}}[1dxdy]|_{u=\bm{\tau}=\bm{s}=0}=-[1\sigma^j].
	\end{align*}
\end{lemma}

\subsubsection{Higher residue pairing}\label{section: higher residue}
In Appendix \ref{higher pairing}, we will prove that there exists a pairing
$$K: \hp^c_\bullet(\mathcal{A}(\bm{\tau},\bm{s}))^{\otimes 2}\rightarrow \C[[\bm{\tau},\bm{s}]][[u]],$$
which is compatible with the connection $\nabla^{GM}$ in \eqref{GGM connection-coh}. More explicitly, we have
\begin{proposition}\label{hpairing}
  There exists a pairing
$$K_F: \hp^c_\bullet(\mathcal{A}(\bm{\tau},\bm{s}))^{\otimes 2}\rightarrow \C[[\bm{\tau},\bm{s}]][[u]],$$
satisfying, for any $v\in \mathds{C}[[\bm{\tau},\bm{s}]]\Big[\pd{}{\bm{\tau}}, \pd{}{\bm{s}}\Big]$,
\begin{align}\label{pairing compatible with conn-v}
	&K_F(\nabla^{GM}_v(-), \,-)+K_F(-, \,\nabla^{GM}_v(-))=vK_F(-\,-),\\\label{pairing compatible with conn-u}
	&K_F(\nabla^{GM}_{u\partial_u}(-), \,-)+K_F(-, \,\nabla^{GM}_{u\partial_u}(-))=u\partial_u K_F(-\,-).
\end{align}
Moreover, under the isomorphism $\mathscr{H}_{W, G}\simeq \hh_{\bullet}^c(A[G])$, consider the pairing 
$$\eta^B:=K_F|_{\mathbf{s},\mathbf{t}=0, u=0}: \mathscr{H}_{W, G}\otimes \mathscr{H}_{W, G}\rightarrow \C$$
then $\eta^B(\alpha, \beta)=0$ unless the following two cases 
\begin{align}\label{B model pairing}
	\eta^B(1_g, 1_{g^{-1}})=-\frac{m^2w_1w_2}{\det[\id-g]}, \quad \eta^B(f\Omega , g\Omega)=m^2w_1w_2\cdot\mathrm{Res}_0(f\cdot g)
\end{align}

\end{proposition}

\subsubsection{Homogeneity}In this subsection, we discuss the homogeneity of Guass-Manin system $(\hp^c_\bullet(\mathcal{A}(\bm{\tau},\bm{s})), \nabla^{GM}, K_F)$. This argument bases on the Euler grading in \cite{Sheridan}. 

Recall that $W$ is a quasi-homogenous polynomial with the following weight:
$$\wt(x)=\frac{1}{mw_1},\,\wt(y)=\frac{1}{mw_2}.$$
Then we have $\wt(W)=1$. Furthermore, we assign following weight to $(\mathbf{s}, \bm{\tau}, u)$:
\begin{align}\label{weight of variable}
  &\wt(\tau_k)= 1-\frac{a}{mw_1}-\frac{b}{mw_2}, \text{when $\tau_i$ corresponds to non-twisted element $\phi_k=x^ay^b$},\nonumber\\
  &\wt(s_i)= \frac{1}{mw_1}+\frac{1}{mw_2}, \quad \wt(u)= 1.
\end{align}
Then it is easy to see that:
\begin{lemma}\label{dg}
  The deformed multiplication $b_2(\bm{\tau},\bm{s})$ and curvature $ b_0(\bm{\tau},\bm{s})$ on $\mathcal{A}(\bm{\tau},\bm{s})$ are homogenous with weight 0 and 1 respectively.
\end{lemma}
\begin{proof}
  Since $s_i\p_x^{\sigma^i}\p_y^{\sigma^{-i}}$, $\tau_k\phi_k$ are homogenous with weight 0 and 1 respectively, this lemma is proved by \eqref{formula for b} and the homotopy transform scheme.
\end{proof}

Now we define weight of elements in cyclic Hochschild chain $C^c_\bullet(\overline{A[G]},A[G])[[\bm{\tau},\bm{s}]]((u))$ as following:
\begin{equation}\label{wt of hoch}
	\wt(\alpha_0[\alpha_1|\ldots|\alpha_n]\cdot u^p):= \sum_{i=0}^n\wt(\alpha_i)+p-n/2.
\end{equation}
By Lemma \ref{dg}, we have:
\begin{lemma}
  The cyclic differential $\p_{b(\bm{\tau},\bm{s})}+uB$ is homogenous with weight 1/2.
\end{lemma}

By this lemma, one can define the degree of elements in $\hp^c_\bullet(\mathcal{A}(\bm{\tau},\bm{s}))$ as the degree of its homogenous closed representation. More explicitly, we can assign
\begin{equation}\label{weight of B}
	\wt([x^ay^bdxdy])=\frac{a+1}{mw_1}+\frac{b+1}{mw_2}-1,\quad \wt([1_{\sigma^j}])=0.
\end{equation}

Furthermore, we have
\begin{lemma}\label{GMh}
   The connection $\nabla^{GM}$ is homogenous with weight 0. The higher residue pairing $K_F$ is homogenous with weight 0.
\end{lemma}
\begin{proof}
  The first statement is proved by counting the weight in \eqref{GGM connection-chain} and \eqref{GGM connection-u}. By \eqref{B model pairing} and \eqref{weight of B}, $\eta^B=K_F|_{u=\bm{\tau}=\bm{s}}$ is homogenous with weight 0. The second statement follows from the first statement and \eqref{pairing compatible with conn-v} and \eqref{pairing compatible with conn-u}.
\end{proof}

\subsubsection{$G_W$-action}\label{two G_W action} Recall that $G_W$ is the maximal diagonal symmetry of $W$. For $W=x^{mw_1}+y^{mw_2}$, $G_W=\Z_{mw_1}\times \Z_{mw_2}$ with generator $\sigma_1$ and $\sigma_2$. In this section, we describe two kinds of natural $G_W$-action on the Guass-Manin system $(\hp^c_\bullet(\mathcal{A}(\bm{\tau},\bm{s})), \nabla^{GM}, K_F)$. Firstly we assign $G_W$-action on the algebra $\mathcal{A}(\bm{\tau},\bm{s}))$ in the following two ways.
\begin{enumerate}
	\item 
For $g=\sigma_1^r \sigma_2^s\in G_W$, define $\rho_1: G_W\rightarrow \mathrm{Aut}(\mathcal{A}(\bm{\tau},\bm{s}))$ as,
\begin{align*}
	 \rho_1(g): x^ay^b\sigma^i &\mapsto \exp\Big(2\pi\sqrt{-1}\big(\frac{ar}{mw_1}+\frac{bs}{mw_2}\big)\Big) x^ay^b\sigma^i,\\
	  s_j &\mapsto \exp\Big(2\pi\sqrt{-1}\big(\frac{r}{mw_1}+\frac{s}{mw_2}\big)\Big)s_j, \, \\
  \tau_k &\mapsto \exp\Big(-2\pi\sqrt{-1}\big(\frac{ar}{mw_1}+\frac{bs}{mw_2}\big)\Big)t, \text{when $t$ corresponds to $\phi_k=x^ay^b$}.
\end{align*}

\item For $g=\sigma_1^r \sigma_2^s\in G_W$, define $\rho_2: G_W\rightarrow \mathrm{Aut}(\mathcal{A}(\bm{\tau},\bm{s}))$ as,
\begin{align*}
	 \rho_2(g): x^ay^b\sigma^i &\mapsto \exp\Big(2\pi\sqrt{-1}\frac{i(r-s)}{m}\Big)x^ay^b\sigma^i,\\
	   s_j &\mapsto \exp\Big(-2\pi\sqrt{-1}\frac{j(r-s)}{m}\Big)s_j, \,  \text{when $s$ corresponds to $\p_x^{\sigma^j}\p_y^{\sigma^{-j}}$};\\
 \tau_k &\mapsto \tau_k.
\end{align*}
\end{enumerate}

Recall that $b_2(\bm{\tau},\bm{s})$ and $b_0(\bm{\tau},\bm{s})$ is obtained via homotopy transform technique. It is easy to check that  $b_0(\bm{\tau},\bm{s})$ is $G_W$-invariant, $b_2(\bm{\tau},\bm{s})$ is $G_W$-equivariant under the above two $G_W$-action, which implies they are $G_W$-action on the curved algebra $\mathcal{A}(\bm{\tau},\bm{s})$.x

The $G_W$-action on $\mathcal{A}(\bm{\tau},\bm{s}))$  induces two actions on the cyclic cochain and chain: for $i=1, 2$, $g\in G_W$,
\begin{equation}\label{G_W action on hoch}
	\rho_i(g): \alpha_0[\alpha_1|\ldots|\alpha_n]\cdot u^p\mapsto \rho_i(g)(\alpha_0)[\rho_i(g)(\alpha_1)|\ldots|\rho_i(g)(\alpha_n)]\cdot u^p.
\end{equation}
Since the deformed multiplication and curve are compatible with $G_W$-actions, the action reduces to the homology level. Furthermore, we have the following lemma:

\begin{lemma}\label{GMp}
  The connection $\nabla^{GM}$ and the higher residue pairing $K_F$ preserves the $G_W$-actions $\rho_1$ and $\rho_2$.
\end{lemma}

\begin{proof}
  This is proved similarly as Lemma \ref{GMh}.
\end{proof}

\subsubsection{Good basis}

Consider the higher residue pairing $K_F$, set $K_f=K_F|_{\mathbf{s},\mathbf{t}=0}$. A good basis is a $\C[u]$-basis $\mathscr{B}$ of $\hp^c_\bullet(A_W[G])$, satisfies
$$ K_f(\alpha_1, \alpha_2)\in \C,\quad \forall \alpha_1, \alpha_2\in \mathscr{B}$$
\begin{remark}
	A good basis induces a good section in \cite{LLS}, which help us to obtain Saito's primitive form and B-model invariants.
\end{remark}

\begin{proposition}\label{canonical basis}
  The set $$\mathscr{B}= \{1_{g}, \,\phi_idxdy\big|g\in G, \,\phi_i\in Jac(W)^G\}$$
   is a good basis of $\hp^c_\bullet(A_W[G])$. In other word, if $\alpha_1, \alpha_2\in \mathscr{B}$, then
   \begin{align}
     K_f(\alpha_1, \alpha_2)\in \C.
   \end{align}
\end{proposition}
\begin{proof}
  The proof is similar as \cite[Section 4.1]{HLSW}. Since $K_f$ preserves two different $G_W$-action by Lemma \ref{GMp}, for $\alpha_1, \alpha_2\in B$, there are two possibilities if $K_f(\alpha_1, \alpha_2)\neq 0$:
 \begin{itemize}
   \item $\alpha_1= 1_g$, $\alpha_2=1_{g^{-1}}$, $g\neq Id$;
   \item $\alpha_1=x^{a_1}y^{b_1}dxdy$, $\alpha_2=x^{a_2}y^{b_2}dxdy$, $mk|a_1+a_2+2$, $ml|b_1+b_2+2$.
 \end{itemize}
 Since $a\leq mk-2, b \leq ml-2$, we have $a_1+a_2+2=mk$, $b_1+b_2+2=ml$ in the second case. In the above two case, observe that
 $$\wt(\alpha_1)+\wt(\alpha_2)=0.$$
 Notice that $K_f(\alpha_1, \alpha_2)\in \C[[u]]$, by Lemma \ref{dg}, $K_f$ preserves the weight, $\wt(u)=1$, so $K_f(\alpha_1, \alpha_2)\in \C$.
\end{proof}

\subsubsection{From Getzler-Gauss-Mannin system to B-model invariants}\label{GGM to inv}

In \cite{LLS}, the authors develop a perturbative method to compute primitive form and define LG B model invariants. Set $\delta=mw_1w_2-w_1-w_2+1$,
consider the good basis in Proposition \ref{canonical basis},
 \[\mathscr{B}=\{\phi_0dxdy(=1dxdy), \ldots, \phi_{\delta-1}dxdy, 1_\sigma, \ldots, 1_{\sigma^{m-1}}\},\] and $\{\tau_0, \ldots, \tau_{\delta-1}, s_1, \ldots, s_{m-1}\}$ are variables corresponding to them. One do the computation of following:
\begin{description}
  \item[Step 1] Find the $\nabla^{GM}$-flat sections $\widetilde{\phi_idxdy}$ and $\widetilde{1_{\sigma^j}}$ of $\nabla^{GM}$ with the leading term $\phi_i, 1_{\sigma^j} \in \mathscr{B}$;
  \item[Step 2] There is a unique splitting:
  \begin{equation}\label{splitting of primitive}
  	  \widetilde{1dxdy}=\widetilde{\phi_0dxdy}=\xi_+-\mathcal{J},
  \end{equation}
  where $\xi_+\in \mathscr{B}[u][[\bm{\tau}, \mathbf{s}]]$, $\mathcal{J}\in u^{-1}\widetilde{\mathscr{B}}[u^{-1}][[\bm{\tau}, \mathbf{s}]]$, $\widetilde{\mathscr{B}}:=\{\widetilde{\phi_0dxdy}, \ldots, \widetilde{1_{\sigma^{m-1}}}\}$.
  \item[Step 3] Write down $\mathcal{J}$ explicitly as:
  \begin{equation}\label{big J}
  	 \mathcal{J}=(-u)^{-1}J_{-1}(\bm{\tau}, \mathbf{s})+(-u)^{-2}J_{-2}(\bm{\tau}, \mathbf{s})+\cdots,
  \end{equation}
  set $\widehat{\tau}_i(\bm{\tau}, \mathbf{s})$ and $\widehat{s}_j(\bm{\tau}, \mathbf{s})$ be the coefficient of $\widetilde{\phi_idxdy}$ and $\widetilde{1_{\sigma^j}}$ in $J_{-1}(\bm{\tau},\bm{s})$ respectively. By Lemma \ref{leading term of primitive}, we have
  \[\widehat{\tau}_i(\bm{\tau}, \mathbf{s})=\tau_i+o(\bm{\tau}, \mathbf{s}), \quad \widehat{s}_j(\bm{\tau}, \mathbf{s})=s_j+o(\bm{\tau}, \mathbf{s}),\]
  which is invertible. The inverse function is
   \[\tau_i(\widehat{\bm{\tau}}, \widehat{\bm{s}})=\widehat{\tau}_i+o(\widehat{\bm{\tau}}, \widehat{\bm{s}}) , \quad s_j(\widehat{\bm{\tau}},  \widehat{\bm{s}})=\widehat{s_i}+o(\widehat{\bm{\tau}}, \widehat{\bm{s}}).\]
    \item[Step 4] Substituting $\tau_i(\widehat{\bm{\tau}}, \widehat{\bm{s}})$ and $\widehat{s}_j(\bm{\tau}, \mathbf{s})$ into $J_{-2}(\bm{\tau}, \mathbf{s})$, we obtain a $\mathscr{B}$-valued function $J_{-2}(\widehat{\bm{\tau}}, \widehat{\bm{s}})=J_{-2}(\bm{\tau}(\widehat{\bm{\tau}}, \widehat{\bm{s}}), \bm{s}(\widehat{\bm{\tau}}, \widehat{\bm{s}}))$, which is defined to be the generating function of B-model LG invariants: for any $v\in \mathscr{B}$, the coefficient of $v$ in $J_{-2}(\widehat{\bm{\tau}}, \widehat{\bm{s}})$ is
 \begin{align*}
  \sum_{n\geq 2}\frac{1}{n!}\<v^\vee, \underbrace{\xi, \ldots, \xi}_{n}\>^B.
 \end{align*}
 where $\xi=\sum_i \widehat{\tau_i}\phi_idxdy+\sum_j \widehat{s_j}1_{\sigma^j}$, $v^\vee$ is the dual of $v$ with respect to $K_f$.
\end{description}

\begin{remark}\label{rmk2}
\begin{enumerate}
	\item Here $\xi_+$ is called \textit{categorical primitive form} in \cite{CLT}. And $\mathcal{J}$ is called \textit{big J-function}, $(\widehat{\bm{\tau}}, \widehat{\bm{s}})$ is called \textit{flat coordinate}.
\item Our perturbation method is slightly different from that in \cite{LLS}. In fact, for $(W, \<1\>)$, our Guass-Manin system differs from that in \cite{LLS} by $u\leftrightarrow -u$, see \cite{Shk2}. This is why $(-u)^k$ appear in \eqref{big J}. To obtain the equivalence, set $W_{\bm{\tau}}$ be the miniversal deformation of $W$, change $u$ to $-u$ and perform $\exp{(\frac{W_{\bm{\tau}}-W}{u})}$ onto \eqref{splitting of primitive}, we will get \cite[Corollary 4.20]{LLS}(see also \cite[Theorem 3.7]{LLSS}).
\end{enumerate}
  \end{remark}

\subsubsection{Equivalence with categorical Saito theory}

In \cite{Tu1, Tu2}, Junwu Tu propose a construction of Landau-Ginzburg B model for $(W, G)$, which is called categorical Saito theory. Here we will prove the equivalence between Tu's construction and ours in the case $(x^{mw_1}+y^{mw_2}, \Z_m)$.

The construction of categorical Saito theory starts with a smooth cyclic $A_\infty$-algebra $A^{W,G}$. $A^{W,G}$ is a minimal model\footnote{This fact is only proved for the case $G=\<1\>$ in \cite[Section 3]{Tu1}. However, since $G$ is finite Abelian, we can use the average trick to make the $A_\infty$ quasi-isomorphism between $A^{W, \<1\>}$ and $DR_{W, \<1\>}$ $G$-invariant, and use \cite[(4.8)]{Seidel} to produce an $A_\infty$ quasi-isomorphism between $A^{W, G}=A^{W, \<1\>}\rtimes G$ and $DR_{W, G}=DR_{W, \<1\>}\rtimes G$.} of the DGA $DR_{W,G}$ in  Appendix \ref{higher pairing}, obtained by Kontsevich's quantization formula\cite{Kon}. In \cite{Tu2}, Tu construct a miniversal deformation $\mathscr{A}(\bm{\tau}', \bm{s}')$ of $A^{W, G}$ via an algebraic version of Bogomnolov-Tian-Todorov theorem. And the Gauss-Manin system on $\hp_\bullet^c(\mathscr{A}(\bm{\tau}', \bm{s}'))$ is constructed via the same method as that in Section \ref{section:GGM connection} and Section \ref{section: higher residue}.

Recall that in Appendix \ref{higher pairing}, we obtained another minimal model $\widetilde{A}^{W, G}:=\mathfrak{A}(\bm{\tau},\bm{s})|_{\bm{\tau}, \bm{s}=0}$, and the miniversial deformation $\mathfrak{A}(\bm{\tau},\bm{s})$ via homological perturbation lemma.  Since $A^{W, G}$ and $\widetilde{A}^{W, G}$ are both minimal models of $DR_{W,G}$, we have
\begin{lemma}
	$A^{W, G}$ and $\widetilde{A}^{W, G}$ are $A_\infty$ quasi-isomorphic. 
\end{lemma}

Via the above $A_\infty$ isomorphism, we can transform the deformation  $\mathfrak{A}(\bm{\tau},\bm{s})$ from $\widetilde{A}^{W, G}$ to $A^{W, G}$, which we still denote by $\mathfrak{A}(\bm{\tau},\bm{s})$. Now we have two different miniversal deformations on $A^{W, G}$: $\mathscr{A}(\bm{\tau}', \bm{s}')$ and $\mathfrak{A}(\bm{\tau},\bm{s})$.
\begin{lemma}
	After an appropriate coordinate change $(\bm{\tau}', \bm{s}')\leftrightarrow (\bm{\tau}, \bm{s})$, $\mathscr{A}(\bm{\tau}', \bm{s}')$ and $\mathfrak{A}(\bm{\tau},\bm{s})$ are $A_\infty$ isomorphic.
\end{lemma}
\begin{proof}
	This is a standard argument in deformation theory. We have two different Maurer-Cartan elements $\mathfrak{m}(\bm{\tau}, \bm{s})$ and  $\mathfrak{m}'(\bm{\tau}', \bm{s}')$ in the DGLA $(C^\bullet(A^{W, G}), d:=b_{Hoch}, \{,\})$ corresponding to $\mathfrak{A}(\bm{\tau},\bm{s})$ and $\mathscr{A}(\bm{\tau}', \bm{s}')$ respectively. For simplifying notation, we do not consider the variable $\bm{s}$ and $\bm{s}'$ here. Expand $\mathfrak{m}(\bm{\tau})$ and  $\mathfrak{m}'(\bm{\tau}')$ as
	\begin{align*}
		\mathfrak{m}(\bm{\tau})&=\sum_{i}\tau_i m_i+\sum_{i, j}\tau_i\tau_jm_{i,j}+\sum_{i, j, k}\tau_i\tau_j\tau_k m_{i,j, k}+\cdots\\
		\mathfrak{m}'(\bm{\tau}')&=\sum_{i}\tau_i' m_i'+\sum_{i, j}\tau_i'\tau_j'm_{i,j}'+\sum_{i, j, k}\tau_i'\tau_j'\tau_k'm_{i,j, k}'+\cdots.
	\end{align*}
	Since $\mathfrak{m}$ and $\mathfrak{m}'$ are both miniversal, $[m_i]$s and $[m_i']$s are both basis of $\hh^\bullet(A^{W, G})$. WLOG, we assume $[m_i]=[m_i']$, otherwise we modify the coordinate $\bm{\tau}$ via the transition matrix between $[m_i]$s and $[m_i']$s. For any $i$, we can find $h_i$ such that
	\[d h_i=m_i-m_i'.\]
	Now we perform the gauge transformation on $\mathfrak{m}(\bm{\tau})$,
	$$\mathfrak{m}\mapsto \exp(\sum_k\tau_k h_k)\ast\mathfrak{m}$$
	where $\exp(h)\ast a:=\exp(\ad(h))a-\frac{\exp(\ad(h)-1)}{\ad(h)}dh$. After doing that, we have $m_i=m_i'$,

	Since $\mathfrak{m}(\bm{\tau})$ and  $\mathfrak{m}'(\bm{\tau}')$ are Maurer-Cartan elements, we have
	\begin{align*}
		dm_{i,j}=-\frac{1}{2}(\{m_i, m_j\}+\{m_j, m_i\}),\quad dm_{i,j}'=-\frac{1}{2}(\{m_i', m_j'\}+\{m_j', m_i'\}).
	\end{align*}
	By $m_i=m_i'$, We have $d(m_{i,j}-m_{i,j}')=0$. Suppose 
	\[[m_{i,j}-m_{i,j}']=\sum_{k}a^k_{i,j}[m_k]\]
	then after a coordinate change $\tau_k\mapsto \tau_k-\sum_{i, j}a^k_{i,j}\tau_i\tau_j$, we have $[m_{i,j}-m_{i,j}']=0$. Then we can find $h_{i,j}$ such that 
	\[d h_{i, j}=m_{i, j}-m_{i,j}'.\]
	 Then we perform the gauge transformation
	$$\mathfrak{m}\mapsto \exp(\sum_{i,j}\tau_i\tau_j h_{i,j})\ast\mathfrak{m}.$$
	Now we have $m_{i,j}=m_{i,j}'$.
	
	Then we can analyze $m_{i,j,k}$. By the Maurer-Cartan equation we still have $d(m_{i, j, k}-m_{i, j, k}')=0$. After a coordinate change, we still can find $h_{i,j,k}$s to construct a gauge transformation.  Playing the  game again and again, finally we know $\mathfrak{m}(\bm{\tau})$ and  $\mathfrak{m}'(\bm{\tau}')$ are gauge-equivalent after an appropriate coordinate change. By \cite[Section 3]{Seidel}, $\mathscr{A}(\bm{\tau}', \bm{s}')$ and $\mathfrak{A}(\bm{\tau},\bm{s})$ are $A_\infty$ isomorphic.
\end{proof}
By \cite[Theorem 3.32]{Sheridan}, we have
\begin{lemma}
	After an appropriate coordinate change $(\bm{\tau}', \bm{s}')\leftrightarrow (\bm{\tau}, \bm{s})$, there exists an isomorphism between $\hp^c_\bullet(\mathfrak{A}(\bm{\tau},\bm{s}))$ and $\hp^c_\bullet(\mathscr{A}(\bm{\tau}', \bm{s}'))$, and it is compatible with the Gauss-Manin-Getzler connection $\nabla^{GM}$.
\end{lemma}

In \cite[Theorem 3.1]{Tu2}, Tu prove that there exists a canonical $G_W$-equivariant good splitting $s: \hh_\bullet(MF_G(W))\rightarrow\mathrm{HC}^-_\bullet(MF_G(W))$. 
One can check that the good basis $\mathscr{B}$ in Proposition \ref{canonical basis} induces exactly the canonical splittings as follow (the degree in \cite{Tu2} differs with the weight in \eqref{wt of hoch} by a factor $-1/2$, and $G_W$-action in \cite{Tu2} is $\rho_1$ in \eqref{G_W action on hoch}).
\[s(1_g)=1_g, \quad s(\phi_idxdy)=\phi_idxdy.\]
 And the perturbation scheme in Section \ref{GGM to inv} is  independent of the choice of flat coordinate $(\bm{\tau}, \bm{s})$, so our B-model invariants coincides with that of categorical Saito theory.

\section{Main result: Landau-Ginzburg mirror symmetry}

\subsection{Genus zero mirror symmetry}
The invariant $\<\alpha_1, \alpha_2, \ldots, \alpha_n\>^{A(B)}$ defined in the above section is called  \textit{invariant with n insertions} of A(B) model. The remaining part of this paper is devoted to prove the following mirror theorem.
\begin{theorem}\label{main thm}
	Suppose $(W, G)$ as in Example \ref{main example}. For $n\geq 3$, $\alpha_i\in \mathscr{H}_{W, G}$, $1\leq i\leq n$, with the choice of good basis in Proposition \ref{canonical basis}, we have
	\[\<\alpha_1, \alpha_2, \ldots, \alpha_n\>^A=(-1)^{n-1}\<\Phi(\alpha_1), \Phi(\alpha_2), \ldots, \Phi(\alpha_n)\>^B.\]
\end{theorem}

Here we explain our strategy of the proof. In Section \ref{common properties} , we prove several properties simultaneous holds in A and B side. In Section \ref{iso of FA}, we prove the Frobenious algebra structures induced by A and B model are isomorphism. In Section \ref{WDVV reconstruction},  we finds the above isomorphism and  properties can help us to express any A(B) invariant into an algebraic combination of some specific invariants with four insertions. In Section \ref{computation on B model} and \ref{computation on A model}, we compute and match these specific invariants from A and B model.

\section{Common properties}\label{common properties}
In this section we prove some common properties holds in A and B model sides. For simplicity, we only state and prove these properties for $W=x^{mw_1}+y^{mw_2}$.
\subsection{A model}  
\begin{proposition}(WDVV equation)\label{WDVVeq} Define the set $\alpha_K$ as $\{\alpha_i|i\in K\}$, then
  \begin{align*}
 \sum_{I\bigsqcup J=K; \delta}\<\gamma_1, \gamma_2, \alpha_I, \delta\>^A\cdot \<\delta^\vee, \gamma_3, \gamma_4, \alpha_J\>^A=
\sum_{I\bigsqcup J=K; \delta}\<\gamma_1, \gamma_3, \alpha_I, \delta\>^A\cdot\<\delta^\vee, \gamma_2, \gamma_4, \alpha_J\>^A,
\end{align*}
 where $\delta^\vee$ is the dual of $\delta$ with respect to the pairing $\eta^A$.
\end{proposition}
\begin{proof}
	By \cite{PV2}, Polshchuk-Vaintrob theory is a cohomological field theory. The proof of WDVV equation is a standard argument due to Konstevich-Manin\cite{KM}. 
\end{proof}

  \begin{lemma}(String equation)\label{metric axiom}
  	Set $1_J:=1|J\>\in \mathscr{H}_{W, G}$, then for arbitrary  $\alpha_1, \ldots, \alpha_n \in \mathscr{H}_{W, G}$, we have
  	\begin{align*}
  		&\<1_J, \alpha_1, \ldots, \alpha_n\>^A=0, \quad \text{for $n\geq 3$;}\\
  		&\<1_J, \alpha_1, \alpha_2\>^A=\eta^A(\alpha_1, \alpha_2).
  	\end{align*}
  	Here $\eta^A$ is a pairing defined as following, for $\alpha_1=f_1\Omega_g|\Theta(g)\>$, $\alpha_2=f_2\Omega_h|\Theta(h)\>$, then
	\begin{align}\label{A model pairing}
	\eta^A(\alpha_1, \alpha_2):=\left\{
        \begin{array}{ll}
        w((\zeta_\bullet)_*\alpha_1, \alpha_2)_g, & \hbox{$g=h^{-1}$;} \\
          0, & \hbox{otherwise.}
        \end{array}
        \right.
\end{align}
where $(\zeta_\bullet)_*: Jac(W_g)\Omega_g\rightarrow Jac(W_g)\Omega_g$ is the isomorphism induced by the automorphism $x_i\rightarrow e^{q_i\pi \sqrt{{-1}}}x_i$ of $\C[\mathbf{x}]$, and $ w(f_1d\Omega_g, f_2d\Omega_g)_g=(-1)^{\binom{\dim V_g}{2}}\mathrm{Res}_0(f_1\cdot f_2)$.
  \end{lemma}
  \begin{proof}
  	This is \cite[Proposition 5.4.2 and Lemma 6.1.1]{PV2}.
  \end{proof}

Recall that $W$ is quasi-homogenous with the weight $wt(x_i)=q_i$, which induces the weight of the form $fdxdy\in Jac(W)\Omega$. Suppose $\Theta(\gamma)=(\Theta_x, \Theta_y)$, then degree of $\omega|\Theta(\gamma)\>$ is defined as
  \begin{equation}
  	\deg^A(fdxdy|\Theta(\gamma)\>):=wt(fdxdy)+(\Theta_x-q_x)+(\Theta_y-q_y).
  \end{equation}

\begin{lemma}{(Homogeneity axiom)}\label{dim}
  If $\<\alpha_1, \alpha_2, \cdots, \alpha_n\>^A\neq 0$, then
  $$\deg^A\alpha_1+\deg^A\alpha_2+\cdots+\deg^A\alpha_n=c_W-3+n.$$
  where $c_W=2-\frac{2}{mw_1}-\frac{2}{mw_2}$ is the central charge of $W$.
\end{lemma}
  \begin{proof}
  	By Lemma \ref{state-Chern character}, the state space $\mathscr{H}_{W, G}$ is generated by the Chern characters of Koszul matrix factorizations $E_a$. This lemma is a special case of \cite[Corollary 5.6.5]{PV2}.
  \end{proof}

\begin{lemma}{(Selection rule)}\label{intdeg}
 Suppose $\alpha_i$ lies in the sector $\mathscr{H}_{\gamma_i}$, $\Theta(\gamma_i)=(\Theta_x^{(i)}, \Theta_y^{(i)})$. If $\<\alpha_1, \alpha_2, \cdots, \alpha_n\>^A\neq 0$, a, then
  \begin{align}
    \frac{n-2}{mw_1}-\sum_{i=1}^n\Theta_x^{(i)}\in\mathbb{Z},\label{intdegx}\\
    \frac{n-2}{mw_2}-\sum_{i=1}^n\Theta_y^{(i)}\in\mathbb{Z}\label{intdegy}
  \end{align}
\end{lemma}
\begin{proof}
	By definition, the invariant $\<\alpha_1, \alpha_2, \cdots, \alpha_n\>^A$ is an integral over $\W_{g, n}^{rig}(\gamma_1, \cdots, \gamma_n)$, which is the moduli space of rigidified W-spin structure. Suppose $(\cC, \cL_1, \cL_2)$ is one W-spin curve in this moduli space. By \eqref{W-spin iso}, we have 
	\[\deg \cL_i= \frac{n-2}{mw_i}, \quad i=1,2. \]
	 Consider the projection $\pi$ from the stack $\cC$ to the coarse moduli space $C$. Notice the monodromy of $\cL_1\oplus\cL_2$ on each marked point $p_j$ is $\gamma_j$.  Then the degree of line bundle $L_1=\pi_*\cL_1$ is 
	 \[ \frac{n-2}{mw_1}-\sum_{i=1}^n\Theta_x^{(i)}.\]
	 Since $L_1$ is a line bundle on a smooth curve, $\deg L_1\in \Z$ if $\W_{g, n}^{rig}(\gamma_1, \cdots, \gamma_n)$ is not empty. A similar argument on $L_2$ will give us the second statement.
\end{proof}

  The $G_W$-action on $\mathbb{A}^2$ induces a $G_W$-action on $\mathbb{C}[x, y]$, which  further induces an action on $Jac(W_\gamma)\Omega_\gamma$ and $\mathscr{H}_{W, G}$. For this $G_W$-action, we have
  \begin{lemma}($G_W$-invariance)\label{GI} For arbitrary $g\in G_W$,
    $$\<\alpha_1, \alpha_2, \ldots, \alpha_n\>^A=\<g(\alpha_1), g(\alpha_2), \ldots, g(\alpha_n)\>^A.$$
  \end{lemma}
  \begin{proof}
  	By \cite[Remark 5.1.4]{PV2}, $F^{\overline{\gamma}}_*$ in \eqref{F_gamma} is $G_W$-invariant with the trivial $G_W$-action on $H^*(\S, \C)$.
  	
  	We explain the idea here, which we will also use in the proof of Lemma \ref{emb1} and Lemma \ref{S2 invariance} below. There is a natural $\prod_{i=1}^n G_W$-action on $\mathbb{A}^{\overline{\gamma}}$, which induces a $G_W$-action on $\mathbb{A}^{\overline{\gamma}}$ via the diagonal embedding $G_W\subset \prod_{i=1}^n G_W$. And there is also a fiberwise $G_W$-action on the vector bundle $\oplus_{j=1}^N A_j$, and also on the total space $X$. Notice that $Z: X\rightarrow \mathbb{A}^{\overline{\gamma}}$ is $G_W$-invariant. 
  	
  	For arbitrary  $g\in G_W$, the $g$-action induces endofunctors $g*$ on $MF(\mathbb{A}^{\overline{\gamma}}, W_{\overline{\gamma}})$ and $X$. By Corollary \ref{action on Hoch}, the induced $g^*$-action on the Hochschild homology $\hh_{\bullet}(MF(\mathbb{A}^{\overline{\gamma}}, W_{\overline{\gamma}}))$ is just the $g$-action on $\otimes_{i=1}^n \mathscr{H}_{\gamma_i}$ induces by the rescaling $x_i\mapsto e^{2\pi \Theta_i(g)\sqrt{-1}}x_i$. On the other hand,   By \cite{PV2}, the fundamental matrix factorization $\mathbf{PV}$ is $G_W$-equivariant, so 
  	\[g^*(\mathbf{PV}\otimes Z^*(\overline{E}))=\mathbf{PV}\otimes Z^*\circ g^*(\overline{E}).\]
  	Since $g$ acts on $X$ fiderwisely, for arbitrary complex $\overline{C}$ on $X$, $p_*g^*(\overline{C})$ and $p_*\overline{C}$ are quasi-isomorphic. So the Fourier-Mukai transformation $F^{\overline{\gamma}}$ is $g$-invariant
  	  	\[F^{\overline{\gamma}}\circ g^*(\overline{E})=F^{\overline{\gamma}}(\overline{E}),\]
  	  	and the induced map $F^{\overline{\gamma}}_*$ on Hochschild homology is also $g$-invariant.  
  \end{proof}

 \begin{lemma}(Embedding lemma)\label{emb}
    Consider the  natural embedding of state spaces
    $$i: (\mathscr{H}_{W, G})^{G_W}=\bigoplus_{\gamma\in G}(Jac(W_\gamma)\Omega_\gamma)^{G_W}\hookrightarrow \mathscr{H}_{W, G_W}$$
    For $\alpha_i\in (\mathscr{H}_{W, G})^{G_W}$, we have    $$\<\alpha_1, \alpha_2, \ldots, \alpha_n\>^A_{(W, G)}=\<i(\alpha_i), i(\alpha_2), \ldots, i(\alpha_n)\>^A_{(W, G_W)}.$$
  \end{lemma}
  \begin{proof}
  	The proof is given in Appendix \ref{proof of embedding lemma}.
  \end{proof}

  \begin{remark}
      All the above properties also holds for FJRW theory. WDVV equation is by the fact that FJRW theory is a cohomological field theory \cite[Theorem 4.4.2]{FJR}. String equation is by \cite[Theorem 4.1.8(7)]{FJR} Homogeneity axiom is by \cite[Theorem 4.1.8(1)]{FJR}. Selection rule is by \cite[Proposition 2.2.8]{FJR}. $G_W$-invariance is by \cite[Theorem 4.1.8(10)]{FJR}. Embedding lemma is by \cite[Proposition 4.1.7]{FJR} and the same discussion of moduli space of genus zero rigidified $W$-spin curve in Appendix \ref{proof of embedding lemma}. As a result, Theorem \ref{recon} also holds for FJRW theory. 
  \end{remark}

 \subsection{B-model} In the following we prove the counterpart of the above lemma in B model. Firstly, we use Krawitz mirror map $\Phi$ in Lemma \ref{mirror map} to relate state spaces of A and B model and list some data,  which will be used in the WDVV reconstruction. 
In Table \ref{table 1}, the elements of A and B model in the same line are transformed to each other via Krawitz' mirror map. Furthermore, their data  is exactly the same:
\begin{table}[htbp]
\centering
\caption{Data comparison between A and B model}
\label{table 1}
\begin{tabular}{c|c|c|c|c}
  \hline
  B model & A model & degree& $(\Theta_x, \Theta_y)$ & $G_W$-action \\
  \hline
  $1|(\frac{a}{m}, \frac{m-a}{m})\>$ & $x^{aw_1-1}y^{(m-a)w_2-1}dxdy|(0, 0)\>$ & $1-\frac{1}{mw_1}-\frac{1}{mw_2}$&$(0, 0)$ & $(\frac{ra}{m}, \frac{s(m-a)}{m})$ \\
  $x^ay^bdxdy|(0, 0)\>$ & $1|(\frac{a+1}{mw_1}, \frac{b+1}{mw_2})\>$ & $\frac{a}{mw_1}+\frac{b}{mw_2}$&$(\frac{a+1}{mw_1}, \frac{b+1}{mw_2})$ & trivial \\
  \hline
\end{tabular}
\end{table}

\begin{proposition}(WDVV equation)\label{WDVVeq-B} Define the set $\alpha_K$ as $\{\alpha_i|i\in K\}$, then
  \begin{align*}
 \sum_{I\bigsqcup J=K; \delta}\<\gamma_1, \gamma_2, \alpha_I, \delta\>^A\cdot \<\delta^\vee, \gamma_3, \gamma_4, \alpha_J\>^B=
\sum_{I\bigsqcup J=K; \delta}\<\gamma_1, \gamma_3, \alpha_I, \delta\>^A\cdot\<\delta^\vee, \gamma_2, \gamma_4, \alpha_J\>^B,
\end{align*}
 where $\delta^\vee$ is the dual of $\delta$ with respect to the pairing $\eta^B$.
\end{proposition}
\begin{proof}
The original idea is in \cite{LLSS}. We start with the splitting in \eqref{splitting of primitive},
$$\widetilde{1dxdy}=\xi_+-\mathcal{J}.$$
Set $\mathcal{H}_+:= \mathscr{B}[u][[\bm{\tau}, \mathbf{s}]]$, $\mathcal{H}_-:= u^{-1}\widetilde{\mathscr{B}}[u^{-1}][[\bm{\tau}, \mathbf{s}]]$. Define $\mathfrak{B}:=\mathcal{H}_+\cap u\mathcal{H}_-\simeq \mathscr{B}[[\bm{\tau}, \bm{s}]]$. For simplifying the notation, we do not consider the twisted elements $1_{\sigma^j}$ and the variables $s_j$, however the following argument is easily generalized to the case involving the.twisted part.

 Now we take $u\partial_{\widehat{\tau}_\beta}$ on both sides of the splitting, where $\widehat{\bm{\tau}}$ is the flat coordinate (see Remark \ref{rmk2}). We have
 \begin{align*}
 	u\partial_{\widehat{\tau}_\beta}\widetilde{1dxdy}&=u\partial_{\widehat{\tau}_\beta}\xi_+-u\partial_{\widehat{\tau}_\beta}\mathcal{J}\\
 	&=u\partial_{\widehat{\tau}_\beta}\xi_++\sum_{\alpha, n}(-u)^{-n+1}\left(\partial_{\widehat{\tau}_\beta}J_{-n}^{\alpha}(\bm{\tau})\cdot\widetilde{\phi_\alpha dxdy}+J_{-n}^{\alpha}(\bm{\tau})\partial_{\widehat{\tau}_\beta}\widetilde{\phi_\alpha dxdy}\right).
 \end{align*}
By definition of $\mathcal{J}$, we know $uD_\beta\mathcal{J}:=-\sum_{\alpha, n}(-u)^{-n+1}\left(\partial_{\widehat{\tau}_\beta}J_{-n}^{\alpha}(\bm{\tau})\cdot\widetilde{\phi_\alpha dxdy}\right)\in u\mathcal{H}_-$.

We denote $R_{\beta}(\bm{\tau}, u):=R_{\partial_{\widehat{\tau}_\beta}}(\bm{\tau}, u)$ in Lemma \ref{R-matrix}. Via the fact that $\widetilde{\phi_\alpha dxdy}$ is $\nabla^{GM}$-flat, we have:
$$R_{\beta}(\bm{\tau}, u)(\widetilde{1dxdy})=u\partial_{\widehat{\tau}_\beta}\xi_++\sum_{\alpha, n}(-u)^{-n}\left(-u\partial_{\widehat{\tau}_\beta}J_{-n}^{\alpha}(\bm{\tau})\widetilde{\phi_\alpha dxdy}-J_{-n}^{\alpha}(\mathbf{s})R_{\beta}(\bm{\tau}, u)(\widetilde{\phi_\alpha dxdy})\right).$$
Since $u\partial_{\widehat{\tau}_\beta}\xi_+\in \mathcal{H}_+$, and
$$R_{\beta}(\bm{\tau}, u)(\widetilde{1dxdy})+\sum_{\alpha, n}(-u)^{-n}\left(J_{-n}^{\alpha}(\bm{\tau})R_{\beta}(\bm{\tau}, u)(\widetilde{\phi_\alpha dxdy})\right)=R_{\beta}(\bm{\tau}, u)(\xi_+)\in \mathcal{H}_+,$$
we have
\begin{align}\label{pJ}
\sum_{\alpha, n}(-u)^{-n+1}\left(\partial_{\widehat{\tau}_\beta}J_{-n}^{\alpha}(\bm{\tau})\widetilde{\phi_\alpha}\right)=R_{\beta}(\bm{\tau}, u)(\xi_+)-u\partial_{t_\beta}\xi_+,
\end{align}
so $uD_\beta\mathcal{J}\in \mathcal{H}_+$. So $uD_\beta\mathcal{J}\in \mathfrak{B}$. Since
$$-uD_\beta\mathcal{J}=\widetilde{\phi_\beta}+\text{terms containing $\bm{\tau}, u$},$$
$uD_\beta\mathcal{J}$ form a $\C[[\bm{\tau}]]$-basis of $\mathfrak{B}$.

By acting $-u\partial_{\widehat{\tau}_\gamma}$ on both side of \eqref{pJ}, we have
  \begin{align}\label{ppJ}
  \sum_{\alpha, n}(-u)^{-n+2}\left(\partial_{\widehat{\tau}_\gamma}\partial_{\widehat{\tau}_\beta}J_{-n}^{\alpha}(\bm{\tau})\cdot\widetilde{\phi_\alpha}\right)=&\sum_{\alpha, n}(-u)^{-n+1}\left(\partial_{\widehat{\tau}_\beta}J_{-n}^{\alpha}(\bm{\tau})R_\gamma(\bm{\tau}, u)(\widetilde{\phi_\alpha})\right)\nonumber\\
  &-u\partial_{\widehat{\tau}_\gamma}\left(R_{\beta}(\bm{\tau}, u)(\xi_+)-u\partial_{\widehat{\tau}_\beta}\xi_+\right)
  \end{align}
By a similar argument, we know $u^2D_\gamma D_\beta\mathcal{J}:=\sum_{\alpha, n}(-u)^{-n+2}\left(\partial_{\widehat{\tau}_\gamma}\partial_{\widehat{\tau}_\beta}J_{-n}^{\alpha}(\bm{\tau})\cdot\widetilde{\phi_\alpha}\right)\in\mathfrak{B}$, then there exits $A_{\gamma\beta}^{\alpha}(\bm{\tau})$, such that:
\begin{align}\label{QE}
  u^2D_\gamma D_\beta\mathcal{J}=-\sum_{\alpha}uA_{\gamma\beta}^{\alpha}(\mathbf{\bm{\tau}(\widehat{\bm{\tau}})})D_\alpha\mathcal{J}.
\end{align}
By comparing the coefficient of $u^0\widetilde{\phi_{\alpha}dxdy}$ of \eqref{QE}, we have
\begin{align}\label{3pt}
A_{\gamma\beta}^{\alpha}(\widehat{\bm{\tau}})=\sum_i\frac{1}{i!}\<\phi^\alpha, \phi_\gamma, \phi_\beta, \underbrace{\xi, \ldots, \xi}_{i}\>^B,
\end{align}
where $\xi=\sum_{\epsilon}\widehat{\tau}_\epsilon\phi_\epsilon$.

Let $\mathcal{A}_{\gamma}$ denote the following linear transformation on $\mathfrak{B}$:
$$\mathcal{A}_{\gamma}(\widehat{\bm{\tau}}): uD_\beta\mathcal{J}\mapsto \sum_{\alpha}A_{\gamma\beta}^{\alpha}(\mathbf{\bm{\tau}(\widehat{\bm{\tau}})})uD_\alpha\mathcal{J}.$$
And define a connection $\nabla^Q$ as:
$$\nabla^Q_{\partial_{\widehat{\tau}_\gamma}}:=\partial_{\widehat{\tau}_\gamma}-\frac{1}{u}\cdot\mathcal{A}_{\gamma}.$$
By \eqref{QE}, we know $\nabla^Qs=0$ has linear independent solutions $\{uD_\beta\mathcal{J}\}$, so $\nabla^Q$ is flat,
\begin{align}
  [\nabla^Q_{\partial_{\widehat{\tau}_\gamma}}, \nabla^Q_{\partial_{\widehat{\tau}_\beta}}]=0 \quad \text{on $\mathfrak{B}$}.
\end{align}

Especially, we have
\begin{align}\label{ass}
A_{\gamma\delta}^{\alpha}A_{\beta\alpha}^\epsilon=A_{\beta\delta}^{\alpha}A_{\gamma\alpha}^{\epsilon}.
\end{align}

Combining \eqref{3pt} and \eqref{ass},  and comparing the coefficients in the formal power series between two hand-sides in \eqref{ass}, we prove Proposition \ref{WDVVeq}.  
\end{proof}
\begin{remark}\label{QC}
$\nabla^Q$ is called quantum connection or Dubrovin connection. One may be curious about the relation between $\nabla^Q$ and $\nabla^{GM}$. Indeed, since $uD_{\alpha}\mathcal{J}, u^2D_{\beta}D_{\gamma}\mathcal{J}\in B[u][[\mathbf{s}]]$, by comparing the $u^0$-term in \eqref{ppJ}, we have
\begin{align}\label{QCGM}
\mathcal{A}_{\gamma}(\widehat{\bm{\tau}},\widehat{\bm{s}})=R_{\gamma}(\bm{\tau}(\widehat{\bm{\tau}},\widehat{\bm{s}}), \bm{s}(\widehat{\bm{\tau}},\widehat{\bm{s}}))\big|_{u=0},
\end{align}
where $R_\gamma$ is the linear operator in Lemma \ref{R-matrix}.
\end{remark}

   \begin{lemma}(String equation)\label{metric axiom-B}
  	For arbitrary  $\alpha_1,\ldots, \alpha_n\in \mathscr{H}_{W, G}$, we have
  \begin{align*}
  		&\<1dxdy, \alpha_1, \ldots, \alpha_n\>^B=0, \quad \text{for $n\geq 3$;}\\
  		&\<1dxdy, \alpha_1, \alpha_2\>^B=\eta^B(\alpha_1, \alpha_2).
  	\end{align*}
  	Here $\eta^B$ is the pairing defined in Proposition \ref{hpairing}.  \end{lemma}
  \begin{proof}
 By \eqref{3pt}, it is equivalent to prove \[\mathcal{A}_{\partial_{\widehat{\tau}_0}}(1_{\sigma^j})=1_{\sigma^j}, \quad \mathcal{A}_{\partial_{\widehat{\tau}_0}}(\phi_kdxdy)=\phi_kdxdy.\] Here we only prove the first equality and the second one is proved similarly. 
 By \eqref{QCGM}, 
\begin{equation*}
	\mathcal{A}_{\partial_{\widehat{\tau}_0}}(1_{\sigma^j})=R_{\partial_{\widehat{\tau}_0}}(1_{\sigma^j})\big|_{u=0}=\Big[\sum_a \frac{\partial s_a}{\partial\widehat{\tau}_0}R_{\partial_{s_a}}(1_{\sigma^j})+\sum_b\frac{\partial \tau_b}{\widehat{\tau}_0}R_{\partial_{\tau_b}}(1_{\sigma^j})\Big]\Big|_{u=0}.
\end{equation*}
By Lemma \ref{GMh}, $\wt(\widehat{\tau}_0)=\wt(\tau_0)=1$, then \[\frac{\partial s_a}{\partial\widehat{\tau}_0}=0, \quad \frac{\partial \tau_b}{\widehat{\tau}_0}=\delta_{b,0}.\]
So
\[	\mathcal{A}_{\partial_{\widehat{\tau}_0}}(1_{\sigma^j})=R_{\partial_{\tau_0}}(1_{\sigma^j})\big|_{u=0}.\]
The chain representations $\hb_i$ for $[1_{\sigma^{i}}]\in \jac(W_{\sigma^i})$ can be written in the following forms,
\[
\hb_i  = \hb^{(0)}_i + \hb^{(2)}_i +\cdots,
\]
where $\hb^{(p)}_i\in C_{p}(\bar{A},A[G])_G[[\bm{\tau},\bm{s}]][u]$, $\beta_i^{(0)}=1_{\sigma^i}$. Similar as in the proof of Lemma \ref{leading term of primitive}, it suffices to calculate
\[-\bm{b}(\bm{\tau},\bm{s})\{\partial_{\tau_0}(b(\bm{\tau},\bm{s}))\}(\hb^{(0)}_i).\]
By Lemma \ref{dg}, $\wt(b_0(\bm{\tau}, \bm{s}))=\wt(\tau_0)=1$, then $\partial_{\tau_0}(b_0(\bm{\tau},\bm{s}))=1$. Furthermore, $\p_x^{\sigma^i}\p_y^{\sigma^{-i}}[1|-]=\p_x^{\sigma^i}\p_y^{\sigma^{-i}}[-|1]=0$ by \eqref{quantum diff}, which implies $\partial_{\tau_0}(b_2(\bm{\tau},\bm{s}))=0$ and $b_2(\bm{\tau},\bm{s})[1|-]=b_2[1|-]=\id$. Then we have
\[-\bm{b}(\bm{\tau},\bm{s})\{\partial_{\tau_0}(b(\bm{\tau},\bm{s}))\}(\hb^{(0)}_i)=-b_2(\bm{\tau},\bm{s})\{1\}(\hb^{(0)}_i)=-\hb^{(0)}_i.\]
So $u\nabla^{GM}_{\partial_{\tau_0}}1_{\sigma^j}|_{u=0}=-1_{\sigma^j}$, by Lemma \ref{R-matrix}, $R_{\partial_{\tau_0}}(1_{\sigma^j})\big|_{u=0}=1_{\sigma^j}$.
\end{proof}

\begin{lemma}{(Homogeneity axiom)}\label{dim-B}
  If $\<\alpha_1, \alpha_2, \cdots, \alpha_n\>^B\neq 0$, then
  $$\deg^B\alpha_1+\deg^B\alpha_2+\cdots+\deg^B\alpha_n=c_W-3+n.$$
  where $\deg^B$ is B model degree listed in Table \ref{table 1}.
\end{lemma}
\begin{proof}
  By Lemma \ref{GMh}, $\nabla^{GM}$-flat section $\widetilde{\alpha}$ satisfies
  $$\wt(\widetilde{\alpha})=\wt(\alpha).$$
  By \eqref{splitting of primitive} 
  $$\wt(\mathcal{J})=\wt(\widetilde{1dxdy})=\wt(1dxdy)=\frac{1}{mw_1}+\frac{1}{mw_2}-1.$$
Then we have
\begin{equation*}
	\wt(J_{-1}(\bm{\tau}, \mathbf{s}))=\frac{1}{mw_1}+\frac{1}{mw_2}, \quad \wt(J_{-2}(\bm{\tau}, \mathbf{s}))=\frac{1}{mw_1}+\frac{1}{mw_2}+1,
\end{equation*}
which, together with \eqref{weight of variable} and \eqref{weight of B}, implies 
\begin{equation*}
	\wt(\widehat{\tau}_k)=1-\deg^B(\phi_kdxdy), \quad \wt(\widehat{s}_j)=1-\deg^B(1_{\sigma^j}).
\end{equation*}
By Lemma \ref{GMh}, for any $\alpha\in \mathscr{H}_{W,G}$, $\wt(\alpha)=-\wt(\alpha^\vee)=c_W/2-\deg^B(\alpha^\vee)$.  From $\wt(J_{-2}(\bm{\tau}, \mathbf{s}))=\frac{1}{mw_1}+\frac{1}{mw_2}+1$, we know that, if the coefficient $\<\alpha_1, \alpha_2, \cdots, \alpha_n\>\neq 0$, then
\begin{equation*}
	\sum_{i=2}^n(1-\deg^B(\alpha_i))+\left(\frac{c_W}{2}-\deg^B(\alpha_1)\right)=\frac{1}{mw_1}+\frac{1}{mw_2}+1=2-\frac{c_W}{2},
\end{equation*}
which is equivalent to
 $$\deg^B\alpha_1+\deg^B\alpha_2+\cdots+\deg^B\alpha_n=c_W-3+n.$$
\end{proof}

\begin{lemma}{(Selection rule)}\label{intdeg-B}
 If $\<\alpha_1, \alpha_2, \cdots, \alpha_n\>^B\neq 0$,  then
  \begin{align}
    \frac{n-2}{mw_1}-\sum_{i=1}^n\Theta_x^{(i)}\in\mathbb{Z},\label{intdegx}\\
    \frac{n-2}{mw_2}-\sum_{i=1}^n\Theta_y^{(i)}\in\mathbb{Z}\label{intdegy}
  \end{align}
  Here $(\Theta^{(i)}_x, \Theta^{(i)}_y)$ is the B-model twisted data of $\alpha_i$ listed in Table \ref{table 1}.
\end{lemma}
\begin{proof}
 By Lemma \ref{GMp}, the $G_W$-action $\rho_1$ on the $\nabla^{GM}$-flat section $\widetilde{\alpha}$ is the same as its leading term $\alpha$. By comparing the $G_W$-action on the two hand sides of the splitting \eqref{splitting of primitive},
\eqref{intdegx} and \eqref{intdegy} is obtained by Lemma \ref{GMp}.
\end{proof}

 \begin{lemma}($G_W$-invariance)\label{GI_B} For arbitrary $g\in G_W$,
    $$\<\alpha_1, \alpha_2, \ldots, \alpha_n\>^B=\<g(\alpha_1), g(\alpha_2), \ldots, g(\alpha_n)\>^B,$$
    where the $G_W$-action on B model is listed in Table \ref{table 1}.
  \end{lemma}
\begin{proof}
	This lemma is proved by the same argument as Lemma \ref{intdeg-B}, after replacing the $G_W$-action $\rho_1$ by $\rho_2$.  
\end{proof}

\begin{remark}\label{rmk-B}It is easy to check that insertions are untwisted  if and only if they are $G_W$-invariant, since $W=x^{mw_1}+y^{mw_2}$.
 Via this proposition, if $\<\alpha_1, \alpha_2, \ldots, \alpha_n\>^B$ is non-vanishing, there should be at least two twisted insertions  in it.
\end{remark}

\begin{lemma}(Embedding lemma)\label{emb-B}
   Denote $(\mathscr{H}_{W, G})^{ut}$ be the untwisted part of $\mathscr{H}_{W, G}$. Consider the  natural embedding of state spaces
    $$i: (\mathscr{H}_{W, G})^{ut}=(Jac(W)\Omega)^{G}\hookrightarrow \mathscr{H}_{W, \<1\>}$$
    For $\alpha_i\in (\mathscr{H}_{W, G})^{ut}$, we have    
   \begin{equation}\label{4.17}
   	\<\alpha_1, \alpha_2, \ldots, \alpha_n\>^B_{(W, G)}=\<i(\alpha_i), i(\alpha_2), \ldots, i(\alpha_n)\>^B_{(W, \<1\> )}.
   \end{equation}
  \end{lemma}
  \begin{proof}
  	This axiom follows directly from Li-Li-Saito's perturbation method. Recall that the variable $\bm{s}$ and $\widehat{\bm{s}}$ corresponds to twisted elements, and $\bm{\tau}$ and $\widehat{\bm{\tau}}$ corresponds to non-twisted elements. 
  	Furthermore, consider $G_W$-action $\rho_2$ in Section \ref{two G_W action}. By Lemma \ref{GMp}, we have $\rho_2(g)(s_j)=\rho_2(g)(\widehat{s}_j)$. So $\bm{s}=0$ is equivalent to $\widehat{\bm{s}}=0$.
  	
 Restricting \eqref{splitting of primitive} on $\widehat{\bm{s}}=0$, or equivalently $\bm{s}=0$, we have $\widetilde{1dxdy}|_{\bm{s}=0}=\xi_+|_{\bm{s}=0}-\mathcal{J}|_{\bm{s}=0}$. By Lemma \ref{GMp}, the coefficient of $\widetilde{1_{\sigma^j}}|_{\bm{s}=0}$ in $\mathcal{J}|_{\bm{s}=0}$ for any $j$.	And LHS in \eqref{4.17} are contained in the following terms in $\mathcal{J}|_{\bm{s}=0}$:
 $$u^{-2}f(\bm{\tau})\widetilde{\phi_kdxdy}|_{\bm{s}=0}.$$
 So to calculate these invariants via perturbation, it suffices to calculate $\{\widetilde{\phi_kdxdy}|_{\bm{s}=0}\}_{k=1}^\delta$, which is the fundamental solution of the following integral system 
 \begin{equation*}
   \left(\nabla^{GM}_{\partial_{\tau_k}}(\bullet)\right)\bigg|_{\mathbf{s}=0}, \quad 1\leq k\leq \delta=mw_1w_2-w_1-w_2+1.
 \end{equation*}
Furthermore, since $\nabla^{GM}$ is $G_W$-invariant with the $G_W$-action $\rho_2$, $\bm{s}$ should be contained in the coefficient  before $\widetilde{x^ay^bdxdy}$ in $\nabla^{GM}_{\partial_t}1_a$.  So it has no contribution on calculating $\widetilde{\phi_k dxdy}|_{\bm{s}=0}$. In conclusion, we only need to consider:
\begin{equation}\label{emb1}
	\left(\nabla^{GM}_{\partial_{\tau_j}}(\phi_k dxdy)\right)\bigg|_{\mathbf{s}=0}, \quad 1\leq j,k\leq \delta.
\end{equation}
where $\phi_k dxdy$s are untwisted elements .

 For the theory $(W, \<1\>)$, $\{x^{k_1}y^{k_2}|0\leq k_i\leq mw_i-2\}$ is the basis of $Jac(W)$. We still assume $\bm{\tau}$ and $\widehat{\bm{\tau}}$ corresponds to the $G$-invariant base vector $\phi_\bullet$, $\bm{s}$ and $\widehat{\bm{s}}$ corresponds to the other base vector $\varphi_\bullet$. We assign the $G$-action on $\bm{\tau}$ and.$\bm{s}$ such that the miniversal deformation $W+\sum_k \tau_k \phi_k+\sum_l s_l\varphi_l$ is $G$-invariant. Via this $G$-action and a similar argument as above, we know that, to calculate RHS in \eqref{4.17}, it suffices to consider
\begin{equation}\label{emb2}
	\left(\nabla^{GM}_{\partial_{\tau_j}}(\phi_k dxdy)\right)\bigg|_{\mathbf{s}=0}, \quad 1\leq j,k\leq \delta.
\end{equation}
where $\phi_k dxdy$s are $G$-invariant elements .

By the definition of $\nabla^{GM}$, \eqref{emb1} and \eqref{emb2} are exactly the same. This completes the proof of Lemma \ref{emb-B}. 
  \end{proof}

 \section{Mirror symmetry on Frobenius algebras}\label{iso of FA}
 
 In the section we will prove that the mirror map $\Phi$ in Definition \ref{mirror map} induces an isomorphism between Frobenius algebras of A and B sides.
 
 \begin{definition}
 	A Frobenius algebra is a tuple $(A, \star, \< , \>)$, where
 	\begin{enumerate}
 		\item $(A, \star)$ is a commutative $\C$-algebra.
 		\item $\< , \>: A\times A\rightarrow \C$ is a nondegenerate symmetric pairing.
 		\item For any elements $\alpha_1, \alpha_2, \alpha_3\in A$,  $\<\alpha_1\star\alpha_2, \alpha_3\>=\<\alpha_1, \alpha_2\star\alpha_3\>$.
 	\end{enumerate}
 \end{definition}
 
 For A model, one can induces a Frobenius algebra $(\mathscr{H}_{W, G}, \star_A, \eta^A)$ as following. We set the pairing $\eta^A$ as in \eqref{A model pairing}, and define $\alpha_1\star_A \alpha_2$ as the unique element satisfying the following condition
 \begin{equation}\label{frobenius}
 	\eta^A(\alpha_1\star_A \alpha_2, \beta)=\<\alpha_1,  \alpha_2, \beta\>^A, \quad \text{for any }\beta\in  \mathscr{H}_{W, G}.
 \end{equation}
 For B model, we set the pairing $\eta^B$ as in \eqref{B model pairing}.  We use a similar way as in \eqref{frobenius} to define $\star_B$ via $\eta^B$ and $\<-, -,-\>^B$.
\begin{remark}
	By \eqref{frobenius}, to establish the isomorphism between Frobenius algebras of A and B model, it suffices to compare the pairings and invariants with  3 insertions of two sides. \end{remark}

With the help of Frobenius algebra, we obtain the following corollary of WDVV equation. 
\begin{lemma}For A (or B) model invariants, arbitrary $n\in \N$, $\gamma_i$, $\alpha_j$ in $\mathscr{H}_{W,G}$,  we have
\begin{align}\label{WDVV}  &\<\gamma_1, \gamma_2, \alpha_1,\ldots,\alpha_n, \gamma_3\star\gamma_4\>+\<\gamma_3, \gamma_4, \alpha_1,\ldots,\alpha_n, \gamma_1\star\gamma_2\>\nonumber\\
  =&\<\gamma_1, \gamma_3, \alpha_1,\ldots,\alpha_n, \gamma_2\star\gamma_4\>+\<\gamma_2, \gamma_4, \alpha_1,\ldots,\alpha_n, \gamma_1\star\gamma_3\>+S,
\end{align}
where $S$ stands for some terms involving invariants with  insertions less than $n+3$. 
\end{lemma}
\begin{proof}
	Just use \eqref{frobenius} to rewrite the four terms corresponding to $I$ or $J=\emptyset$ in Proposition \ref{WDVVeq} and notice that the other terms have strictly less insertions.
\end{proof}

\subsection{Pairing matching} As a first step, we match the pairings $\eta^A$ and $\eta^B$. More explicitly,
\begin{lemma}\label{pairing matching} For arbitrary $\alpha_1, \alpha_2\in \mathscr{H}_{W, G}$, we have
	\[\eta^A(\alpha_1, \alpha_2)=\eta^B(\Phi(\alpha_1), \Phi(\alpha_2)).\]
\end{lemma}  
\begin{proof}
	After excluding vanishing cases, we only need to discuss the following two cases
	\begin{enumerate}
		\item $\alpha_1=1|(\frac{k_1m+l}{mw_1}, \frac{k_2m+l}{mw_2})\>$, $\alpha_2=1|(\frac{(w_1-k_1)m-l}{mw_1}, \frac{(w_2-k_2)m-l}{mw_2})\>$.
	By \eqref{A model pairing}, $\eta^A(\alpha_1, \alpha_2)=1$.\\
	On the other hand, by Defintion \ref{mirror map}, 
	\[\Phi(\alpha_1)=x^{k_1m+l-1}y^{k_2m+l-1}dxdy|(0,0)\>, \quad \Phi(\alpha_2)=x^{(w_1-k_1)m-l-1}y^{(w_2-k_2)m-l-1}dxdy|(0,0)\>.\]
	By \eqref{B model pairing}, we have $\eta^B(\Phi(\alpha_1), \Phi(\alpha_2))=m^2w_1w_2\cdot\mathrm{Res}_W(x^{mw_1-2}y^{mw_2-2})=1$.
	\item $\alpha_1=x^{aw_1-1}y^{(m-a)w_2-1}dxdy|(0,0)\>$, $\alpha_1=x^{(m-a)w_1-1}y^{aw_2-1}dxdy|(0,0)\>$. By \eqref{A model pairing}, 
	\[\eta^A(\alpha_1, \alpha_2)=-e^{a\pi\sqrt{-1}\over m}e^{(m-a)\pi\sqrt{-1}\over m}\mathrm{Res}_W(x^{mw_1-2}y^{mw_2-2})=\frac{1}{m^2w_1w_2}.\]
	On the other hand, by Defintion \ref{mirror map}, 
	\begin{align*}
		\Phi(\alpha_1)=\frac{(e^\frac{a\pi\sqrt{-1}}{m}+1)(e^\frac{(m-a)\pi\sqrt{-1}}{m}+1)}{m^2w_1w_2}\cdot 1|(\frac{a}{m}, \frac{m-a}{m})\>, \\ \Phi(\alpha_2)=\frac{(e^\frac{(m-a)\pi\sqrt{-1}}{m}+1)(e^\frac{a\pi\sqrt{-1}}{m}+1)}{m^2w_1w_2}\cdot 1|(\frac{m-a}{m}, \frac{a}{m})\>.
	\end{align*}
	By \eqref{B model pairing}, 
	\begin{align*}
		\eta^B(\Phi(\alpha_1), \Phi(\alpha_2))&=-\left[\frac{(e^\frac{a\pi\sqrt{-1}}{m}+1)(e^\frac{(m-a)\pi\sqrt{-1}}{m}+1)}{m^2w_1w_2}\right]^2\cdot \frac{m^2w_1w_2}{(1-e^\frac{2a\pi\sqrt{-1}}{m})(1-e^\frac{2(m-a)\pi\sqrt{-1}}{m})} \\
		&=-\frac{(e^\frac{a\pi\sqrt{-1}}{m}+1)(e^\frac{(m-a)\pi\sqrt{-1}}{m}+1)}{(1-e^\frac{a\pi\sqrt{-1}}{m})(1-e^\frac{(m-a)\pi\sqrt{-1}}{m})}\cdot\frac{1}{m^2w_1w_2}=\frac{1}{m^2w_1w_2}.
	\end{align*}
	\end{enumerate}
\end{proof}

\subsection{Multiplication matching} By \eqref{frobenius}, to match the multiplication $\star_A$ and $\star_B$, we only need to compare the invariants with 3 insertions $\<\alpha_1, \alpha_2, \alpha_3\>^A$ and $\<\Phi(\alpha_1), \Phi(\alpha_2), \Phi(\alpha_3)\>^B$. We consider the following 4 cases.
\begin{enumerate}
	\item All $\alpha_i$s are broad.  By Lemma \ref{intdeg} and Lemma \ref{intdeg-B}, invariants both vanishes.
	\item $\alpha_1$ and $\alpha_2$ are broad, if $\<\alpha_1, \alpha_2, \alpha_3\>^A\neq 0$, by Lemma \ref{intdeg} $\alpha_3=1_J$. By Lemma \ref{metric axiom}, Lemma \ref{metric axiom-B} and Lemma \ref{pairing matching}, we know 
	 \[\<\alpha_1, \alpha_2, \alpha_3\>^A=\eta^A(\alpha_1, \alpha_2)=\eta^B(\Phi(\alpha_1), \Phi(\alpha_2))=\<\Phi(\alpha_1), \Phi(\alpha_2), \Phi(\alpha_3)\>^B.\]
	 \item Only $\alpha_1$ is broad. By Remark \ref{rmk-B}, invariants both vanishes.
	 \item All $\alpha_i$s are narrow, then $\alpha_i\in (\mathscr{H}_{W,G})^{G_W}$. By Lemma \ref{emb} and Lemma \ref{emb-B}, $\<\alpha_1, \alpha_2, \alpha_3\>^A=\<\alpha_1, \alpha_2, \alpha_3\>^A_{W,G_W}$, $\<\Phi(\alpha_1), \Phi(\alpha_2), \Phi(\alpha_3)\>^B=\<\Phi(\alpha_1), \Phi(\alpha_2), \Phi(\alpha_3)\>^B_{W^T, \{1\}}$. We only need to compare invariants between LG pair $(W, G_W)$ and $(W^T, \<1\>)$. This is finished in \cite{HPVS}, (see also  \cite{Krawitz}, \cite{HLSW}). In \cite{HPVS}, the B model side is the Saito theory.  And by \cite{Shk}, if $G=\<1\>$, the B-model above is equivalent to Saito's B model.
\end{enumerate}

\subsection{Frobenius algebra on B model and the generator}
We describe the formula for multiplication $\star_B$ here. For simplifying notation, we set 
\begin{equation}\label{standard form}
	1_a=1|(\frac{a}{m}, \frac{m-a}{m})\>, \quad x^ay^b=x^ay^bdxdy|(0,0)\>.
\end{equation}
\begin{lemma}\label{generator}
	$\alpha\star_B \beta=0$ except the following cases 
	\begin{align*}
		&1\star_B \alpha=\alpha, \quad 1_a*1_{m-a}=-\frac{m^2w_1w_2}{(1-e^\frac{2a\pi\sqrt{-1}}{m})(1-e^\frac{2(m-a)\pi\sqrt{-1}}{m})}\cdot x^{mw_1-2}y^{mw_2-2}\\
		&x^{k_1}y^{l_1}\star_B x^{k_2}y^{l_2}=x^{k_1+k_2}y^{l_1+l_2}, \quad k_1+k_2\leq mw_1-2, l_1+l_2\leq mw_2-2.
	\end{align*} 
	As an algebra, $\mathscr{H}_{W^T, G^T}$ is generated by $x^m$, $y^m$, $xy$ and $1_a$, $1\leq a\leq m-1$.
\end{lemma}
\begin{proof}
	By Lemma \ref{intdeg-B} and Remark \ref{rmk-B}, we only need to calculate the invariants $\<\beta_1, \beta_2, \beta_3\>^B$ with even twisted element $1_a$s. If there are 2 twisted elements, by selection rule, the untwisted insertion is $1$. Via Lemma \ref{metric axiom-B} and \eqref{B model pairing}, we obtain the first two equalities. 
	
	If there is no twisted insertions, by Lemma \ref{emb-B}, the invariants coincides that in $(W^T, \<1\>)$. By \cite{Shk}, the structure coincides with that in Saito theory, which means the multiplication $\star_B$ equals the multiplication of $Jac(W)=\C[x, y]/\<\partial_xW, \partial_yW\>$. This gives us the third equality. 
\end{proof}


\section{WDVV reconstruction}\label{WDVV reconstruction}

In this section, with the help of Frobenius algebra structure and WDVV equation,  we express invariants with $n\geq 4$ insertions into algebraic combinations of some special invariants with 4 insertions.  We explain this process on B model side (and we omit the upper and lower index "B" in the notation). Notice that is a parallel process on A model side via the mirror map $\Phi^{-1}$.

\begin{lemma}\label{WDVV II}
  Via \eqref{WDVV}, all genus 0 invariants of $(W, G)$ can be reconstructed by invariants of following type:
$$\<\gamma_1, \gamma_2, \ldots, \gamma_n, \alpha, \beta\>,$$
where $\gamma_i$'s are generators of the Frobenius algebra.
\end{lemma}
\begin{proof}
  This is originally proved in \cite{FJR}. By Lemma \ref{metric axiom-B}, we assume $\gamma_i\neq 1$, $1\leq i\leq n$. If $\gamma_n$ is not a generator, then there exists $\xi_1, \xi_2$, such that $\xi_1\star\xi_2=\gamma_n$. By \eqref{WDVV}, we have
\begin{align*}
 \<\ldots, \gamma_n, \alpha, \beta\>= \<\ldots, \xi_1\star\xi_2, \alpha, \beta\>=\<\ldots,\xi_2, \alpha\star \xi_1, \beta\>+\<\ldots, \xi_1, \alpha, \beta\star \xi_2\>-\<\ldots, \xi_1, \xi_2, \alpha\star \beta\>+S.
\end{align*}
Then repeat this scheme again and again.
\end{proof}

According to Remark \ref{rmk2}, Lemma \ref{generator} and Lemma \ref{WDVV II}, we only need to consider invariant:
$$\<\gamma_1, \cdots, \gamma_r, \eta_1, \cdots, \eta_s, \alpha, \beta\>,$$
where $\eta_i$ is of the form $1_{a_i}$, $\gamma_j$ is of the form $x^m$, $y^m$ or $xy$, $s=0$ or $s\geq 2$.

For the case $s=0$, by Lemma \ref{emb-B}, the invariants equal to the invariants of $(W, \<1\>)$, whose mirror theorem has been established in \cite{HPVS}. So we suppose $s\geq 2$.

If $\alpha$ is not a generator, by Lemma \ref{generator}, it is untwisted. We assume there exists untwisted  non-unit elements $\alpha_1, \alpha_2$, such that $\alpha=\alpha_1\star\alpha_2$. This assumption fails only in the case $m=2, w_1=w_2=2$. In this case, $\alpha=xy$, we skip the following WDVV reconstruction and start from \eqref{basicform} directly.

By \eqref{WDVV}, we have:
\begin{align*}
&\<\gamma_1, \cdots, \gamma_r, \eta_1, \cdots, \eta_s, \alpha_1\star\alpha_2, \beta\>=\<\gamma_1, \cdots, \gamma_r, \eta_1\star\alpha_1, \cdots, \eta_s, \alpha_2, \beta\>\\
&+\<\gamma_1, \cdots, \gamma_r, \eta_1, \eta_2\star\alpha_2, \cdots, \eta_s, \alpha_1, \beta\>-\<\gamma_1, \cdots, \gamma_r, \eta_1\star\eta_2, \cdots, \eta_s, \alpha_1, \alpha_2, \beta\>+S\\
&=-\<\gamma_1, \cdots, \gamma_r, \eta_1\star\eta_2, \cdots, \eta_s, \alpha_1, \alpha_2, \beta\>+S
\end{align*}

Note that $\eta_1\star\alpha_1=\eta_2\star\alpha_2=0$, $\eta_1\star\eta_2$ lies on untwisted sector. Via this equation, we reduce the number of twisted insertion in the invariant. Using this equation again and again, finally we only need to consider the invariants with all the insertions are generators.

By the above argument, the invariant we consider is of the following form:
\begin{equation}\label{basicform}
\<\underbrace{xy, \cdots, xy}_{a}, \underbrace{x^m, \cdots, x^m}_{b}, \underbrace{y^m, \cdots, y^m}_{c}, \underbrace{1_{a_1}, \cdots, 1_{a_d}}_{d}\>.
\end{equation}

By Lemma \ref{dim-B} and \ref{intdeg-B}, we have
\begin{align*}
  &(\frac{1}{mw_1}+\frac{1}{mw_2})a+\frac{b}{w_1}+\frac{c}{w_2}+(1-\frac{1}{mw_1}-\frac{1}{mw_2})d=2(1-\frac{1}{mw_1}-\frac{1}{mw_2})+(a+b+c+d)-3,\\
  &(a+b+c+d-2)\frac{1}{mw_1}-\frac{2a}{mw_1}-(\frac{1}{mw_1}+\frac{1}{w_1})b-\frac{c}{mw_1}\in\mathbb{Z},\\
  &(a+b+c+d-2)\frac{1}{mw_2}-\frac{2a}{mw_2}-(\frac{1}{mw_2}+\frac{1}{w_2})c-\frac{b}{mw_2}\in\mathbb{Z}
\end{align*}
i.e.
\begin{align*}
  &(1-\frac{1}{mw_1}-\frac{1}{mw_2})a+(1-\frac{1}{w_1})b+(1-\frac{1}{w_2})c+(\frac{1}{mw_1}+\frac{1}{mw_2})(d-2)=1,\\
  &\frac{a}{mw_1}+\frac{b}{w_1}-\frac{d-2}{mw_1}\in\mathbb{Z},\\
  &\frac{a}{mw_2}+\frac{c}{w_2}-\frac{d-2}{mw_2}\in\mathbb{Z}.
\end{align*}

It is easy to see the first two equations implies the third one. By Remark \ref{rmk-B} and Proposition \ref{emb-B}, we can assume $d\geq 2$. So via variable change $d\mapsto d+2$, we have $a, b, c, d\in\mathbb{N}$, and
\begin{align}
 & (1-\frac{1}{mw_1}-\frac{1}{mw_2})a+(1-\frac{1}{w_1})b+(1-\frac{1}{w_2})c+(\frac{1}{mw_1}+\frac{1}{mw_2})d=1,\label{eq1}\\
  &\frac{a}{mw_1}+\frac{b}{w_1}-\frac{d}{mw_1}\in\mathbb{Z}\label{eq2}.
\end{align}

Now we have several different cases:

\textbf{Case I:} $w_1, w_2 \geq2$, then $1-\frac{1}{w_1}\geq\frac{1}{2}, 1-\frac{1}{w_2}\geq\frac{1}{2}, 1-\frac{1}{mw_1}-\frac{1}{mw_2}\geq\frac{1}{2}$. By \eqref{eq1}, we have $a+b+c\leq 2$.

If $a+b+c=1$, we have two cases:
\begin{itemize}
                                  \item $b=1$ or $c=1$, WLOG, we assume $c=1$, $a=b=0$, then $$(1-\frac{1}{w_2})+(\frac{1}{mw_1}+\frac{1}{mw_2})d=1\Rightarrow d=\frac{mw_1}{w_1+w_2},$$
                                  but $$\frac{a}{mw_1}+\frac{b}{w_1}-\frac{d}{mw_1}=-\frac{1}{w_1+w_2}\notin \mathbb{Z}, $$ so all invariants in this case vanishes.
                                  \item $a=1$, then $b=c=0$.
                                  $$(1-\frac{1}{mw_1}-\frac{1}{mw_2})+(\frac{1}{mw_1}+\frac{1}{mw_2})d=1\Rightarrow d=1.$$
                                  So we need to consider the 4-point invariants of the following form:
                                  $$\<xy, 1_{a_1}, 1_{a_2}, 1_{a_3}\>$$
                                  By Lemma \ref{GI_B} we only need to consider the case $a_1+a_2+a_3\equiv 0$ mod $m$.
                                \end{itemize}

If $a+b+c=0$, then $d=\frac{mw_1w_2}{w_1+w_2}$. But $\frac{a}{mw_1}+\frac{b}{w_1}-\frac{d}{mw_1}=-\frac{w_2}{w_1+w_2}\notin\mathbb{Z}$. All invariants vanish.

If $a+b+c=2$, then $d=0$.
\begin{itemize}
  \item $a=2$, $b=c=0$, $\frac{a}{mw_1}\notin\mathbb{Z}$;
  \item $a=1$, $b=1$, $c=0$, $\frac{a}{mw_1}+\frac{b}{w_1}=\frac{m+1}{mw_1}\notin\mathbb{Z}$;
  \item $a=1$, $b=0$, $c=1$, $\frac{a}{mw_2}+\frac{c}{w_2}=\frac{m+1}{mw_2}\notin\mathbb{Z}$;
  \item $b=c=1$, $a=0$, $\frac{b}{w_1}\notin \mathbb{Z}$;
  \item $b=2$, $a=c=d=0$, then $w_1=2$. We have the following 4-pt invariants:
  $$\<x^m, x^m, 1_{a_1}, 1_{a_2}\>,$$
  By Lemma \ref{GI_B}, we have $a_1+a_2\equiv 0$ mod $n$, i.e. $1_{a_2}= 1_{a_1}^\vee=const\cdot 1_{a_1}$;
  \item $c=2$, $a=b=d=0$. Similarly, the following 4-pt invariant survive:
  $$\<y^m, y^m, 1_{a}, 1_{a}^\vee\>.$$
\end{itemize}
To compute $\<x^m, x^m, 1_{a}, 1_{a}^\vee\>$ when $w_1=2$, $m\geq 3$, we can use the following WDVV equation. Since $m\geq 3$, there exists $a_2, a_3\neq 0$, such that $a+a_2+a_3\equiv0$ mod $m$. In Proposition \ref{WDVVeq-B}, set $\gamma_1=x^m, \gamma_2=x^m, \gamma_3=1_{a_1}, \gamma_4=1_{a_2}$, we have
\begin{align*}
  &\<x^m, x^m, 1_a, 1_a^\vee\>\<1_a, 1_{a_1}, 1_{a_2}, xy\>+\underbrace{\<x^m, x^m, \eta\>\<\eta^\vee, 1_a, 1_{a_1}, 1_{a_2}, xy\>}_{\text{$=0$, by $x^m\star x^m=0$}}\\
  &+\underbrace{\<x^m, x^m, 1_a, xy, \eta\>\<\eta^\vee, 1_{a_1}, 1_{a_2}\>}_{\text{$=0$, since $1_{a_1}\star 1_{a_2}=0$ or $c\cdot x^{mw_1-2}y^{mw_2-2}$}}+\<x^m, x^m, xy, (xy)^\vee\>\<xy, 1_a, 1_{a_1}, 1_{a_2}\>\\
  =&\underbrace{\<x^m, 1_a, 1_{a_1}, \eta\>\<\eta^\vee, 1_{a_2}, x^m, xy\>}_{\text{$=0$, by Lemma \ref{intdeg-B} and \ref{GI_B}}}+\underbrace{\<x^m, 1_{a_1}, xy, \eta\>\<\eta^\vee, 1_a, 1_{a_2}, x^m\>}_{\text{$=0$, by  Lemma \ref{intdeg-B} and \ref{GI_B}}}+\\
  &\underbrace{\<x^m, 1_{a_1}, xy, 1_a, \eta\>\<\eta^\vee, 1_{a_2}, x^m\>}_{\text{$=0$, since $1_{a_2}\star x^m=0$}}+\underbrace{\<x^m, 1_{a_1}, \eta\>\<\eta^\vee, xy, 1_a, 1_{a_2}, x^m\>}_{\text{$=0$, since $1_{a_1}\star x^m=0$}}\\
  =&0
\end{align*}
Finally ,we have
$$(\<x^m, x^m, 1_a, 1_a^\vee\>+\<x^m, x^m, xy, (xy)^\vee\>)\<1_a, 1_{a_1}, 1_{a_2}, xy\>=0$$
By Corollary \ref{B 4 pt} below, we know $\<1_a, 1_{a_1}, 1_{a_2}, xy\>\neq 0$, so 
$$\<x^m, x^m, 1_a, 1_a^\vee\>=-\<x^m, x^m, xy, (xy)^\vee\>.$$

\textbf{Case II:} $w_1=1$ or $w_2=1$, $m\geq 3$. In this case, the state space does not contain $x^m$ or $y^m$ respectively. The argument is similar as the case I, we omit it here. The only exceptional case is $w_1=w_2=1, m=3$, there is one invariant different from the above two types:
$$\<xy, xy, xy, 1_a, 1_a\>.$$
By \eqref{WDVV} , we have the following reduction (in this case, $1_a\star 1_a^\vee=xy$, $xy\star xy=0$):
\begin{align*}
&\<xy, xy, xy, 1_a, 1_a\>=\<xy, xy, 1_a*1_a
^\vee, 1_a, 1_a\>\\
&=\<xy*1_a, xy, 1_a^\vee, 1_a, 1_a\>+\<xy, xy*1_a^\vee, 1_a, 1_a, 1_a\>-\<xy*xy, 1_a, 1_a^\vee, 1_a\>-S\\
&=S
\end{align*}
where $S$ are terms with insertions less than 5.

\textbf{Case III:} $w_1=1$ or $w_2=1$, $m=2$. WLOG, we assume $w_1=1$.
Via a similar argument, we only need to consider the case $w_2=2$, the invariants survive are the following:
$$\<y^2, y^2, 1_a, 1_a\>$$

%

Finally, we get
\begin{theorem}\label{recon}
  For $W=x^{mk}+y^{ml}, G=\Z_m$, , then invariant $\<\alpha_1, \alpha_2, \ldots, \alpha_n\>^B$ with $n\geq 4$ is completely determined by the invariants of $(W, \<1\>)$ and the following specific invariants:
  
  $\textbf{Type (I):} \quad\<xy, 1_{a_1}, 1_{a_2}, 1_{a_3}\>^B, \quad m|a_1+a_2+a_3$ ,
  
  $\textbf{Type (II):} \quad\<y^2, y^2, 1_a, 1_a\>^B, \quad \text{if} \,\,W=x^{2w_1}+y^4.$
\end{theorem}

\section{Computation of four point correlators on B model}\label{computation on B model}
In this section, we will compute the four point correlators appearing in Theorem \ref{recon}.

  Here $W= x^{mw_1}+y^{mw_2}$ , the orbifold group is $G=\mathds{Z}_m$ with generator $\sigma$. For simplifying the notation, we set $\xi=e^{2\pi \sqrt{-1}\over m}$, then the  generator ${\sigma}$ acts on $x, y$ by ${}^\sigma x = \xi x, {}^\sigma y=\xi^{-1} y$.
\subsection{Calculation of Type (I) invariants}
Using perturbed homotopy retraction \cite{C04} constructed by homotopy retractions defined in the appendix, the chain representations $\hb_i$ for $[1_{\sigma^{i}}]\in \jac(W_{\sigma^i})$ can be written in the following forms,
\[
\hb_i  = \hb^{(0)}_i + \hb^{(2)}_i +\cdots,
\]
where $\hb^{(p)}_i\in C_{p}(\bar{A},A[G])_G[\bm{\tau},\bm{s},u]$ are defined as follows. For any $i$ satisfying $0\leqslant i\leqslant m-1$, take $\hb^{(0)}_i = 1\sigma^i$; and for $l\geqslant 1$, we define
  \begin{align}\label{repr formula}
  \hb^{(2l)}_i = \sum_{k\geqslant 0}\big(-(\ho_C+\Phi \ho_K\Upsilon)(\tilde{\p}_{b_2(\bm{\tau},\bm{s})-b_2)}\big)^k(-\ho_C-\Phi \ho_K\Upsilon)(\tilde{\p}_{b_0(\bm{\tau}, \bm{s}) }+u\tilde{B})\hb^{(2l-2)}_i.
  \end{align}

Since we just need to calculate some specific 4-point correlators, it is enough to consider the case $\bm{\tau}=0$, $u=0$ (see the proof of Corollary \ref{B 4 pt}), then $\tilde{\p}_{b_0(\bm{\tau}, \bm{s})}=\tilde{\p}_{b_0}$. Via \eqref{repr formula}, we list the lower degree terms of $\hb_i$ which will be used in further calculation as follow
\begin{small}
\begin{align}
\hb^{(0)}_i = & 1\sigma^i,\label{eq: beta0}\\
\hb^{(2)}_i = &  \sum_{s=0}^{mw_1-2} x^s\sigma^i[x^{mw_1-s-1}|x] +\sum_{t=0}^{mw_2-2}y^t\sigma^i[y^{mw_2-1-t}|y]+O(\bm{s}^3),\label{eq: beta2}\\
\hb^{(4)}_i = &  \sum_{s=0}^{mw_1-1}\sum_{s'=0}^{mw_1-1}x^{s+s'}\sigma^i[x^{mw_1-1-s}|x|x^{mw_1-1-s'}|x]\label{eq: beta4}\\
& - \sum_{s=0}^{mw_1-1}\sum_{t'=0}^{mw_2-1} x^sy^{t'}\sigma^i[x^{mw_1-1-s}|y^{mw_2-1-t'}|x\wedge y]\nonumber\\
&+ \sum_{s=0}^{mw_1-1}\sum_{t'=0}^{mw_2-1} x^sy^{t'}\sigma^i[x^{mw_1-1-s}|x|y^{mw_2-1-t'}|y]\nonumber\\
& + \sum_{t=0}^{mw_2-1}\sum_{s'=0}^{mw_1-1}x^{s'}y^t\sigma^i[y^{mw_2-1-t}|x^{mw_1-1-s'}|x \wedge y]\nonumber\\
& + \sum_{t=0}^{mw_2-1}\sum_{s'=0}^{mw_1-1}x^{s'}y^t\sigma^i[y^{mw_2-1-t}|y|x^{mw_1-1-s'}|x]\nonumber\\
& + \sum_{t=0}^{mw_2-1}\sum_{t'=0}^{mw_2-1}y^{t+t'}\sigma^i[y^{mw_2-1-t}|y|y^{mw_2-1-t'}|y]+o(\bm{s}).\nonumber
\end{align}
\end{small}
Here, for the sake of simplicity, we denote  $\cdots|x\wedge y|\cdots = \cdots|x|y|\cdots-\cdots|y|x|\cdots$.

\begin{proposition}\label{GM}
If $i+j\neq m$, then
\begin{equation}
  \nabla_{u\partial s_j}[1_{\sigma^i}]\big|_{u=0,\bm{\tau}=0}= \frac{m^2w_1w_2}{(\xi^i-1)(\xi^j-1)(\xi^k-1)}s_k[x^{mw_1-3}y^{mw_2-3}dxdy]+o(\bm{s})
\end{equation}
where $k$ is the unique integer such that $1\leq k\leq m-1$ and $m|i+j+k$.
\end{proposition}
\begin{proof}
Set $v=\partial s_j$ in \eqref{GGM connection-chain}, we have
$$\nabla_{u\partial s_j}=u\p_{s_j}-\bm{b}(\bm{\tau},\bm{s})\{\p_{s_j}(b(\bm{\tau},\bm{s}))\} - u\bm{B}\{\p_{s_j}(b(\bm{\tau},\bm{s}))\}.$$
Since $u=0$, we only need to calculate $[-\bm{b}(\bm{\tau},\bm{s})\{\p_{s_j}(b(\bm{\tau},\bm{s}))\}(\beta_i)]$.

By \eqref{formula for b}, we have
$$\p_{s_j}(b(\bm{\tau},\bm{s}))=\p_x^{\sigma^j}\p_y^{\sigma^{-j}}+\sum_{l=1}^{m-1}s_l\ho_C\{\p_x^{\sigma^j}\p_y^{\sigma^{-j}}, \p_x^{\sigma^l}\p_y^{\sigma^{-l}}\}+o(\bm{s}).$$
By \eqref{formula bm b}, \eqref{quantum diff} and \eqref{second order diff}, we have $[\bm{b}(\bm{\tau},\bm{s})\{\p_{s_j}(b(\bm{\tau},\bm{s}))\}(\beta_i^{(0)}+\beta_i^{(2)})]=o(\bm{s})$. And
\begin{align*}
 &\bm{b}(\bm{\tau},\bm{s})\{\p_{s_j}(b(\bm{\tau},\bm{s}))\}(\beta_i^{(4)})\\
=&\bm{b}(\bm{\tau},\bm{s})\{\p_x^{\sigma^j}\p_y^{\sigma^{-j}}+\sum_{l=1}^{m-1}s_l\ho_C\{\p_x^{\sigma^j}\p_y^{\sigma^{-j}}, \p_x^{\sigma^l}\p_y^{\sigma^{-l}}\}\}(\beta_i^{(4)})+o(\bm{s})\\
=&\bm{b}(\bm{\tau},\bm{s})\{\p_x^{\sigma^j}\p_y^{\sigma^{-j}}\}(\beta_i^{(4)})+o(\bm{s})\\
=&(b_2+\sum_{l=1}^{m-1}s_l \p_x^{\sigma^l}\p_y^{\sigma^{-l}})\{\p_x^{\sigma^j}\p_y^{\sigma^{-j}}\}(\beta_i^{(4)})+o(\bm{s})\\
=&(b_2+\sum_{l=1}^{m-1}s_l \p_x^{\sigma^l}\p_y^{\sigma^{-l}})\{\p_x^{\sigma^j}\p_y^{\sigma^{-j}}\}(- \sum_{s=0}^{mw_1-1}\sum_{t'=0}^{mw_2-1} x^sy^{t'}\sigma^i[x^{mw_1-1-s}|y^{mw_2-1-t'}|x\wedge y]+ \\
&\sum_{t=0}^{mw_2-1}\sum_{s'=0}^{mw_1-1}x^{s'}y^t\sigma^i[y^{mw_2-1-t}|x^{mw_1-1-s'})+o(\bm{s})\\
=& \sum_{s=0}^{mw_1-1}\sum_{t=0}^{mw_2-1}\xi^{j(s-t)} \left(-x^sy^{t}\sigma^{i+j}[x^{mw_1-1-s}\wedge y^{mw_2-1-t}]\right)+o(\bm{s}).
\end{align*}
Now we apply the projection  $p\circ \Pi\circ \Upsilon \circ [\id+(\tilde{\p}_{b(\bm{\tau},\bm{s})}+u\tilde{B}-\tilde{\p}_{b})\widehat{\ho}]^{-1}$ to obtain the homology. We have
\begin{align*}
  &[\id+(\tilde{\p}_{b(\bm{\tau},\bm{s})}+u\tilde{B}-\tilde{\p}_{b})\widehat{\ho}]^{-1}(x^sy^{t}\sigma^{i+j}[x^{mw_1-1-s}\wedge y^{mw_2-1-t}])\\
=&[\id-(\tilde{\p}_{b(\bm{\tau},\bm{s})}-\tilde{\p}_{b})\widehat{\ho}](x^sy^{t}\sigma^{i+j}[x^{mw_1-1-s}\wedge y^{mw_2-1-t}])+o(\bm{s})\\
=&[\id-\sum_{l=1}^{m-1}s_l \tilde{\p}_{x^{\sigma^l}\p_y^{\sigma^{-l}}}\circ \ho_C](x^sy^{t}\sigma^{i+j}[x^{mw_1-1-s}\wedge y^{mw_2-1-t}])+o(\bm{s})+\text{terms with degree}\geq 4.
\end{align*}
Notice that $p\circ \Pi\circ \Upsilon(x^sy^{t}g[x^{a_1}y^{b_1}|x^{a_2}y^{b_2}])=0$ for $g\neq \e$. By $i+j\neq m$, we have
\begin{align*}
&p\circ \Pi\circ \Upsilon\circ [\id-\sum_{l=1}^{m-1}s_l \tilde{\p}_{x^{\sigma^l}\p_y^{\sigma^{-l}}}\circ \ho_C](x^sy^{t}\sigma^{i+j}[x^{mw_1-1-s}\wedge y^{mw_2-1-t}])\\
=&-s_k p\circ \Pi\circ \Upsilon\circ \tilde{\p}_{x^{\sigma^k}\p_y^{\sigma^{-k}}}\circ \ho_C(x^sy^{t}\sigma^{i+j}[x^{mw_1-1-s}\wedge y^{mw_2-1-t}]),
\end{align*}
where $m|(i+j+k)$.
By a direct and tedious calculation, we have
\begin{align*}
   &p\circ \Pi\circ \Upsilon\circ \tilde{\p}_{x^{\sigma^k}\p_y^{\sigma^{-k}}}\circ \ho_C(x^sy^{t}\sigma^{i+j}[x^{mw_1-1-s}\wedge y^{mw_2-1-t}])\\
=&\left[\frac{(\xi^{-k}-\xi^{ks})-(mw_1-1-s)(\xi^k-1)}{(\xi^k-1)^2}\cdot\frac{(\xi^{-k}-\xi^{-k(2+t)})-(mw_2-1-t)(\xi^{-k}-1)}{(\xi^{-k}-1)^2}\right.\\
&-\frac{(\xi^{-k}-\xi^{ks})-(mw_1-1-s)\xi^{ks}(\xi^k-1)}{(\xi^k-1)^2}\cdot\frac{(\xi^{k}-\xi^{-kt})-(mw_2-1-t)(\xi^{-k}-1)}{(\xi^{-k}-1)^2}\\
&+\left.(mw_1-2-s)\frac{\xi^{-k}-\xi^{ks}}{\xi^k-1}\cdot\frac{(1-\xi^{-k(t+1)})-(mw_2-1-t)\xi^k(\xi^{-k}-1)}{(\xi^{-k}-1)^2}\right]x^{mw_1-3}y^{mw_2-3}dxdy\e
\end{align*}
Note that $\sum_{s=0}^{mw_1-1}\xi^{ls}=\sum_{t=0}^{mw_2-1}\xi^{lt}=0$ for $m \nmid l$. We have
\begin{align*}
  &\sum_{s=0}^{mw_1-1}\sum_{t=0}^{mw_2-1}\xi^{j(s-t)}p\circ \Pi\circ \Upsilon\circ \tilde{\p}_{x^{\sigma^k}\p_y^{\sigma^{-k}}}\circ \ho_C(x^sy^{t}\sigma^{i+j}[x^{mw_1-1-s}\wedge y^{mw_2-1-t}])\\
=&\left[\sum_{s=0}^{mw_1-1}\frac{s\xi^{js}}{\xi^k-1}\cdot\sum_{t=0}^{mw_2-1}\frac{t\xi^{-jt}}{\xi^{-k}-1}-\sum_{s=0}^{mw_1-1}\frac{s\xi^{(j+k)s}}{\xi^k-1}\cdot\sum_{t=0}^{mw_2-1}\frac{t\xi^{-jt}}{\xi^{-k}-1}\right.\\
&-\left.\sum_{s=0}^{mw_1-1}\frac{s(\xi^{-k+js}-\xi^{(j+k)s})}{\xi^k-1}\cdot\xi^k\sum_{t=0}^{mw_2-1}\frac{t\xi^{-jt}}{\xi^{-k}-1}\right]x^{mw_1-3}y^{mw_2-3}dxdy\e\\
=&\sum_{s=0}^{mw_1-1}s\xi^{(j+k)s}\cdot\sum_{t=0}^{mw_2-1}\frac{t\xi^{-jt}}{\xi^{-k}-1}\cdot x^{mw_1-3}y^{mw_2-3}dxdy\e\\
=&\frac{m^2w_1w_2}{(\xi^{(j+k)}-1)(\xi^{-j}-1)(\xi^{-k}-1)}\cdot x^{mw_1-3}y^{mw_2-3}dxdy\e\\
=&-\frac{m^2w_1w_2}{(\xi^i-1)(\xi^j-1)(\xi^k-1)}x^{mw_1-3}y^{mw_2-3}dxdy\e.
\end{align*}
\end{proof}


\begin{corollary}\label{B 4 pt}
For $m|i+j+k$, we have
  $$\<xydxdy, 1_{\sigma^i}, 1_{\sigma^j}, 1_{\sigma^k}\>^B=- \frac{m^2w_1w_2}{(\xi^i-1)(\xi^j-1)(\xi^k-1)}.$$
\end{corollary}
\begin{proof}
By \eqref{3pt}, for $m|i+j+k$,
\begin{equation*}
	\eta^B\big(\mathcal{A}_{\partial_{\widehat{s}_i}}(1_{\sigma^j}), xy\big)=\<xy, 1_{\sigma^i}, 1_{\sigma^j}, 1_{\sigma^k}\>_{0,4}\cdot \widehat{s}_k+o(\widehat{\bm{s}},\widehat{\bm{\tau}}).
\end{equation*}
By \eqref{QCGM}, 
\begin{equation*}
	\mathcal{A}_{\partial_{\widehat{s}_i}}(1_{\sigma^j})=R_{\partial_{\widehat{s}_i}}(1_{\sigma^j})\big|_{u=0}=\Big[\sum_a \frac{\partial s_a}{\partial\widehat{s}_i}R_{\partial_{s_a}}(1_{\sigma^j})+\sum_b\frac{\partial \tau_b}{\partial\widehat{s}_i}R_{\partial_{\tau_b}}(1_{\sigma^j})\Big]\Big|_{u=0}.
\end{equation*}
By Lemma \ref{GMh} and Lemma \ref{GMp}, the coordinate change $(\bm{\tau}, \bm{s})\leftrightarrow (\widehat{\bm{\tau}}, \widehat{\bm{s}})$ preserves the weight and $G_W$-action. So there is no linear term $\widehat{s}_k$ in $\frac{\partial s_a}{\partial\widehat{s}_i}$, and there is no linear term $\widehat{s}_k$ in $\frac{\partial \tau_b}{\partial\widehat{s}_i}$ for $m\nmid i+k$.
Recall that  $\widehat{s}_i=s_i+\cdots$, $s_i=\widehat{s_i}+\cdots$, we know that the coefficient of $\widehat{s}_k$ in $\eta^B\big(\mathcal{A}_{\partial_{\widehat{s}_i}}(1_{\sigma^j}), xy\big)$ is the same as the coefficient of $s_k$ in $\eta^B\big(R_{\partial_{s_a}}(1_{\sigma^j}), xy\big)|_{u=0}$.
Then by Lemma \ref{GM} and the following identity induced by \eqref{B model pairing},
$$\eta^B(x^{mw_1-3}y^{mw_2-3}dxdy, xydxdy)=1,$$
the corollary is proved.
\end{proof}
\subsection{Calculation of Type (II) invariants}
Now we calculate the invariant $\<y^2, y^2, 1_a, 1_a\>^B$ in Theorem \ref{recon}.  Suppose $W=x^{2k}+y^4$, $G=\Z_2$, we consider the chain representation $\alpha$ of $y^2dxdy\in \jac(W)_G[2]$. Similarly, $\ha$ can be written in the following forms,
\[
\ha  = \ha^{(2)} + \ha^{(4)} +\cdots,
\]
and
  \begin{align}\label{repr formula2}
  \ha^{(2l)} = \sum_{k\geqslant 0}\big(-(\ho_C+\Phi \ho_K\Upsilon)(\tilde{\p}_{b_2(\bm{\tau},\bm{s})-b_2)}\big)^k(-\ho_C-\Phi \ho_K\Upsilon)(\tilde{\p}_{b_0(\bm{\tau}, \bm{s}) }+u\tilde{B})\ha^{(2l-2)}.
  \end{align}
   Via \eqref{repr formula2}, we list the lower degree terms of $\ha$ which will be used in further calculation as follow
\begin{small}
\begin{align}
\ha^{(2)} = & y^{2}\e[x\wedge y],\label{eq: alpha2}\\
\ha^{(4)} = & \sum_{s=0}^{2k-2} \big(x^{s}y^2\e[x|x^{2k-s-1}|x\wedge y]+x^{s}y^2\e[x\wedge y|x^{2k-s-1}|x]\big)\label{eq: alpha4}\\
&+\sum_{t=0}^{2} \big(y^{2+t}\e[x\wedge y|y^{3-t}|y] + y^{2+t}\e[y|y^{3-t}|x\wedge y]\big)+o(\bm{s})\nonumber
\end{align}
\end{small}
\begin{lemma}\label{GMe}
\begin{equation}
  \nabla_{u\partial s_1}[y^2dxdy]\big|_{u=0,\bm{\tau}=0}= -{k\over 2}s_1[x^{2k-2}dxdy]+o(\bm{s})
\end{equation}
\end{lemma}
\begin{proof}
Set $v=\partial s_1$ in \eqref{GGM connection-chain}, we have
$$\nabla_{u\partial s_1}=u\p_{s_1}-\bm{b}(\bm{\tau},\bm{s})\{\p_{s_1}(b(\bm{\tau},\bm{s}))\} - u\bm{B}\{\p_{s_1}(b(\bm{\tau},\bm{s}))\}.$$
Since $u=0$, we only need to calculate $[-\bm{b}(\bm{\tau},\bm{s})\{\p_{s_1}(b(\bm{\tau},\bm{s}))\}(\beta_i)]$.

By \eqref{formula for b}, we have
$$\p_{s_1}(b(\bm{\tau},\bm{s}))=\p_x^{\sigma}\p_y^{\sigma^{-1}}+s_1\ho_C\{\p_x^{\sigma}\p_y^{\sigma^{-1}}, \p_x^{\sigma}\p_y^{\sigma^{-1}}\}+o(\bm{s}).$$
By \eqref{formula bm b}, \eqref{quantum diff}, \eqref{second order diff}, we have
\begin{align*}
  \bm{b}(\bm{\tau},\bm{s})\{\p_{s_1}(b(\bm{\tau},\bm{s}))\}(\ha)=&y^2\sigma+\sum_{s=0}^{2k-1}(-1)^{s-2}x^sy^2\sigma[x|x^{2k-s-1}]+\sum_{t=0}^3(-1)^{-t-2}y^{t+2}\sigma[y|y^{3-t}]\\
&+(\text{degree$\geq4$ term})+o(\bm{s}).
\end{align*}
After acted by the the perturbed projection \eqref{proj} (indeed only the term $y^2\sigma$ has nonvanishing projection), we have
\[[y^2\sigma+\sum_{s=0}^{2k-1}(-1)^{s-2}x^sy^2\sigma[x|x^{2k-s-1}]+\sum_{t=0}^3(-1)^{-t-2}y^{t+2}\sigma[y|y^{3-t}]]= {k\over 2}s_j[x^{2k-2}dxdy].\]

Similarly as in Corollary \ref{B 4 pt}, we have
\begin{corollary}\label{B 4 pt-exceptional}
 For $W=x^{2k}+y^4$, $G=\Z_2$, we have
  $$\<y^2, y^2, 1_\sigma, 1_\sigma\>^B= \frac{k}{2}.$$
\end{corollary}

\end{proof}
\section{Computation of four point correlators on A model}\label{computation on A model}

In this section, we will compute the A model invariants corresponding to the specific B-model invariants in Theorem \ref{recon}.

\subsection{Calculation of Type (I) invariants}
Firstly, we transform the insertion from B-model to A-model via the mirror map $\Phi$ in Definition \ref{mirror map}. We have $\Phi(xy) = 1|(\frac{2}{mw_1}, \frac{2}{mw_2})\>$, $\Phi(1_{a}) = x^{ak-1}y^{(m-a)l-1}dxdy|(0, 0)\>$. One is narrow and the other is broad. For simplicity, we set $1|(\frac{2}{mw_1}, \frac{2}{mw_2})\>$ as $1_{J^2}$. By Lemma \ref{Chern character}, all broad elemnents $f(x,y)dxdy|(0, 0)\>$ can be expressed as a linear combination of Chern character of $G$-equivariant Koszul matrix factorization $E_{\zeta}$. So we only need to consider the following PV invariants:
\begin{equation}
\<1_{J^2}, \Ch(E_{a}), \Ch(E_{b}), \Ch(E_{c})\>^{A}, \quad 0\leq a,b,c\leq m-1.
\end{equation}
The main result of this section is following
\begin{proposition}\label{specific invariant-A}
 \begin{align}
   \<1_{J^2}, \Ch(E_a), \Ch(E_b), \Ch(E_c)\>_{0, 4}^{PV}
= \left\{
     \begin{array}{ll}
       (m-1)(m-2)\cdot\frac{w_1w_2}{m}, & \hbox{$a=b=c$;} \\
       -(m-2)\cdot\frac{w_1w_2}{m}, & \hbox{$a=b\neq c$;} \\
       2\cdot\frac{w_1w_2}{m}, & \hbox{$a\neq b\neq c$.}
     \end{array}
   \right.
\end{align}
\end{proposition}

\subsubsection{Moduli space of W-spin structure}

Following the argument of \cite{FJR}, we have
\begin{lemma}\label{isotropy gp}
  For $(W, G)$ in Example \ref{main example}, $\mathcal{S}:=\W_{0, 4, G}(J^2, Id, Id, Id)$ is an $G$-gerbe on an orbifold $\mathbb{P}^1$. The orbifold $\mathbb{P}^1$ has three orbifold point,  with the local group $\Z/q\Z$ on each orbifold point. Here $q=m\cdot lcm(w_1, w_2)$.
\end{lemma}
\begin{proof}
  Let $\widetilde{W}=x^{mw_1}+y^{mw_2}+x^{(m+1)w_1}y^{-w_2}$ as in Lemma \ref{potential pertubation}. The generic point $(\cC, \cL_i, \phi_i)$ of $\mathcal{S}$ admits a isotropy group of order $G$, which is the automorphism group of any $\widetilde{W}$-structure over a fixed, smooth orbicurve $\cC$. Furthermore, there are three special points are represented by nodal curve $\cC=\cC_1\cup_p \cC_2$. Near each point it admits  an additional orbifold local group $\<\gamma_+\>$ , where $\gamma_+ \in G$ is the monodromy of the nodal point $p$. It is easy to deduce that $\gamma_+=(1/mw_1, 1/mw_2)$, which has order $q=m\cdot lcm(w_1, w_2)$.
\end{proof}

\begin{remark}
In fact, the $G$-gerbe structure here is not trivial, but it will not appear in the following argument.
\end{remark}

\subsubsection{The tautological bundle and rigidification}\label{sec: tau bundle}

Now consider $\pi: \mathcal{C} \rightarrow \mathcal{S}$ is the universal curve, $\cL_1$ and $\cL_2$ are the universal line bundles. Denote $K_i=\pi_* \cL_i$. We have
\begin{lemma}\label{H0}
$R^1\pi_*\cL_i=0$, i.e. $K_1$ and $K_2$ are line bundles on $\mathcal{S}$. 
\end{lemma}
\begin{proof}
We consider coherent sheaf $R\pi_* \cL_i$ on $\S$. Denote $L_i$ is the desingularization of $\cL_i$. On a generic point on $\S$, the degree of the $L_1$ is
$$(2g-2+4)\cdot \frac{1}{mw_1}-\frac{2}{mw_1}-0-0-0=0.$$
The same calculation tells $\deg L_2=0$. So on a generic point $p$, $R^1\pi_* \cL_i\big|_p=H^1(\cC, \cL_1)=0$, $R^0\pi_* \cL_i\big|_p=H^0(\cC, \cL_1)=\C$. Furthermore, on the three special point represented by nodal curve $\cC_1\cup_p \cC_2$,  a similar argument tells that the degree of $L_i$ on $\cC_1$ and $\cC_2$ are $0$ and $1$ respectively. So $K_1$ and $K_2$ are actual line bundles on $\S$.

\end{proof}

Consider the forgetful map $st: \S\rightarrow \M{0}{4}\simeq \mathbb{P}^1$, we have
  \begin{lemma}\label{int}
$\frac{1}{\deg st}\int_{\M{0}{4}}st_*c_1(K_1)=-1/mw_1$, $\frac{1}{\deg st}\int_{\M{0}{4}}st_*c_1(K_2)=-1/mw_2$.
\end{lemma}
\begin{proof}
Recall that $K_i=R\pi_*(\cL_i)$ in $K_*(S)$. This lemma can be deduced by the quantum Riemann-Roch  formula developed by Coates-Givental-Tseng and Chiodo. Here we use an equation in the proof of \cite[Theorem 6.3.3]{FJR}, which is valid in our case:
\begin{align*}
\frac{1}{\deg st}st_*c_1(R\pi_*(\cL_i))=&\big(\frac{(1/mw_1)^2}{2}-\frac{1/mw_1}{2}+\frac{1}{12}\big)\kappa_1-\big(\frac{1}{12}-
\frac{1}{2}\frac{2}{mw_1}(1-\frac{2}{mw_1})\big)\psi_1\\&-\frac{\psi_2+\psi_3+\psi_4}{12}+3\big(\frac{1}{12}-\frac{1}{2}\frac{1}{mw_1}(1-\frac{1}{mw_1})\big)\M{0}{4}(\Gamma)
\end{align*}
Then the first equality is followed by the fact that $\int_{\M{0}{4}}\kappa_1=\int_{\M{0}{4}}\psi_i=\int_{\M{0}{4}}\M{0}{4}(\Gamma)=1$. The proof of the second equality is similar.
\end{proof}

  In our case, we assume the broad marked point corresponding to $E_a$, $E_b$ or $E_c$ is $p_1$, $p_2$ or $p_3$ respectively. The remaining narrow marked point corresponding to $1_{J^2}$ is $p_0$. 
  
We denote the moduli space of rigidified $\widetilde{W}$-spin curve by $\mathcal{S}^{\rig}:=\W_{0, 4, G}^\rig(J^2, Id, Id, Id)$, and the pull back of $K_i$ on $\S^{rig}$ still by $K_i$, $i=1, 2$. 

\begin{lemma}\label{Z}
The morphism $Z_i(j): K_i \rightarrow \pi_*(\cL_i|_{p_j})\simeq \mathcal{O}_{\S^{rig}}$ degenerates only on  points in  $\S^{rig}$ represented by a nodal curve, which has $p_0$ and $p_j$ on one component.
\end{lemma}
\begin{proof}
$Z_i(j)$ is induced by $\cL_i\rightarrow \cL_i|_{p_j}\simeq \C$. Just observe that on the nodal curve mentioned above, we have $\deg L_i= -1$ on the component where $p_j$ lies on. On the other points of $\S$, $\deg L_i=0$ on the component where $p_j$ lies on.
\end{proof}

\begin{lemma}\label{rigidification}
For $i=1, 2$, $j=1, 2,3$, $Z_i(j): K_i\rightarrow \mathcal{O}_{\S^{rig}}$ satisfies
 \begin{equation}
   {Z_1(1)^{\otimes w_1} \over Z_2(1)^{\otimes w_2}}={Z_1(2)^{\otimes w_1} \over Z_2(2)^{\otimes w_2}}={Z_1(3)^{\otimes w_1} \over Z_2(3)^{\otimes w_2}}.
 \end{equation}
\end{lemma}
\begin{proof}
 By Lemma \ref{potential pertubation}, we know
  \begin{align*}
    \mathcal{L}_1^{\otimes mw_1}\simeq \omega^{log}_{\mathcal{C}}, \quad \mathcal{L}_1^{\otimes (m+1)w_1}\otimes \mathcal{L}_2^{\otimes -w_2}\simeq \omega^{log}_{\mathcal{C}}
  \end{align*}
  which implies (see Proposition 3.3.1 in \cite{PV2})
  \begin{align*}
    L_1^{\otimes mw_1}\simeq \omega_{C}(-p_0+p_1+p_2+p_3), \quad L_1^{\otimes (m+1)w_1}\otimes L_2^{\otimes -w_2}\simeq \omega_{C}(-p_0+p_1+p_2+p_3).
  \end{align*}
 Here we set the narrow marked point be $p_0$, the broad marked points be $p_1, p_2, p_3$. Then
   \begin{align*}
  L_1^{\otimes w_1}\otimes L_2^{\otimes -w_2}\simeq \mathcal{O}_C.
  \end{align*}
  Furthermore, by the definition of rigidification, we should have, for $i=1, 2, 3$,
  \begin{equation*}
    \mathrm{Res}_{p_i}( Z_1^{\otimes mw_1})=1, \quad  \mathrm{Res}_{p_i}(Z_1^{\otimes (m+1)w_1}\otimes Z_2^{\otimes -w_2})=1
  \end{equation*}
  So ${Z_1(j)^{\otimes w_1} \otimes Z_2(j)^{\otimes -w_2}}$ is the canonical trivialization of $\mathcal{O}_C$, for $j=1, 2, 3$
\end{proof}

Recall that $\mathbf{P}^{rig}_0(J^2, 1, 1,1)=\{\alpha, \beta\}$ is the fundamental matrix factorization in Defintion \ref{def of fmf}. 
\begin{lemma}\label{beta regular}
    The section $\beta$ is regular.
\end{lemma}
\begin{proof}
    By Lemma \ref{H0}, $R^1\pi_*\cL_i=0$. So the morphism $\beta_i: A_i\rightarrow B_i$ is a surjective morphism between vector bundles. Notice that $\beta$ is induced by $\beta_1+\beta_2: A_1\oplus A_2\rightarrow B_1\oplus B_2$, so it is regular.
\end{proof}
 
 Fix nonnegative integers $a,b,c\leq m-1$, we consider $\K:=\mathbf{P}^{rig}_0(J^2, 1, 1,1)\otimes Z^*(E_a\otimes E_b \otimes E_c)$, where $E_\bullet$ is the Koszul matrix factorization introduced in \eqref{E mf}. Then $\K$ is still a Koszul matrix factorization as following, set $\delta_i^{(j)}$ be the pull-back of $\delta_i$ in $Z^*(E_j)$, then define
\begin{align*}
  \widetilde{\alpha}=\alpha+\delta_0^{(a)}+\delta_0^{(b)}+\delta_0^{(c)}, \quad  \widetilde{\beta}=\beta+\delta_1^{(a)}+\delta_1^{(b)}+\delta_1^{(c)}
\end{align*}
Set \begin{equation*}
  L=B_1\oplus B_2\oplus \mathcal{O}^{\oplus 3}.
\end{equation*}
Then $\widetilde{\alpha}$ and $\widetilde{\beta}$ are sections of $p^*(L^\vee)$ and $p^*(L)$ respectively. We have
\begin{equation}
  \K=\{\widetilde{\alpha}, \widetilde{\beta}\}=\{\alpha+\delta_0^{(a)}+\delta_0^{(b)}+\delta_0^{(c)}, \beta+\delta_1^{(a)}+\delta_1^{(b)}+\delta_1^{(c)}\},
 \end{equation}
 where $\delta_i^{(a)}$ is the pull-back of $\delta_i$ in $Z^*(E_a)$.
 .
 We treat $\K$ as a complex on $X$, which means
 \begin{equation}\label{cpx}
    \K=
 \left(\oplus_i\bigwedge^{i}p^*(L^\vee), \widetilde{\alpha}\wedge+\iota_{\widetilde{\beta}}\right)
 \end{equation}

 By \cite[Page 63 Step 4]{PV2}, we know $\K$ is strictly exact off the zero section of $X$ (i.e ${\S^{rig}}$) for any $a,b,c$. So the localized Chern character of $\K$ exists, which is denoted by $\Ch^{\S^{rig}}_X(\K)\in A({\S^{rig}}\rightarrow X)$. Furthermore, by \cite{Gue}, the PV virtual cycle can be expressed as
\begin{equation}\label{cvir}
c_{vir}=\Td(L)\cup \Ch^{\S^{rig}}_X(\K)[X].
 \end{equation}

\subsubsection{Case $a\neq b\neq c$ }\label{case a b c neq}

In this subsection, we will prove the following.
\begin{proposition}\label{nondeg case}
 $$ \<1_{J^2}, \Ch(E_a), \Ch(E_b), \Ch(E_c)\>^A=2\cdot\frac{w_1w_2}{m}, \quad a\neq b\neq c$$
\end{proposition}
 In order to prove the above proposition, we use a similar argument in \cite{Gue} to compute $c_{vir}$. The main idea is to deform $\K$ to another complex $\widetilde{\K}$, which is homotopic equivalent to $\K$ and admits a $\C^*$ action. Then we can apply localization technique to calculate $\Ch^{\S^{rig}}_X(\widetilde{\K})=\Ch^{\S^{rig}}_X(\K)$.

Now we define a new complex
\begin{equation}
 \K(t):=\{t\widetilde{\alpha}, \widetilde{\beta}\}.
\end{equation}Note that $\K(1)=\K$. Now define $\widetilde{\K}:=\K(0)$.
\begin{lemma}\label{exact lem}
 In the case $a\neq b\neq c$, $\K(t)$ is strictly exact off ${\S^{rig}}$ for $\forall t\in [0, 1]$.
\end{lemma}
\begin{proof}
  We need to check $\widetilde{\K}$ is strictly exact off $\S$, with the differential $\widetilde{\beta}=\beta+\delta_1^{(a)}+\delta_1^{(b)}+\delta_1^{(c)}$. Denote $Z(\beta)$ and $Z(\delta_1^{(\bullet)})$ as the zero locus of $\beta$ and $\delta_i^{(\bullet)}$ on $X$ respectively. It suffices to prove $$Z(\beta)\cap Z(\delta_1^{(a)})\cap Z(\delta_1^{(b)})\cap Z(\delta_1^{(c)})=\S^{rig}\subset X.$$ 
  By definition of $\beta$, $Z(\beta)=\rm{tot}(K_1\oplus K_2)$. By \eqref{E mf}, the restriction of $\delta_1^{(a)}$ on $Z(\beta)$ corresponds to the morphism $Z_1(1)^{\otimes w_1}-\zeta_a Z_2(1)^{\otimes w_2}: K_1\oplus K_2\rightarrow \mathcal{O}$, similar as $\delta_1^{(b)}$ and $\delta_1^{(c)}$. By $a\neq b\neq c$ and Lemma \ref{rigidification}, we have 
  $$Z(\beta)\cap Z(\delta_1^{(a)})\cap Z(\delta_1^{(b)})\cap Z(\delta_1^{(c)})=\bigcap_{i, j}\ker Z_i(j)^{\otimes w_i}.$$
  By Lemma \ref{Z}, $\bigcap_{i, j}\ker Z_i(j)^{\otimes w_i}=\bigcap_{i, j}\ker Z_i(j)=\S^{rig}$. 
\end{proof}
By homotopy invariance of localized Chern character, $Ch^{\S^{rig}}_X(\widetilde{\K})=Ch^{\S^{rig}}_X(\K)$. And the differential of $\widetilde{\K}$ is $\widetilde{\beta}$, which is a section of the vector bundle $p^*L=p^*(B_1^{\vee}\oplus B_2^\vee\oplus \mathcal{O}^{\oplus 3})$ on $X$. Now assign $\C^*$-action on $X$ and $L$ as following:
\begin{itemize}
\item trivial on $S$;
\item scaling fibers with weight $w_2$ on $A_1$ and $B_1$, i.e $\lambda\cdot v=\lambda^{l}v$, for $\lambda\in \C^*$;
\item scaling fibers with weight $w_1$ on $A_2$ and $B_2$;
\item scaling fibers with weight $w_1w_2$ on $\mathcal{O}^{\oplus 3}$, $b=1, 2, 3$.
\end{itemize}

It is easy to see that ${\S^{rig}}$ is the fixed point of the $\C^*$-action on $X$. $\widetilde{\beta}$ is invariant with respect to the above $\C^*$-action. Now we can apply localization technique (see Section 1 in \cite{Gue}). Assume $N$ is the normal bundle of $\iota: {\S^{rig}} \hookrightarrow X$, we have $N\simeq A_1\oplus A_2$.
\begin{lemma}\label{c_vir} In the case $a\neq b\neq c$,
$$c_{vir}=-w_1w_2(w_1c_1(K_1)+w_2c_1(K_2)).$$

\end{lemma}
\begin{proof}
In the localized equivariant Chow ring $A_*^{\C^*}({\S^{rig}})_q$ with equivariant parameter $q$, we have
\begin{align*}
c_{vir}=\Td(L)\cdot \Ch^S_X(\widetilde{\K})[X]&=\Td(L)\cdot \Ch^S_X(\widetilde{\K})\cdot\iota_*\big(\frac{[{\S^{rig}}]}{c^{\C^*}_{top}(N)}\big)\\
                                         &=\Td(L)\cdot \frac{\Ch(\iota^*\widetilde{\K})}{c^{\C^*}_{top}(N)}\\
                                         &=\Td(L)\cdot \frac{\Ch(\sum_{k\geq 0}(-1)^k\bigwedge^kL^\vee)}{c^{\C^*}_{top}(N)}\\
                                         &=\frac{\Td(L)}{c^{\C^*}_{top}(N)}\cdot\frac{c^{\C^*}_{top}(L)}{\Td(L)}\\
                                         &=\frac{c^{\C^*}_{top}(B_1\oplus B_2\oplus \mathcal{O}^{\oplus 3})}{c^{\C^*}_{top}(A_1\oplus A_2)}\\
                                         &=\frac{c^{\C^*}_{top}(\mathcal{O}^{\oplus 3})}{c^{\C^*}_{top}(K_1\oplus K_2)}\in A_*^{\C^*}({\S^{rig}})_q
                                         \end{align*}
                                          The first equality is \eqref{cvir}, the second one is by Atiyah-Bott localization formula, the third one is by projection formula, the forth is by \eqref{cpx}, the fifth one is due to the fact that
                                          $$\Ch(\sum_{k\geq 0}(-1)^k\bigwedge^kL^\vee)=c_{top}(L)/\Td(L).$$

                                         Now for a vector bundle $E$ with $\C^*$ action on fiber of weight $a$, we have,
$$c^{\C^*}_{top}(E)=(aq)^{rk(E)}\cdot\left(1+\frac{c_1(E)}{aq}+\frac{c_2(E)}{(aq)^2}+\cdots+\frac{c_{rk(E)}(E)}{(aq)^{rk(E)}}\right).$$
Then we have
\begin{align*}
c_{vir}=\lim_{q\rightarrow0}\frac{c^{\C^*}_{top}(\mathcal{O}^{\oplus 3})}{c^{\C^*}_{top}(K_1\oplus K_2)}=\lim_{q\rightarrow0}\frac{(w_1w_2q)^3}{(w_2q+c_1(K_1))(w_1q+c_1(K_2))} =-w_1w_2(w_1c_1(K_1)+w_2c_1(K_2)).
\end{align*}
\end{proof}

\emph{Proof of Proposition \ref{nondeg case}:} Recall that the four-point correlator in Proposition \ref{nondeg case} can be expressed by
\begin{equation}
\<1_{J^2}, \Ch(E_a), \Ch(E_b), \Ch(E_c)\>_{0, 4}^{PV}=\frac{1}{\deg st}\int_{\S^{rig}}c_{vir}
\end{equation}

where $c_{vir}$ is expressed by Lemma \ref{c_vir} in the case $a\neq b\neq c$. By Lemma \ref{int}, we have\footnote{Here we use the same notation $st: \S^{rig}\rightarrow \M{0}{4}$ and  $st: \S\rightarrow \M{0}{4}$, but the integration is the same.}
$$\frac{1}{\deg st}\int_{\S^{rig}}c_1(K_1)=-{1\over mw_1}, \quad \frac{1}{\deg st}\int_{\S^{rig}}c_1(K_2)=-{1\over mw_2}.$$
So
\begin{equation*}
 \frac{1}{\deg st} \int_{\S^{rig}}c_{vir}=-\frac{1}{\deg st}w_1w_2\left(w_1\int_{\S^{rig}}c_1(K_1)+w_2\int_{\S^{rig}}c_1(K_2)\right)={2w_1w_2\over m}.
\end{equation*}

\subsubsection{Case $a=b=c$}

In this subsection, we will prove the following.
\begin{proposition}\label{deg case}
 $$ \<1_{J^2}, \Ch(E_a), \Ch(E_b), \Ch(E_c)\>_{0, 4}^{PV}=(m-1)(m-2)\cdot\frac{w_1w_2}{m}, \quad a=b=c$$
\end{proposition}

\textbf{Notation:} For simplifying notation, we denote  $S_{abc}:=\<1_{J^2}, \Ch(E_a), \Ch(E_b), \Ch(E_c)\>_{0, 4}^{PV}$. Here $a, b, c$ are element in the cyclic group $\Z_m$.

\begin{lemma}\label{shift}For any $a, b, c, d\in \Z_m$,
\begin{equation}
    S_{abc}=S_{a+d,b+d,c+d}.
\end{equation}
\end{lemma}
\begin{proof}
  Set $g_d=(1, \exp({2d\pi \sqrt{-1}\over mw_2}))\in G_W$. By \eqref{ch}, we have
  $$g_d(\Ch(E_a))=\Ch(E_{a+d}),\quad \text{for any  } a, d\in \Z_m.$$
  By Proposition \ref{GI},
  \begin{align*}
    S_{abc}&= \<1_{J^2}, \Ch(E_a), \Ch(E_b), \Ch(E_c)\>_{0, 4}^{PV}\\
    &= \<1_{J^2}, g_d(\Ch(E_a)), g_d(\Ch(E_b)), g_d(\Ch(E_c))\>_{0, 4}^{PV}\\
    &=\<1_{J^2}, \Ch(E_{a+d}), \Ch(E_{b+d}), \Ch(E_{c+d})\>_{0, 4}^{PV}\\
    &=S_{a+d,b+d,c+d}.
  \end{align*}
\end{proof}

\emph{Proof of Proposition \ref{deg case}:} By Lemma \ref{shift}, it suffices to calculate $S_{000}$. By \eqref{sum vanishing},
\begin{equation}\label{S000}
  S_{000}=-\sum_{i=1}^{m-1}S_{i00}.
\end{equation}
By \eqref{sum vanishing}, Proposition \ref{nondeg case} and Lemma \ref{shift}, we have, for $i\neq 0$
\begin{equation*}
  S_{i00}=-\sum_{j=1}^{m-1}S_{ij0}=-S_{ii0}-(m-2)\cdot\frac{2w_1w_2}{m}=-S_{00,m-i}-(m-2)\cdot\frac{2w_1w_2}{m},
\end{equation*}
which implies
\begin{equation}\label{sum two}
  S_{i00}+S_{m-i,0,0}=-(m-2)\cdot\frac{2w_1w_2}{m}
\end{equation}
Substitute \eqref{sum two} into \eqref{S000}, we obtain
\begin{equation}\label{S000}
  S_{000}=(m-1)(m-2)\cdot\frac{w_1w_2}{m}.
\end{equation}

\subsubsection{Case $a=b\neq c$}

In this subsection, we will prove the following.
\begin{proposition}\label{semideg case}
 $$ \<1_{J^2}, \Ch(E_a), \Ch(E_b), \Ch(E_c)\>_{0, 4}^{PV}=-(m-2)\cdot\frac{w_1w_2}{m}, \quad a=b\neq c$$
\end{proposition}
\subsubsection{Homogenous case}
Here we prove Proposition \ref{semideg case} for the case $w_1=w_2=1$.  In this case, there is an $S_2$-action on $\mathbb{A}^2$ which exchange $x$ and $y$. This action keeps the LG potential $W=x^m+y^m$ invariant. And it induces a natural $S_2$-action on the state space $\mathscr{H}_{W, G}$. We have the following
\begin{lemma}\label{S2 invariance}($S_2$-invariance)Suppose $\alpha_i\in \mathscr{H}_{\gamma_i}$, $\sigma\in S_2$,  and $\sigma$ commutes with $\gamma_i$,  we have
	\[\<\alpha_1, \alpha_2, \ldots, \alpha_n\>^A=\<\sigma(\alpha_1), \sigma(\alpha_2), \ldots, \sigma(\alpha_n)\>^A\]
\end{lemma}
\begin{proof}
	Since $\sigma$ commutes with $\gamma_i$, we have a natural $S_2$-action on the moduli space $\W_{0, n, G}(\overline{\gamma})$, which sends the $\widetilde{W}$-spin curve $(\cC, \cL_1, \cL_2)$ to $(\cC, \cL_2, \cL_1)$. Notice that the genus of $\cC$ is zero, and the degree of $\cL_1$ and $\cL_2$ equals and their monodormies on marked points are the same, we have $\cL_1\simeq \cL_2$, so this is actually trivial action. In the construction of fundamental matrix factorization in Section \ref{Pre:fmf}. we can choose the resolution $[A_i\rightarrow B_i]$ satisfying $A_1\simeq A_2$, $B_1\simeq B_2$. Then there is a natural $S_2$-action on $X$, and the morphism $Z: X\rightarrow \mathbb{A^{\overline{\gamma}}}$ is $S_2$-invariant. Furthermore, we choose the section $\alpha$, $\beta$ compatible with the $S_2$-action, then the fundamental matrix factorization $\mathbf{P}^{rig}_0(\overline{{\gamma}})$ is $S_2$-equivariant. By a similar argument as in the proof of Lemma \ref{GI}, we have $c_{vir}$ is $S_2$-invariant.
\end{proof}

\begin{lemma}\label{homogenous case}
  For $W=x^m+y^m$, $G=\<J\>$,
 $$ \<1_{J^2}, \Ch(E_a), \Ch(E_b), \Ch(E_c)\>^A=-\frac{m-2}{m}, \quad a=b\neq c$$
\end{lemma}
\begin{proof}
  For the case $w_1=w_2=1$, there is an additional $S_2$-symmetry on the LG model, which exchange $x$ and $y$. Furthermore, PV invariant is invariant under this symmetry. When $x$ and $y$ exchanges, $\Ch(E_a)$ changes to $\Ch(E_{m-1-a})$, by \eqref{ch} and the equality $-\zeta_a^{m-i}=\zeta_{m-1-a}^i$, for any $a, i\in \Z_m$. So for any $i\in \Z_m$
  \begin{align}\label{8.22}
    S_{i00}=S_{m-1-i,m-1,m-1}=S_{-i,0,0}=S_{m-i,0,0}
  \end{align}
  where the second equality is by Lemma \ref{shift}.
  Now substitute  \eqref{8.22} into \eqref{sum two}, then we get $S_{i00}=-\frac{m-2}{m}$. Now use Lemma \ref{shift} to complete the proof.
\end{proof}

\subsubsection{Quasi-homogeneous case}\label{inhomogenous cal}
Now we consider the case for general $w_i$, $W=x^{mw_1}+y^{mw_2}$. The idea for this case originates from A.Polishchuk \cite{Pol}. He notes that there is a natural map $\mathbb{A}^2\rightarrow \mathbb{A}^2: (x, y)\mapsto (x^{w_1}, y^{w_2})$, and $W$ is the pull-back of $w=x^m+y^m$, which is exactly the LG potential in the homogeneous case. He conjectures that this will induce some relation on the fundamental matrix factorization and PV invariants between  LG pairs $(W, G)$ and $(w, \<J\>)$. In the following, we will see that this is actually  true for the invariants in Proposition \ref{semideg case}.

Recall that we have a moduli space of rigidified spin curve $\S^\rig$ in Lemma \ref{isotropy gp}.  Denote $\S^{\rig}$ in the case $(W, G)$ and $(w, \<J\>)$ by $\S^\rig_{W, G}$ and $\S^\rig_{w, \<J\>}$ respectively. Then there is natural finite morphism
\begin{equation*}
  \rho: \S^\rig_{W, G}\rightarrow \S^\rig_{w, \<J\>}
\end{equation*}
which maps the point $(\mathcal{C}, \mathcal{L}_1, \mathcal{L}_2)\in \S^\rig_{W,G}$ to $(\mathcal{C}, \mathcal{L}_1^{\otimes w_1}, \mathcal{L}_2^{\otimes w_2})\in \S^\rig_{w,\<J\>}$.

\begin{lemma}\label{dgree of rho}
 The following diagram of finite morphisms commutes
$$\xymatrix{
  S^\rig_{W, G} \ar[dr]_{st_{W, G}} \ar[r]^{\rho}
                &  \S^\rig_{w,\<J\>} \ar[d]^{st_{w, \<J\>}}  \\
                &  \overline{\mathcal{M}}_{0,4}             }.$$
\end{lemma}

Due to Lemma \ref{H0}, we have tautological line bundles $K_i:=\pi_*\cL_i$ on $\S^\rig_{W,G}$, and $\overline{K}_1$, $\overline{K}_2$ on $\S^\rig_{w, \<J\>}$ with a similar construction.
\begin{lemma}\label{pull back rho}
We have, for $i=1, 2$
  \begin{equation*}
    \rho^*(\overline{K}_i)\simeq K_i^{\otimes w_i}.
  \end{equation*}
  Furthermore, under this isomorphism, $Z_i(j)^{w_i}=\rho^*\overline{Z}_i(j)$, for $i=1, 2$, $j=1,2,3$.
\end{lemma}
\begin{proof}
 For a smooth curve $\mathcal{C}$, there is a natural map $H^0(\mathcal{C}, \cL_i)^{\otimes w_i}\rightarrow H^0(\mathcal{C}, \cL_i^{\otimes w_i})$, which induces a morphism between line bundles
 $$f:K_i^{\otimes w_i}\rightarrow \rho^*(\overline{K}_i)$$
 On the generic point $p=(\mathcal{C}, \mathcal{L}_1, \mathcal{L}_2)$ where $\mathcal{C}$ is smooth, $f$ is injective on the fiber of $p$. Since $f$ is a morphism of line bundles, so it is an isomorphism on generic fiber. By Lemma \ref{int}, $\deg K_i^{\otimes w_i}=\rho^*(\overline{K}_i)=1/m$, so $f$ is an isomorphism. The first statement is proved.

 For any $W$-spin curve $P=(\mathcal{C}, \cL_1, \cL_2)$ and a marked point $p_j$ on $\mathcal{C}$, we have the following commutative diagram
 \begin{equation*}
   \CD
     H^0(\mathcal{C}, \cL_i)^{\otimes w_i} @> >> H^0(\mathcal{C}, \cL_i^{\otimes w_i}) \\
     @V Z_i(j)^{\otimes w_i}\big|_{P} VV @V \overline{Z}_i(j)\big|_{\rho(P)} VV  \\
     \left(\cL_i|_{p_j}\right)^{\otimes w_i} @>>>  \left(\cL_i^{\otimes w_i}\right)|_{p_j}
   \endCD
 \end{equation*}
 which proves the second statement.
\end{proof}

Following \eqref{E mf}, we define matrix factorizations $E_{\bullet}$ and $\overline{E}_{\bullet}$ for $(W, G)$ and $(w, \<J\>)$ respectively.

\begin{proposition}\label{quasi-hom}
For any $a, b, c\in\Z_m$,
  $$ \<1_{J_W^2}, \Ch(E_a), \Ch(E_b), \Ch(E_c)\>_{0, 4}^{W, G}=w_1w_2\cdot \<1_{J^2}, \Ch(\overline{E}_a), \Ch(\overline{E}_b), \Ch(\overline{E}_c)\>_{0, 4}^{w, \<J\>}$$
\end{proposition}
\begin{proof}
  By the definition of PV invariant, we should compare the following class.
  \begin{align*}
   c_{vir}^{W, G}= &\Td(K_1\oplus K_2)^{-1}\cup \Ch\left[(p_{W,G})_*(\mathbf{P}^{rig}_{0}(J^2_W, 1,1,1)\otimes Z^*(E_a\otimes E_b \otimes E_c))\right],\\
   c_{vir}^{w, \<J\>}= &\Td(\overline{K}_1\oplus \overline{K}_2)^{-1}\cup \Ch\left[(p_{w,\<J\>})_*(\overline{\mathbf{P}}^{rig}_0(J^2, 1, 1, 1)\otimes \overline{Z}^*(\overline{E}_a\otimes\overline{E}_b \otimes \overline{E}_c))\right],
  \end{align*}
  where $\mathbf{P}^{rig}_0=\{\alpha, \beta\}$ and $\overline{\mathbf{P}}^{rig}_0=\{\overline{\alpha}, \overline{\beta}\}$ are the fundamental matrix factorizations on $X_{W, G}$ and $X_{w, \<J\>}$ in Definition \ref{def of fmf} respectively, and $p_{\bullet}: X_{\bullet}\rightarrow \S^{\rig}_{\bullet}$ is the projection.

  Consider the following commutative diagram
  \begin{equation*}
  \CD
    Z(\beta) @> \iota_{Z(\beta)} >> X_{W, G} @>p_{W,G}>> \S^{\rig}_{W, G}\\
    @V  VV @V \rho_X VV @V  \rho VV  \\
    Z(\overline{\beta}) @>\iota_{Z(\overline{\beta})} >>X_{w, \<J\>} @>p_{w, \<J\>}>>\S^{\rig}_{w, \<J\>}
  \endCD
  \end{equation*}

By Lemma \ref{beta regular}, $\beta$ is regular.  Using Proposition \ref{mf-cpx}, we know the complex
  $(p_{W,G})_*(\mathbf{P}\otimes Z(E_a\otimes E_b \otimes E_c))$ is quasi-isomorphic to
   $$K_{\mathrm{eff}}=(p_{W,G}\circ \iota_{Z(\beta)})_*( Z\circ\iota_{Z(\beta)})^*(E_a\otimes E_b \otimes E_c).$$
   By definition of $\beta$ and $Z$, the map $Z\circ\iota_{Z(\beta)}: Z(\beta)\simeq \rm{tot}(K_1\oplus K_2) \rightarrow \mathbb{A}^3\times \mathbb{A}^3$ is given fiber-wise by
  \begin{equation}\label{8.26}
    (v_1, v_2)\mapsto  (Z_1(1)v_1, Z_1(2)v_1, Z_1(3)v_1, Z_2(1)v_2, Z_2(2)v_2, Z_2(3)v_2)
  \end{equation}
Since $\mathbf{P}^{rig}_0\otimes Z(E_a\otimes E_b \otimes E_c)$ is strictly exact off $\S^{\rig}_{W, G}$, the complex$K_{\mathrm{eff}}$
 is a cohomology bounded complex on $\S^{\rig}_{W, G}$. Now we describe $K_{\mathrm{eff}}$ explicitly via \eqref{E mf} and \eqref{8.26}. For $j=1,2,3$, we consider the morphism
\begin{align*}
  &\phi_j=Z_1(j)^{w_1}-\zeta_jZ_2(j)^{w_2}: \mathrm{Sym}^{w_1}K_1\oplus \mathrm{Sym}^{w_2}K_2\rightarrow \mathcal{O}_j^\vee\\
  &\psi_j=\sum_{i=0}^{m-1}\zeta_j^i Z_1(j)^{(m-1-i)w_1}\cdot Z_2(j)^{iw_2}: \bigoplus_{i=0}^{m-1}\mathrm{Sym}^{(m-1-i)w_1}K_1\otimes \mathrm{Sym}^{iw_2}K_2\rightarrow\mathcal{O}_j
\end{align*}

Set $L=\mathcal{O}^{\oplus 3}$, $\phi=(\phi_1, \phi_2, \phi_3):  \mathrm{Sym}^{w_1}K_1\oplus \mathrm{Sym}^{w_2}K_2\rightarrow L^\vee$, $\psi$ is defined similarly via $\psi_i$, then $K_{\mathrm{eff}}$ is the Koszul complex
 $$K_{\mathrm{eff}}=\left(\bigoplus_{i,j\geq 0}\mathrm{Sym}^i(K_1\oplus K_2)^\vee\otimes \bigwedge^jL^\vee,\quad \psi\wedge+\iota_{\phi}\right).$$
We splitting $K_{\mathrm{eff}}$ into
$$K_{\mathrm{eff}}=\bigoplus_{0\leq i\leq w_1-1, 0\leq j\leq w_2-1} K_{i,j},$$
where $K_{i,j}=\bigoplus_{p,q\geq 0}\mathrm{Sym}^{pw_1+i}K_1^\vee\otimes \mathrm{Sym}^{qw_2+j}K_2^\vee\otimes \bigwedge^\bullet L^\vee$. By the definition of $\phi$ and $\psi$, the differential $\psi\wedge+\iota_{\phi}$ acts on each $K_{i,j}$. K-theoretically speaking, $K_{i,j}=K_{0,0}\cdot K_1^{-i}\cdot K_2^{-j}$, then
\begin{equation}
  K_{\mathrm{eff}}=K_{0,0}\frac{1-K_1^{-w_1}}{1-K_1^{-1}}\frac{1-K_2^{-w_2}}{1-K_2^{-1}}.
\end{equation}
This will imply
\begin{align}\label{8.28}
   c_{vir}^{W, G}= &\Td(K_1\oplus K_2)^{-1}\cup \Ch\left(K_{\mathrm{eff}}\right)\nonumber\\
   &=\frac{1-e^{-c_1(K_1)}}{c_1(K_1)}\frac{1-e^{-c_1(K_2)}}{c_1(K_2)}\Ch\left(K_{0,0}\right)\frac{1-e^{-w_1c_1(K_1)}}{1-e^{-c_1(K_1)}}\frac{1-e^{-w_2c_1(K_2)}}{1-e^{-c_2(K_2)}}\nonumber\\
   &=\Ch\left(K_{0,0}\right)\frac{1-e^{-w_1c_1(K_1)}}{c_1(K_1)}\frac{1-e^{-w_2c_1(K_2)}}{c_2(K_2)}\nonumber\\
   &=w_1w_2\cdot\Td(K_1^{\otimes w_1}\oplus K_2^{\otimes w_2})^{-1}\cup\Ch\left(K_{0,0}\right)
\end{align}
Mow perform a similar argument on the $c_{vir}^{w, \<J\>}$. We obtain a similar complex
$$\overline{K}_{\mathrm{eff}}=\left(\bigoplus_{i,j\geq 0}\mathrm{Sym}^i(\overline{K}_1\oplus \overline{K}_2)^\vee\otimes \bigwedge^j\overline{L}^\vee,\quad \overline{\psi}\wedge+\iota_{\overline{\phi}}\right),$$
where $\overline{\phi}=(\overline{\phi}_1, \overline{\phi}_2, \overline{\phi}_3)$ is defined as following ($\overline{\psi}$ is defined similarly)
\begin{align*}
\overline{\phi}_j=\overline{Z}_1(j)-\zeta_j\overline{Z}_2(j): \overline{K}_1\oplus \overline{K}_2\rightarrow \mathcal{O}_j^\vee.
\end{align*}
By Lemma \ref{pull back rho}, we have
\begin{equation}\label{K00}
  \rho^*\overline{K}_{\mathrm{eff}}=K_{0,0}.
\end{equation}
Combining \eqref{8.28} and \eqref{K00}, we have
\begin{equation}\label{8.29}
c_{vir}^{W, G}= w_1w_2\cdot \rho^*c_{vir}^{w, \<J\>} .
\end{equation}
Finally, by Lemma \ref{dgree of rho}, we have
\begin{align*}
 \<1_{J^2}, \Ch(\overline{E}_a), \Ch(\overline{E}_b), \Ch(\overline{E}_c)\>_{0, 4}^{w, \<J\>}&=\frac{1}{\deg st_{w, \<J\>}}\int_{\S^{\rig}_{w,\<J\>}}c_{vir}^{w, \<J\>}\\
  &=\frac{1}{\deg st_{w, \<J\>}\cdot \deg\rho}\int_{\S^{\rig}_{W, G}}\rho^*c_{vir}^{w, \<J\>}\\
  &=\frac{1}{\deg st_{W, G}}\int_{\S^{\rig}_{W, G}}(w_1w_2)^{-1}\cdot c_{vir}^{W, G}\\
  &=(w_1w_2)^{-1}\<1_{J_W^2}, \Ch(E_a), \Ch(E_b), \Ch(E_c)\>_{0, 4}^{W, G}
\end{align*}
\end{proof}

\emph{Proof of Proposition \ref{semideg case}:} This is by Proposition \ref{quasi-hom} and Lemma \ref{homogenous case}.

\subsection{Calculation of Type (II) invariants}
Suppose $W=x^{2k}+y^4$, $G=\<J, (\e^{2\pi\sqrt{-1} \over k}, 1), (1, \e^{\pi\sqrt{-1}})\>$, which is the mirror of $G^T=\Z_2$. Set $h=(\e^{\pi\sqrt{-1} \over k}, \e^{3\pi\sqrt{-1} \over 2})\in G$, by Definition \ref{mirror map}, $\Phi(y^2)=1|h\>=:1_h$. In this section, we calculate  the A-model invariants $\<\Ch(E_0), \Ch(E_1), 1_h, 1_h\>^A$.

For $i=1, 2$, set $K_i=\pi_*\cL_i$. We have
\begin{lemma}\label{H0-e}
$R^1\pi_*\cL_1=0$, i.e. $K_1$ is line bundles on $\mathcal{S}^{rig}$. $\cL_2$ satisfies $R^0\pi_*\cL_2=R^1\pi_*\cL_2=0$ on $\S^{rig}\backslash \S^{rig}_0$, where $\S_0$ contains the points represented by the (rigidified $W$-spin) nodal curves with two broad marked points $p_1$, $p_2$ on the same component. On $s_0\in \S^{rig}_0$,  $R^0\pi_*\cL_2=R^1\pi_*\cL_2=\C$.
\end{lemma}
\begin{proof}
Suppose $L_1$ is the desingularization of $\cL_1$, the degree of $L_1$ on generic point representing smooth curve and $s_0$ is $0$. On the point representing the nodal curve with two broad marked points on the different components, the monodromy on the nodal point is $(1, -1)$, the degrees of $L_1$ on two components are both $0$. Denote the nodal point as $n\in C$, the trivial monodromy on $\cL_1|_n$ implies $H^0(n, \cL_1|_n)=\C$. We have the following exact sequence
\begin{align*}
  0\rightarrow H^0(C, \cL_1)\rightarrow H^0(C_1, \cL_1)\oplus H^0(C_2, \cL_1)\rightarrow H^0(n, \cL_1|_n)\rightarrow H^1(C, \cL_1)\rightarrow 0
\end{align*}
The third arrow is surjection, which implies $H^0(C, \cL_1)=\C$ and $H^1(C, \cL_1)=0$.

  The calculation of $\cL_2$ is similar as the proof of Lemma \ref{H0}.

\end{proof}
\begin{lemma}\label{Z-e}
Foe $j=1,2$, the morphism $Z_1(j): K_1 \rightarrow \pi_*(\cL_1|_{p_j})\simeq \mathcal{O}_{S^{rig}}$ is isomorphism on $S^{rig}$ for two broad marked points $p_1, p_2$.
\end{lemma}
\begin{proof}
As in the proof of Lemma \ref{H0-e}, for all points $s\in S^{rig}$ corresponding to a (nodal) curve $C$, we always have $H^0(C, \cL_1)=\C$.
\end{proof}

Firstly, we consider the invariant $\<\Ch(E_0), \Ch(E_1), 1_h, 1_h\>_{0, 4}$. Similar as in Section \ref{case a b c neq}, this invariant will correspond to a Koszul matrix factorization $\K:=\mathbf{P}^{rig}_0(1, 1, h, h)\otimes Z^*(E_0\otimes E_1)=\{\widetilde{\alpha}, \widetilde{\beta}\}$, where $E_\bullet$ is the Koszul matrix factorization introduced in \eqref{E mf},
\begin{align*}
  \widetilde{\alpha}=\alpha+\delta_0^{(0)}+\delta_0^{(1)}, \quad  \widetilde{\beta}=\beta+\delta_1^{(0)}+\delta_1^{(1)}
\end{align*}
Here $\delta_i^{(j)}$ is the pull-back of $\delta_i$ in $Z^*(E_j)$. Similar as in Section \ref{case a b c neq}, we set $\K(t):=\{t\widetilde{\alpha}, \widetilde{\beta}\}, \widetilde{\K}:=\K(0)$.
\begin{lemma}
$\K(t)$ is strictly exact off $\S^{rig}$ for $\forall t\in [0, 1]$.
\end{lemma}
\begin{proof}
The proof is a slight modification of that of Lemma \ref{exact lem}. On $\S^{rig}\backslash \S^{rig}_0$, $Z(\beta)=K_1$. Then by Lemma \ref{Z-e}
$$Z(\delta_1^{(0)})\cap Z(\delta_1^{(1)}) \cap Z(\beta)=\bigcap_{j=1,2}\ker{Z_1(j)^{\otimes k}}=\bigcap_{j=1,2}\ker{Z_1(j)}=\S^{rig}\backslash \S^{rig}_0.$$

On a point $s\in \S^{rig}_0$, $\ker\beta_2=\C$ by Lemma \ref{H0-e}. So on the fiber of $s$, $Z(\beta)=K_1|_{s}\times K_2|_s\simeq  \mathbb{A}^1\times \mathbb{A}^1$. Suppose $v$ is the coordinate of $\mathbb{A}^1$. On $s$,  $Z_2(i): \mathbb{A}^1\rightarrow \mathcal{O}_{s}\simeq  \mathbb{A}^1$ is induced by the map $H^0(C, \cL_2)\rightarrow \cL_2|_{p_i}\simeq \C$, so it is an isomorphism. Furthermore, the restriction of $\delta_1^{(0)}$ on $Z(\beta)$ corresponds to the morphism $Z_1(1)^{\otimes k}-\sqrt{-1}Z_2(1)^{\otimes 2}: \mathbb{A}^1\times \mathbb{A}^1\rightarrow \mathbb{A}^1$, when that of $\delta_1^{(1)}$ corresponds to $Z_1(2)^{\otimes k}+\sqrt{-1}Z_2(2)^{\otimes 2}$. By the same argument as Lemma \ref{rigidification}, one has
$$\frac{Z_1(1)^{\otimes k}}{Z_2(1)^{\otimes 2}}=\frac{Z_1(2)^{\otimes k}}{Z_2(2)^{\otimes 2}}.$$
Since $-\sqrt{-1}\neq \sqrt{-1}$, on $s$, we have
$$Z(\delta_1^{(0)})\cap Z(\delta_1^{(1)}) \cap Z(\beta)=\bigcap_{i, j=1,2}\ker{Z_i(j)^{\otimes k}}=\bigcap_{i,j=1,2}\ker{Z_i(j)}=\{s\}.$$
\end{proof}

\begin{lemma}
$c_{vir}=-2kc_1(R\pi_*\cL_2)$.
\end{lemma}
\begin{proof}
  The same as that of Lemma \ref{c_vir}. Notice that $A_2-B_2=R\pi_*\cL_2$ and $c^{\C^*}_{top}(B_2)/c^{\C^*}_{top}(A_2)=-2qc_1(R\pi_*\cL_2)$. Furthermore, $c_1(R\pi_*\cL_1)=0$ by Lemma \ref{Z-e}.
\end{proof}
  \begin{lemma}
$\frac{1}{\deg st}\int_{\S^{rig}}c_1(R\pi_*(\cL_2))=-1/4$.
\end{lemma}
\begin{proof}
Similar as that of Lemma \ref{int}.
\end{proof}
Combining the above two lemmas, we obtain the following.
\begin{proposition}\label{A 4 pt-exceptional}
Suppose $W=x^{2k}+y^4$, $G=\<J, (\e^{2\pi\sqrt{-1} \over k}, 1), (1, \e^{\pi\sqrt{-1}})\>$, $h=(\e^{\pi\sqrt{-1} \over k}, \e^{3\pi\sqrt{-1} \over 2})\in G$, we have
  $$\<\Ch(E_0), \Ch(E_1), 1_h, 1_h\>^A=k/2.$$
\end{proposition}
\subsection{Proof of Theorem \ref{main thm}}
\begin{lemma}
	Set $x^ky^ldxdxy:=x^ky^ldxdxy|(0,0\>)$, for $1\leq a,b,c\leq m-1$, we have
	  \begin{align}\label{8.31}
&\<1_{J^2}, x^{ak-1}y^{(m-a)l-1}dxdy, x^{bk-1}y^{(m-b)l-1}dxdy, x^{ck-1}y^{(m-c)l-1}dxdy\>^{A}\nonumber\\
=&\left\{                                                                                                         \begin{array}{ll}                                                                                                              \frac{1}{m^4w_1^2w_2^2}, & \hbox{$a+b+c=2m$;} \\                                                                                                              -\frac{1}{m^4w_1^2w_2^2}, & \hbox{$a+b+c=m$;}\\                                                                                                             0, & \hbox{otherwise;}                                                                                                            \end{array}                                                                                                          \right.
   \end{align}
\end{lemma}
\begin{proof}
	By Lemma  $\{x^{ak-1}y^{(m-a)l-1}dxdy\}_{a=1}^{m-1}$ and $\{\Ch(E_a)\}_{a=1}^{m-1}$ are both basis of $\mathscr{H}_{\e}$. To prove \eqref{8.31}, it suffices to derive Proposition \ref{specific invariant-A} from  \eqref{8.31}. In fact, by \eqref{ch} and \eqref{8.31}, we have,
\begin{align}\label{8.32}
  &\<1_{J^2}, \Ch(E_i), \Ch(E_j), \Ch(E_k)\>^A
\nonumber\\=&(\sum_{ a+b+c=m}-\zeta_i^a\cdot\zeta_j^b\cdot\zeta_k^c+\sum_{ a+b+c=2m}\zeta_i^a\cdot\zeta_j^b\cdot\zeta_k^c)\cdot(mw_1w_2)^3\cdot\frac{1}{m^4w_1^2w_2^2}\nonumber\\
=&\sum_{ a+b+c=m}(-\zeta_i^a\cdot\zeta_j^b\cdot\zeta_k^c+\zeta_i^{m-a}\cdot\zeta_j^{m-b}\cdot\zeta_k^{m-c})\cdot\frac{w_1w_2}{m}\\
=-&\sum_{ a+b+c=m}(\zeta_i^a\cdot\zeta_j^b\cdot\zeta_k^c+\zeta_i^{-a}\cdot\zeta_j^{-b}\cdot\zeta_k^{-c})\cdot\frac{w_1w_2}{m}.\nonumber
\end{align}
Notice that $\xi^{j-i}=\zeta_j/\zeta_i$, $\xi^{k-i}=\zeta_k/\zeta_i$. We have 
\begin{align}\label{8.36}
  &\sum_{ a+b+c=m}\zeta_i^a\cdot\zeta_j^b\cdot\zeta_k^c=-\sum_{1\leq a\leq m-2}\sum_{b+c=m-a}\xi^{b(j-i)}\cdot\xi^{c(k-i)}=-\xi^{j+k-2i}\cdot\sum_{1\leq a\leq m-2}\frac{\xi^{a(j-i)}-\xi^{a(k-i)}}{\xi^{j-i}-\xi^{k-i}}\\
=& \left\{
     \begin{array}{ll}
       -\frac{(m-1)(m-2)}{2}, & \hbox{$i=j=k$;} \nonumber\\
       \frac{(m-1)\xi^{k-i}+1}{\xi^{k-i}-1}, & \hbox{$i=j\neq k$;} \\
       -1, & \hbox{$i\neq j\neq k$.}
     \end{array}
   \right.
\end{align}
Substituting \eqref{8.36} into \eqref{8.32}, we obtain Proposition \ref{specific invariant-A}.
\end{proof}
\begin{proposition}\label{invariant match}
\begin{enumerate}
	\item We have \begin{equation*}
        \<xydxdy, 1_{\sigma^a}, 1_{\sigma^b}, 1_{\sigma^c}\>^B=-\<\Phi^{-1}(xydxdy), \Phi^{-1}(1_{\sigma^a}), \Phi^{-1}(1_{\sigma^b}), \Phi^{-1}(1_{\sigma^c})\>^A.
    \end{equation*}
    \item For $W=x^{2k}+y^4$, $m=2$ ,we have
    \begin{equation*}
       \<y^2, y^2, 1_\sigma, 1_\sigma\>^B=-\<\Phi^{-1}(y^2), \Phi^{-1}(y^2), \Phi^{-1}(1_\sigma), \Phi^{-1}(1_\sigma)\>^A.
    \end{equation*}
\end{enumerate}   
\end{proposition}
\begin{proof}\begin{enumerate}
	\item 
  The definition of the mirror map $\Phi$ in Lemma \ref{mirror map} tells that
\begin{align*}
  \Phi^{-1}(xydxdy)&= 1_{J^2},\\
\Phi^{-1}(1_{\sigma^a})&=\frac{m^2w_1w_2}{(e^{\frac{a\pi\sqrt{-1}}{m}}+1)(e^{\frac{(m-a)\pi\sqrt{-1}}{m}}+1)}\cdot x^{aw_1-1}y^{(m-a)w_2-1}dxdy\\
&= \frac{m^2w_1w_2e^{\frac{a\pi\sqrt{-1}}{m}}}{\xi^a-1}\cdot x^{aw_1-1}y^{(m-a)w_2-1}dxdy.
\end{align*}
Then, by \eqref{8.31} and Corollary \ref{B 4 pt}, for $m|a+b+c$, we have
\begin{align*}
&\<\Phi^{-1}(xydxdy), \Phi^{-1}(1_{\sigma^a}), \Phi^{-1}(1_{\sigma^b}), \Phi^{-1}(1_{\sigma^c})\>^A\\
=&\frac{(m^2w_1w_2)^3e^{\frac{(a+b+c)\pi\sqrt{-1}}{m}}}{(\xi^a-1)(\xi^b-1)(\xi^c-1)}\<1_{J^2}, x^{ak-1}y^{(m-a)l-1}dxdy, x^{bk-1}y^{(m-b)l-1}dxdy, x^{ck-1}y^{(m-c)l-1}dxdy\>^A\\
=&\frac{m^2w_1w_2}{(\xi^a-1)(\xi^b-1)(\xi^c-1)}\\
=&-\<xydxdy, 1_{\sigma^a}, 1_{\sigma^b}, 1_{\sigma^c}\>^B
\end{align*}
\item Suppose $W=x^{2k}+y^4$, $m=2$. The definition of $\Phi$ tells that
\begin{align*}
  \Phi^{-1}(xydxdy)&= 1|(\frac{1}{2k}, \frac{3}{4})\>=1_h,\\
\Phi^{-1}(1_{\sigma})&=\frac{8k}{(\sqrt{-1} +1)(\sqrt{-1}+1)}\cdot x^{k-1}ydxdy
=-4\sqrt{-1} \cdot x^{k-1}ydxdy.
\end{align*}
By \eqref{ch}, 
\begin{align*}
\Ch(E_0)=-\Ch(E_1)=-4\sqrt{-1}\cdot x^{k-1}ydxdy.
\end{align*}
Then by Proposition \ref{A 4 pt-exceptional}, we have
\begin{align*}
	&\<\Phi^{-1}(y^2), \Phi^{-1}(y^2), \Phi^{-1}(1_\sigma), \Phi^{-1}(1_\sigma)\>^A\\
	=&-\< 1_h, 1_h, \Ch(E_0), \Ch(E_1)\>^A=-\frac{k}{2}.
\end{align*}
Comparing the above equation with Corollary \ref{B 4 pt-exceptional}, we complete the proof.
\end{enumerate}
\end{proof}
\textit{Proof of Theorem \ref{main thm}:} If all $\alpha_i\in (\mathscr{H}_{W,G})^{G_W}$. By embedding lemma, \begin{align*}
	\<\alpha_1, \alpha_2, \ldots, \alpha_n\>^A_{W, G}&=\<\alpha_1, \alpha_2, \ldots, \alpha_n\>^A_{W,G_W}\\
	\<\Phi(\alpha_1), \Phi(\alpha_2), \ldots, \Phi(\alpha_n)\>^B_{W,G}&=\<\Phi(\alpha_1), \Phi(\alpha_2), \ldots, \Phi(\alpha_n)\>^B_{W^T, \<1\>}.
\end{align*} We only need to compare invariants between LG pair $(W, G_W)$ and $(W^T, \<1\>)$. This is finished in \cite{HPVS}. In \cite{HPVS}, the B model side is the Saito theory.  And by \cite{Shk}, if $G=\<1\>$,our B-model is equivalent to Saito's B model. For other invariants, by Theorem \ref{recon}, it suffices to compare the two type of specific invariants list in it. And the comparison is finished in Proposition \ref{invariant match}. \qed

\begin{appendices}
\section{Embedding lemma of Polishchuk-Vaintrob invariants}\label{proof of embedding lemma}
This section is devoted to the proof of Lemma \ref{emb} for general $(W, G)$\footnote{We think this lemma is folklore (see \cite[Remark 0.1]{Gue1}), but we have not found a mathematical proof anywhere.}. 

Notice that the line bundle $\cL_i$ in $\W_{0, n, G}$ satisfies more constraints than that in $\W_{0, n, G_W}$, since $\widetilde{W}$ corresponding to $G$ has more monomials than $W$. For any $\gamma_1, \gamma_2\ldots, \gamma_n\in G$, there is a natural morphism between moduli space of W-spin spaces of $(W, G)$ and $(W, G_W)$,
\begin{equation}
	adm_{G}: \W_{g, n, G}(\overline{\gamma})\rightarrow \W_{g, n, G_W}(\overline{\gamma}).
\end{equation}

\begin{lemma}\label{genus zero surjection}
	For $g=0$, $adm_{G}$ is a finite morphism with degree equals to $|G_W/G|$.
\end{lemma}
\begin{proof}
	We follow the argument in \cite[Proposition 2.3.1]{FJR}. WLOG, suppose $\widetilde{W}=W+M$, where $M=\prod_{i=1}^N x_i^{\beta_i}$ Given a $W$-spin structure $(\cL_1, \ldots, \cL_N; \phi_1, \ldots, \phi_r),$ on an orbicurve $\cC$, we can produce $N$
choices of a $d$-th root of $\mathcal{O}$ for a large enough integer $d$ for each monomial of the original polynomial $W$ as
follows. For each $j=1,2,\ldots, N$, let
\begin{equation}\label{N-bundle}
  \mathcal{N}_j:=\bigotimes_{i=1}^N \cL_i^{\otimes (b_{i,j}-\beta_i)}.
\end{equation}
 There exists an integer $d>0$(depending on $W$) such that $\mathcal{N}_j^{\otimes d}\simeq \mathcal{O}$. This gives morphisms 
 \[\Phi_j: \W_{g, n, G_W}(\overline{\gamma})\rightarrow \mathcal{P}_{g,n,d}.\]
 where $\mathcal{P}_{g,n,d}:= \{(\cC; p_1, \ldots, p_n; L; \psi:L^{\otimes d}\simeq \mathcal{O})\}$ denotes the stack of n-pointed, genus-$g$ orbicurves with a $d$-th root $\mathcal{N}$ of the trivial bundle. It is easy to see that the stack $\mathcal{P}_{g,n,d}$ has a connected component $\mathcal{P}^0_{g,n,d}$
corresponding to the trivial $d$-th root of $\mathcal{O}$. The inverse image $\W_{g, n, G_W}^0(\overline{\gamma}):=\Phi^{-1}_j(\mathcal{P}^0_{g,n,d})$ of the trivial component for each $j\in \{1, . . . , N\}$ is
independent of $j$,  open and closed, and  the image of the forgetful morphism $adm$:
\[adm: \W_{g, n, G}(\overline{\gamma})\twoheadrightarrow \W_{g, n, G_W}^0(\overline{\gamma})\subseteq  \W_{g, n, G_W}(\overline{\gamma}).\]

Now suppose $g=0$. For arbitrary $W$-spin curve $(\cC, \cL_1, \ldots, \cL_N; \phi_1, \ldots, \phi_N)$, by $\deg M=\deg W=1$, we know $\deg\mathcal{N}_j=0$. Since each $\gamma_i\in G$ and $G=Aut(\widetilde{W})$,   it is easy to see that the monodromy of $\mathcal{N}_j$ on every marked and nodal points is trivial . So $\mathcal{N}_j\simeq \mathcal{O}$ on each component of $C$. We have $\W_{g, n, G_W}^0(\overline{\gamma})=\W_{g, n, G_W}(\overline{\gamma})$. Then $adm$ is a finite morphism. The degree of $adm$ can be calculated by the fact that the order of automorphism group of generic point on $\W_{g, n, G}(\overline{\gamma})$ is $|G|$.
\end{proof}

There is also a morphism between moduli spaces of rigidified W-spin curves
\begin{equation}
	adm^{rig}: \W_{0, n, G}^{rig}(\overline{\gamma})\rightarrow \W_{0, n, G_W}^{rig}(\overline{\gamma}).
\end{equation}
We denote the image of $adm_G^{rig}$ by $\W_{g, n, G_W}^{rig, 0}(\overline{\gamma})$. We have  the following commuting diagram 
 \begin{equation*}
   \CD
    \W_{0, n, G}^{rig}(\overline{\gamma}) @>adm^{rig} >> \W_{0, n, G_W}^{rig, 0}(\overline{\gamma}) @>\iota >>\W_{0, n, G_W}^{rig}(\overline{\gamma}) \\
     @V  VV @V VV  @V VV \\
    \W_{0, n, G}(\overline{\gamma}) @>adm>>   \W_{0, n, G_W}(\overline{\gamma})@ = \W_{0, n, G_W}(\overline{\gamma})
   \endCD
 \end{equation*}
  By \cite{PV2}, $ \W_{0, n, G}^{rig}(\overline{\gamma})$ is  $\prod_{i=1}G/\<\gamma_i\>$-torsor over $ \W_{0, n, G}(\overline{\gamma}) $, which induced by the transitive $G/\<\gamma_i\>$-action on the rigidifications on each marked point $p_i$. The same happens for $G_W$. So every other component of $\W_{g, n, G_W}^{rig}(\overline{\gamma})$ can be transformed from $\W_{g, n, G_W}^{rig, 0}(\overline{\gamma})$ through some $\prod_{i=1}^n (G_W/G)$-action.  Furthermore, notice that the diagonal subgroup $\Delta(G_W)$ of  $\prod_{i=1}^n G_W$  lies in the automorphism group of the rigidified $W$-spin curve, and $ \W_{0, n, G}^{rig}(\overline{\gamma})$ is  $\prod_{i=1}G/\<\gamma_i\>$-torsor over $ \W_{0, n, G}(\overline{\gamma}) $, the subgroup in $\prod_{i=1}^n (G_W/G)$ keeping $\W_{g, n, G_W}^{rig, 0}(\overline{\gamma})$ invariant is isomorphic to the diagonal  $\Delta(G_W/G)\hookrightarrow\prod_{i=1}^n (G_W/G)$.

\begin{equation}\label{h-decom}
	\W_{0, n, G_W}^{rig}(\overline{\gamma})=\coprod_{h\in \prod_{i=1}^n(G_W/G)/\Delta(G_W/G)}h(\W_{0, n, G_W}^{rig, 0}(\overline{\gamma})).
\end{equation}

Recall the construction in Section \ref{Pre:fmf}. By \cite[Page 62-63]{PV2}, the morphism 
\[Z: \W_{0, n, G_W}^{rig}(\overline{\gamma})\rightarrow \mathbb{A}^{\overline{\gamma}}=\prod_{i=1}^n\mathrm{Fix}(\gamma_i)\] is $\prod_{i=1}G_W/\<\gamma_i\>$-invariant with respect to the natural $\prod_{i=1}G_W/\<\gamma_i\>$-action on $\mathbb{A}^{\overline{\gamma}}$. Furthermore, the fundamental matrix factorization $\mathbf{P}^{rig}_{0, G_W}$ is $\prod_{i=1}G_W/\<\gamma_i\>$-equivariant. So the map $c_{vir}^{PV, G_W}$ is $\prod_{i=1}^n G_W$-invariant. 

Now consider two forgetful map $st: \W_{0, n, G_W}^{rig}(\overline{\gamma})\rightarrow \overline{\mathcal{M}}_{0,n}$ and $st^0: \W_{0, n, G_W}^{rig, 0}(\overline{\gamma})\rightarrow \overline{\mathcal{M}}_{0,n}$. For $\alpha_i\in \mathscr{H}_{W, G_W}$, by \eqref{h-decom}, we have
\begin{align}
	\frac{1}{\deg st}st_* c_{vir}^{PV, G_W}(\alpha_1, \ldots, \alpha_n)=&\frac{1}{\deg st} st^0_*\sum_{h\in \prod_{i=1}^n(G_W/G)/\Delta(G_W/G)}h^*\iota^*c_{vir}^{PV, G_W}(\alpha_1, \ldots, \alpha_n)\nonumber\\
	=&\frac{(|G_W|/|G|)^{n-1}}{\deg st}st^0_*\iota^*c_{vir}^{PV, G_W}(\alpha_1, \ldots, \alpha_n)\\
	=&\frac{1}{\deg st^0}st^0_*\iota^*c_{vir}^{PV, G_W}(\alpha_1, \ldots, \alpha_n)\nonumber
\end{align}
Suppose $\mathscr{C}^\prime$ and $\mathscr{C}$ are universal curve over $\W_{g, n, G}^{rig}(\overline{\gamma})$ and $\W_{g, n, G_W}^{rig, 0}(\overline{\gamma})$ respectively. $\mathscr{L}_i^\prime$ and $\mathscr{L}_i$ are universal lin bundles on $\mathscr{C}^\prime$ and $\mathscr{C}$. Consider the following Cartesian diagram
 \begin{equation*}
   \CD
   \mathscr{C}^\prime @>>> \mathscr{C} \\
     @V\pi^{\prime} VV @V\pi VV  \\
    \W_{g, n, G}^{rig}(\overline{\gamma}) @>adm^{rig}>>   \W_{g, n, G_W}^{rig,0}(\overline{\gamma})
   \endCD
 \end{equation*} 
with $adm^{rig}$ is finite. By base change, we have 
\begin{equation}
	R^\bullet\pi^{\prime}_{\star}\mathscr{L}_i^\prime\simeq (adm_G)^\star R^\bullet\pi_{\star}\mathscr{L}_i
\end{equation}
Suppose $[A_i\rightarrow B_i]$ is a locally free resolution of $R^\bullet\pi_{\star}\mathscr{L}_i$. By $adm^{rig}$ is finite, $[(adm^{rig})^\star(A_i)\rightarrow (adm^{rig})^\star(B_i)]$ is  also a locally free resolution of $R^\bullet\pi^{\prime}_{\star}\mathscr{L}_i^\prime$. We set $X^{\prime}=\mathrm{tot}(\oplus_{i=1}^N(adm^{rig})^\star(A_i))$, and $Z^{\prime}: X^{\prime}\rightarrow \mathbb{A}^{\overline{\gamma}}$ is the pull-back of the morphism $Z: X\rightarrow \mathbb{A}^{\overline{\gamma}}$ via $adm^{rig}$.

Suppose the fundamental matrix factorization $\iota^*\mathbf{P}^{rig}_{0,  G_W}$ on $\W_{g, n, G_W}^{rig,0}(\overline{\gamma})$ is $\{\alpha, \beta\}$, which is restricted from that on $\W_{g, n, G_W}^{rig}(\overline{\gamma})$. We set $\alpha^\prime=(adm^{rig})^\star(\alpha)$, $\beta^{\prime}=(adm^{rig})^\star(\beta)$. Since $adm^{rig}$ is finite, it is easy to see that $X^\prime$, $Z^{\prime}$, and the Koszul matrix factorization $\{\alpha^\prime, \beta^{\prime}\}$ is an algebraic geometric realization of the morphism $\tau_M: E_M\rightarrow \mathcal{O}_{\mathcal{S}}[-1]$ in \cite[Section 4.2 Step 1]{PV2}
. By \cite[Section 4.3]{PV2},  $(adm^{rig})^\star(\iota^*\mathbf{P}^{rig}_{0, n, G_W})$ is equivariant to the fundamental matrix factorization $\mathbf{P}^{rig}_{0,  G}$ over $\W_{g, n, G}^{rig}(\overline{\gamma})$.

Consider two forgetful map $st^G: \W_{0, n, G}^{rig}(\overline{\gamma})\rightarrow \overline{\mathcal{M}}_{0,n}$ and $st^0: \W_{0, n, G_W}^{rig, 0}(\overline{\gamma})\rightarrow \overline{\mathcal{M}}_{0,n}$.Then \begin{align}
	\frac{1}{\deg st^G}st^G_* c_{vir}^{PV, G}(\alpha_1, \ldots, \alpha_n)=&\frac{1}{\deg st^G}st^G_* ( adm^{rig})^*(\iota^*c_{vir}^{PV, G_W}(\alpha_1, \ldots, \alpha_n))\nonumber\\
	=&\frac{1}{\deg st^0}st^0_*\iota^*c_{vir}^{PV, G_W}(\alpha_1, \ldots, \alpha_n)\nonumber
\end{align}

After integrating on $\overline{\mathcal{M}}_{0,n}$, we complete the poof of Lemma \ref{emb}.

\begin{remark}
	This argument also holds for FJRW theory, since the virtual fundamental cycle  $[{\W_{0, n, G}^{rig}(\overline{\gamma})}]^{vir}$ and  $[{\W_{0, n, G_W}^{rig}(\overline{\gamma})}]^{vir}$ equals (see \cite[Proposition 4.1.7]{FJR}).
\end{remark}

\section{Constructions of the Homotopies}\label{appendix: A}
Since we are working on the $G$-twisted chains, a direct calculation on the '$G$-twisted version' of periodic homology of those deformed algebras is needed. This can be done by constructing an explicit special homotopy retraction. 

\begin{definition}\label{shr}
A \textit{special homotopy retraction} is two complex $(M. b)$ and $(L, d)$ together with morphism $i$, $p$, $H$ satisfying
    \[\begin{tikzpicture}
\matrix (a) [matrix of math nodes, row sep=3.5em, column sep=4em, text height=2ex, text depth=0.9ex]
{\big( M, b \big) & \big( L, d \big),\quad\\};
\path[-latex,semithick]
(a-1-1) edge node[above,font=\scriptsize] {$\mathbf{p}$} (a-1-2);
\path[latex-,semithick]
(a-1-1.-3) edge node[below,font=\scriptsize] {$\mathbf{i}$}(a-1-2.-177);
\draw[-latex,semithick]
(a-1-1.-172) ++ (-1pt,0) arc (-40:-320:11pt) --  ++ (.8pt,-.8pt);
\node[left,outer sep=20pt,font=\scriptsize] at (a-1-1.-180) {$H$};
\end{tikzpicture}\]
\begin{enumerate}
    \item $pi=\id$, $\id-ip=bH+Hb$,
    \item $hi=0, ph=0, h^2=0$.
\end{enumerate}
\end{definition}

The main tool of our construction is the following homological perturbation lemma (see \cite{cra} for detail).
\begin{lemma}
    Given a special homotopy retraction as in Definition \ref{shr}, and a small map $\delta$ on $M$ such that $(b+\delta)^2=0$ ( we call $\delta$ small if $(1+\delta H)$ is invertible). Set $A=(1+\delta H)^{-1}\delta$, then we have the following special homotopy retraction
        \[\begin{tikzpicture}
\matrix (a) [matrix of math nodes, row sep=3.5em, column sep=4em, text height=2ex, text depth=0.9ex]
{\big( M, b+\delta \big) & \big( L, \widehat{d} \big),\quad\\};
\path[-latex,semithick]
(a-1-1) edge node[above,font=\scriptsize] {$\widehat{\mathbf{p}}$} (a-1-2);
\path[latex-,semithick]
(a-1-1.-3) edge node[below,font=\scriptsize] {$\widehat{\mathbf{i}}$}(a-1-2.-177);
\draw[-latex,semithick]
(a-1-1.-172) ++ (-1pt,0) arc (-40:-320:11pt) --  ++ (.8pt,-.8pt);
\node[left,outer sep=20pt,font=\scriptsize] at (a-1-1.-180) {$\widehat{H}$};
\end{tikzpicture}\]
where $\widehat{i}=i-hAi, \widehat{p}=p-pAh, h=h-hAh, \widehat{d}=d+pAi.$
\end{lemma}

Firstly, consider the Koszul chains,
\[K_\bullet(A,A[G]) \coloneqq \bigoplus_{p\geq 0}A[G]\otimes \mathds{C}[e_1,e_2],\]
with $G$-action given by
\begin{equation}
g.\big(ahe_{i_1} \cdots e_{i_p}\big) = {}^gaghg^{-1}{}^{g}e_{i_1}\cdots{}^ge_{i_p}.
\end{equation}
Here $e_i$ are the odd parameters with respect to $x_i$. On Koszul chains, we can define a differential call a Koszul differential as
\begin{equation}
\p_K(age_{\bm{I}}) \coloneqq \sum_{k=1}^p(-1)^{k-1} ({}^gx_{i_k}-x_{i_k})age_{\bm{I}\setminus\{i_k\}},
\end{equation}
where $\bm{I} = \{i_1 < \cdots < i_p\}\subseteq \{1,2\}$. In \cite{SW11}, Shepler and Witherspoon introduced two chain maps $\Phi$ and $\Upsilon$ and in \cite[Definition 3.4]{HLL}, we construct a homotopy $\ho_C$ such that $\Phi,\Upsilon $ are both $G$-equivariant and we have a special homotopy retraction

\[\begin{tikzpicture}
\matrix (a) [matrix of math nodes, row sep=3.5em, column sep=4em, text height=2ex, text depth=0.9ex]
{\big(C_{\bullet}(\bar{A},A[G])_G,\tilde{\p}_{b_2}\big) & \big( K_{\bullet}(A,A[G])_G,\p_K\big).\\};
\path[-latex,semithick]
(a-1-1) edge node[above,font=\scriptsize] {$\Upsilon$} (a-1-2);
\path[latex-,semithick]
(a-1-1.-3) edge node[below,font=\scriptsize] {$\Phi$} (a-1-2.-177);
\draw[-latex,semithick]
(a-1-1.-170)  arc (-40:-320:11pt) -- ++ (.8pt,-.8pt);
\node[left,outer sep=20pt,font=\scriptsize] at (a-1-1.-180) {$\ho_C$};
\end{tikzpicture}\]

Equivalently, $(\Phi,\Upsilon,\ho_C)$ satisfies that
\[
\begin{dcases}
\Upsilon \circ \Phi = \id, \id-\Phi\circ \Upsilon = [\tilde{\p}_{b_2},\ho_C];\\
\ho_C\circ \ho_C = 0, \ho_C \circ \Phi =0, \Upsilon\circ \ho_C=0.
\end{dcases}
\]
\begin{example}
 For $A=\C[x, y]$, $\ho_C$ acts on $C_{p}(\bar{A},A[G])_G$, $p=0, 1, 2, 3$, as
 \begin{align*}
  \ho_C(x^{a_0}y^{b_0}g)=&0,\\
   \ho_C(x^{a_0}y^{b_0}g[x^{a_1}y^{b_1}])=&-\sum_{s=0}^{a_1-1}x^{a_0+s}y^{b_0}g[x^{a_1-s-1}y^{b_1}|x]-\sum_{t=0}^{b_1-1}x^{a_0+a_1}y^{b_0+t}g[y^{b_1-t-1}|y],\\
    \ho_C(x^{a_0}y^{b_0}g[x^{a_1}y^{b_1}|x^{a_2}y^{b_2}])=&-\sum_{s=0}^{a_1-1}\sum_{t=0}^{b_2-1}x^{a_0+a_2+s}y^{b_0+t}g[x^{a_1-s-1}y^{b_1+b_2-t-1}|x\wedge y]\\
    &+\sum_{s=0}^{a_2-1}x^{a_0+s}y^{b_0}g[x^{a_1}y^{b_1}|x^{a_2-s-1}y^{b_2}|x]\\
&+\sum_{t=0}^{b_2-1}x^{a_0+a_2}y^{b_0+t}g[x^{a_1}y^{b_1}|y^{b_2-t-1}|y]\\
 \ho_C(x^{a_0}y^{b_0}g[x^{a_1}y^{b_1}|x^{a_2}y^{b_2}|x^{a_3}y^{b_3}])=&\sum_{s=0}^{a_2-1}\sum_{t=0}^{b_3-1}x^{a_0+a_3+s}y^{b_0+t}g[x^{a_1}y^{b_1}|x^{a_2-s-1}y^{b_2+b_3-t-1}|x\wedge y]\\
    &-\sum_{s=0}^{a_3-1}x^{a_0+s}y^{b_0}g[x^{a_1}y^{b_1}|x^{a_2}y^{b_2}|x^{a_3-s-1}y^{b_3}|x]\\
&-\sum_{t=0}^{b_3-1}x^{a_0+a_3}y^{b_0+t}g[x^{a_1}y^{b_1}|x^{a_2}y^{b_2}|y^{b_3-t-1}|y].
 \end{align*}
\end{example}

Secondly, we can also construct a special homotopy retraction

\[\begin{tikzpicture}
\matrix (a) [matrix of math nodes, row sep=3.5em, column sep=4em, text height=2ex, text depth=0.9ex]
{\big( K_{\bullet}(A,A[G])_G,\p_K\big) & \big( \bigoplus\limits_{g\in G}\Omega^\bullet(\fix(g))_G,0\big).\\};
\path[-latex,semithick]
(a-1-1) edge node[above,font=\scriptsize] {$\Pi$} (a-1-2);
\path[latex-,semithick]
(a-1-1.-3) edge node[below,font=\scriptsize] {$\Theta$} (a-1-2.-177);
\draw[-latex,semithick]
(a-1-1.-170)  arc (-40:-320:11pt) -- ++ (.8pt,-.8pt);
\node[left,outer sep=20pt,font=\scriptsize] at (a-1-1.-180) {$\ho_K$};
\end{tikzpicture}\]
Here, chain maps $\Pi$ and $\Theta$ between
$\big( K_{\bullet}(A,A[G]),\p_K\big)$ and  $\big( \bigoplus\limits_{g\in G}\Omega^\bullet(\fix(g)),0\big)$
are defined as
\[
\Pi (x_1^{\gamma_1}x_2^{\gamma_2}g e_{\bm{I}}) \coloneqq
\begin{dcases} \lr{x_1^{\gamma_1}x_2^{\gamma_2}}|_{\fix(g)}\df x_{\bm{I}},&\text{if }\bm{I}_g \cap\bm{I}=\emptyset,\\
 0,\quad&\text{else,}
\end{dcases}
\]
where $\bm{I}_g = \{i =1,2 \mid \lambda_i\neq 1\}$, and for a differential form $x_1^{\gamma_1}x_2^{\gamma_2}\df x_{\bm{I}}\in \Omega^{\bullet}(\fix(g))$,
\[
\Theta(x_1^{\gamma_1}x_2^{\gamma_2}\df x_{\bm{I}}) \coloneqq x_1^{\gamma_1}x_2^{\gamma_2}ge_{\bm{I}}.
\]
We can define the weight of a Koszul chain as
\begin{align}
\mathsf{wt}(x_1^{\gamma_1}x_2^{\gamma_2} g e_{\bm{I}}) = \sum_{k,\lambda_k\neq 1} \gamma_k+\sum_{i\in \bm{I},\lambda_i\neq 1} 1.
\end{align}
Then for a chain $\kappa$ with $\mathsf{wt}(\kappa) \neq 0$, we can define the homotopy $\ho_K$ as
\begin{equation}
\ho_K \colon \kappa = x_1^{\gamma_1}x_2^{\gamma_2} g e_{\bm{I}} \mapsto \sum_{i\notin \bm{I},\lambda_{i}\neq 1} \f{1}{\mathsf{wt}(\kappa)} \f{1}{\lambda_i-1}\f{\p }{\p x_i}\lr{x_1^{\gamma_1}x_2^{\gamma_2}} g e_i\wedge e_{\bm{I}},
\end{equation}
where ${}^g x_i = \lambda_i x_i$. If $\mathsf{wt}(\kappa) = 0$, we will ask $\ho_K(\kappa) = 0$.
Notice that we also have $\Pi,\Theta $ and $\ho_K$ are all $G$-equivariant and they give a special homotopy retraction. The former is obvious and the later is by
\begin{enumerate}
  \item $\Pi \circ \Theta = \id$,
  \item $\id - \Theta \circ \Pi = [\ho_K, \p_K]$, because for $\kappa = age_{\bm{I}}$ with $\mathrm{wt}(\kappa) \neq 0$, we have
  \begin{align*}
  [\ho_K,\p_K](\kappa) = & \sum_{i\in\bm{I}\bigcap \bm{I}_g} \f{1}{\wt (\kappa)} \f{\p }{\p x_i}\lr{x_ia} ge_{\bm{I}}+ \sum_{i\in \bm{I}_g\setminus \bm{I}} \f{1}{\wt(\kappa)} x_i\f{\p }{\p x_i}\lr{a}ge_{\bm{I}}\\
   = & \kappa.
  \end{align*}
  and for $\kappa$ with $\wt(\kappa) =0 \iff \kappa = \Theta \circ \Pi(\kappa)$, we have  $[\ho_K,\p_K](\kappa)=0$.
  \item $\ho_K \circ \ho_K = 0$, $\ho_K \circ \Theta = 0$ and $\Pi \circ \ho_K = 0$ for obvious reasons.
\end{enumerate}

As a direct corollary, we have the following homotopy retraction,
\[\begin{tikzpicture}
\matrix (a) [matrix of math nodes, row sep=3.5em, column sep=4em, text height=2ex, text depth=0.9ex]
{\big( C_{\bullet}(\bar{A},A[G])_G,\tilde{\p}_{b_2}\big) & \big( \bigoplus\limits_{g\in G}\Omega^\bullet(\fix(g))_G,0\big).\\};
\path[-latex,semithick]
(a-1-1) edge node[above,font=\scriptsize] {$\Pi\circ\Upsilon$} (a-1-2);
\path[latex-,semithick]
(a-1-1.-3) edge node[below,font=\scriptsize] {$\Phi \circ \Theta$} (a-1-2.-177);
\draw[-latex,semithick]
(a-1-1.-170)  arc (-40:-320:11pt) -- ++ (.8pt,-.8pt);
\node[left,outer sep=20pt,font=\scriptsize] at (a-1-1.-180) {$\ho_C + \Phi \circ \ho_K \circ \Upsilon$};
\end{tikzpicture}\]
By taking the compact type, we can regard $\tilde{\p}_{b_0}$ as a small perturbation of $\tilde{\p}_{b_2}$ to get a perturbed special homotopy retraction. (See for example \cite{C04}.)

\begin{lemma}\cite[Lemma A.1]{HLL2} The induced differential on $\Omega^\bullet(\fix(g))_G$ by the perturbation with respect to $\tilde{\p}_{b_0}$ is given by $\df W_g \wedge$.
\end{lemma}

\begin{proof}By definition, the induced differential is given by
\[\Pi\Upsilon \circ\tilde{\p}_{b_0}\circ\Phi\Theta+ \sum_{i\geqslant 1}(-1)^i\Pi\Upsilon \circ \tilde{\p}_{b_0}\big((\ho_C+ \Phi\ho_K\Upsilon)\tilde{\p}_{b_0}\big)^i\circ \Phi\Theta.\]
Notice that
\begin{equation}
\Pi\Upsilon \circ\tilde{\p}_{b_0}\circ\Phi\Theta|_{\Omega^\bullet(\fix(g))_G} = \df W_g\wedge, \text{ and }\Pi\Upsilon \circ\tilde{\p}_{b_0} = (\df W_g\wedge) \circ\Pi\Upsilon \text{ on }\Omega^\bullet(\fix(g))_G,
\end{equation}
so the higher order terms in the differential on the $g$-sector $\Omega^\bullet(\fix(g))_G$ can be written as
\begin{align*}
&\sum_{i\geqslant 1}(-1)^i\Pi\Upsilon \circ \tilde{\p}_{b_0}\big((\ho_C+ \Phi\ho_K\Upsilon)\tilde{\p}_{b_0}\big)^i\circ \Phi\Theta\\
=& \sum_{i\geqslant 1}(-1)^i (\df W_g \wedge) \circ \Pi\Upsilon \big((\ho_C+ \Phi\ho_K\Upsilon)\tilde{\p}_{b_0}\big)^i\circ \Phi\Theta\\
=& 0.
\end{align*}
The last equality is because $\Upsilon \ho_c = 0$ and $\Pi \Upsilon\Phi \ho_K = \Pi \ho_K=0$.
\end{proof}

In summary, we have the following homotopy retraction,
\begin{equation}\label{eq: undeformed homotopy}\begin{tikzpicture}
\matrix (a) [matrix of math nodes, row sep=3.5em, column sep=4em, text height=2ex, text depth=0.9ex]
{\big( C_{\bullet}^c(\bar{A},A[G])_G,\tilde{\p}_{b}\big) & \big( \bigoplus\limits_{g\in G}\jac(W_g)_G[\overline{2-\abs{\bm{I}_g}}],0\big).\\};
\path[-latex,semithick]
(a-1-1) edge (a-1-2);
\path[latex-,semithick]
(a-1-1.-4) edge (a-1-2.-177);
\draw[-latex,semithick]
(a-1-1.-170)  arc (-40:-320:11pt) -- ++ (.8pt,-.8pt);\node[left,outer sep=20pt,font=\scriptsize] at (a-1-1.-180){$\widehat{\ho}$};
\end{tikzpicture}\end{equation}
Set $p:\bigoplus\limits_{g\in G}\Omega^\bullet(\fix(g))_G\rightarrow\bigoplus\limits_{g\in G}\jac(W_g)_G[\overline{2-\abs{\bm{I}_g}}]$ be the natural projection, then the projection in the above homotopy retraction  is given by
\[p\circ\Pi\circ \Upsilon\circ [\id+\tilde{\p}_{b_0}\circ(\ho_C+\Phi\circ \ho_K\circ\Upsilon)]^{-1}=p\circ\Pi\circ \Upsilon.\]
And the homotopy is given by
\begin{align}\label{eq: curved homotopy}
&\widehat{\ho}=\sum_{n\geqslant 0}\big(-(\ho_C+\Phi\ho_K\Upsilon)\tilde{\p}_{b_0}\big)^n(\ho_C+ \Phi\ho_K\Upsilon) + \sum_{m\geqslant 0}\big(-(\ho_C+\Phi\ho_K\Upsilon)\tilde{\p}_{b_0}\big)^m\Phi\Theta\ho_\Omega\Pi\Upsilon\nonumber\\
=& \sum_{n\geqslant 0}\big(-(\ho_C+\Phi\ho_K\Upsilon)\tilde{\p}_{b_0}\big)^n(\ho_C+ \Phi\ho_K\Upsilon + \Phi\Theta\ho_\Omega\Pi\Upsilon).
\end{align}
where $\ho_\Omega$ is some appropriate homotopy on $\bigoplus\limits_{g\in G}\Omega^\bullet(\fix(g))_G$, such that
\[\begin{tikzpicture}
\matrix (a) [matrix of math nodes, row sep=3.5em, column sep=4em, text height=2ex, text depth=0.9ex]
{\big( \bigoplus\limits_{g\in G}\Omega^\bullet(\fix(g))_G,\bigoplus\limits_{g\in G}\df W_g\big) & \big( \bigoplus\limits_{g\in G}\jac(W_g)_G[\overline{2-\abs{\bm{I}_g}}],0\big),\quad\\};
\path[-latex,semithick]
(a-1-1) edge node[above,font=\scriptsize] {$p$} (a-1-2);
\path[latex-,semithick]
(a-1-1.-3) edge node[below,font=\scriptsize] {$i$}(a-1-2.-177);
\draw[-latex,semithick]
(a-1-1.-172) ++ (-1pt,0) arc (-40:-320:11pt) --  ++ (.8pt,-.8pt);
\node[left,outer sep=20pt,font=\scriptsize] at (a-1-1.-180) {$\ho_\Omega$};
\end{tikzpicture}\]
gives a special homotopy retraction. We can further require that $\ho_\Omega|_{\Omega^\bullet(\fix(g))_G} = 0$ for $g \neq e$ in $2$-dimensional Calabi-Yau cases. Then (\ref{eq: undeformed homotopy}) gives a special homotopy retraction.

There are many choices for $(i,p,\ho_\Omega)$ and none is canonical. One such choice is constructed in the Appendix in \cite{HLL2}. We do not need the  explicit form in our argument.

Finally, we can regard the deformed differential $\tilde{\p}_{b(\bm{\tau},\bm{s})}+u\tilde{B}$ as a perturbation of $\tilde{\p}_{b}$. Then if $G$ satisfies the Calabi-Yau condition that $G\subset SL(2,\mathds{C})$, we have a special homotopy retraction,
\begin{equation}\label{eq: deformed homotopy}
\begin{tikzpicture}
\matrix (a) [matrix of math nodes, row sep=3.5em, column sep=2em, text height=2ex, text depth=0.9ex]
{\big( C_{\bullet}^c(\bar{A},A[G])_G[[\bm{\tau},\bm{s}]]((u)),\tilde{\p}_{b(\bm{\tau},\bm{s})}+u\tilde{B}\big) & \big( \bigoplus\limits_{g\in G}\jac(W_g)_G[\overline{2-\abs{\bm{I}_g}}][[\bm{\tau},\bm{s}]]((u)),0\big).\\};
\path[-latex,semithick]
(a-1-1) edge (a-1-2);
\path[latex-,semithick]
(a-1-1.-2) edge (a-1-2.-178);
\draw[-latex,semithick]
(a-1-1.-176)  arc (-40:-320:11pt) -- ++ (.8pt,-.8pt);
\end{tikzpicture}
\end{equation}

The induced differential on the right complex is zero because it is concentrated in even degrees, and the induce projection is
\begin{equation}\label{proj}
 P_{cyclic}=p\circ \Pi\circ \Upsilon \circ [\id+(\tilde{\p}_{b(\bm{\tau},\bm{s})}+u\tilde{B}-\tilde{\p}_{b})\widehat{\ho}]^{-1}.
\end{equation}

\section{The higher residue pairing}\label{higher pairing}
In this section, we sketch the proof of Proposition \ref{hpairing}. The whole proof is a generalization of Shklyarov argument in \cite{Shk} to orbifold case. 

Denote $MF_G(W)$ as the dg category of $G$-equivariant matrix factorization on $\C^2$.  \cite{PV1} shows that the Koszul matrix factorization $\C^{st}\otimes \C[G]$ is the compact generator of $MF_G(W)$. Here $\C^{st}$ is given by the differential graded algebra (DGA) $A\<\theta_x, \theta_y\>$ with odd degree variable $\theta_x, \theta_y$ and an odd degree differential
$$D_W:=x{\partial\over\partial \theta_x}+x^{mw_1-1}\theta_x+y{\partial\over\partial \theta_y}+y^{mw_2-1}\theta_y.$$
Suppose $DR_{W, G}$ the endomorphism algebra of $\C^{st}\otimes \C[G]$. Then $DR_{W, G}$ is a DGA with a differential $[D_W, -]$. And we have
\begin{lemma}\label{properness}
	The cohomology of $(DR_{W, G}, [D_W, -])$ is finite dimensional.
\end{lemma}
\begin{proof} The argument is similar as \cite{Dyk}. Notice that $D_W$ is $G$-invariant.
	As a $\Z_2$-graded algebra,
	$$DR_{W, G}=A\<\theta_x, \theta_y, \partial_{\theta_x}, \partial_{\theta_y}\>\rtimes \C G,$$
with differential 
\begin{align*}
	d:\quad &x\mapsto 0,\quad y\mapsto 0\\
	&\theta_x\mapsto x,\quad \theta_y\mapsto y\\
	&\partial_{\theta_x}\mapsto x^{mw_1-1},\quad \partial_{\theta_y}\mapsto y^{mw_2-1}.
\end{align*}
Then 
\[H(DR_{W, G})=\C\<\partial_{\theta_x}, \partial_{\theta_y}\>\rtimes \C G\]
\end{proof}

By \cite{PV1}, $DR_{W, G}$ is dg Morita equivariant to the dg category $MF_G(W)$. After forgetting the differential in $DR_{W, G}$ and adding a curvature $W\id$, we obtain a graded curved algebra $(R_{G}, W\id)$.
\begin{lemma}\label{end to matrix}
	As a As a $\Z_2$-graded algebra, $R_{G}$ is isomorphic to the ring of super matrix algebra of type $(2|2)$ with exponents in $A[G]$. Via this isomorphism, the curvature $W\id = We\cdot Id$.
	\end{lemma}
\begin{proof}
	As an $A[G]$-module, $A\<\theta_x, \theta_y\>\otimes \C[G]\simeq A[G]^{\oplus 2}\oplus A[G][1]^{\oplus 2}$ with the canonical basis $1, \theta_x\theta_y, \theta_x, \theta_y$. $R_G$ is the endomorphism algebra  of $A\<\theta_x, \theta_y\>\otimes \C[G]$, so it is isomorphic to the super matrix algebra of type $(2|2)$.
	\end{proof}
By the fact that $A[G]$ concentrates in even degree, the even and odd matrix are of the form
$$\mathrm{even:}\left(
       \begin{array}{cc}
         A_{11} & 0 \\
        0 & A_{22} \\
       \end{array}
     \right),\quad \mathrm{odd:}\left(
       \begin{array}{cc}
         0 & A_{12} \\
        A_{21} & 0 \\
       \end{array}
     \right).
$$

  Following \cite{Seg} and \cite{Shk}, we can construct an isomorphism map between Hochschild (co)chain of $DR_{W, G}$ and the compact type Hochschild (co)chain of $(R_{G}, W\id)$.
\begin{eqnarray*}
	\exp(D_W): C_{\bullet}(DR_{W, G})\rightarrow C^c_\bullet(R_{W,G}, W\id)
\end{eqnarray*}
By \cite[Section 2.3.1]{Seg}, there is a quasi-isomorphism $Tr$ defined as follow
\begin{align*}
	Tr: \big(C^c_{\bullet}(R_G, R_G),\p_{b_2}+\p_{W\id}\big) &\rightarrow \big(C^c_{\bullet}(A[G],A[G]),\p_{b_2}+\p_W\big)\\
	\alpha^0[\alpha^1|\alpha^2|\cdots|\alpha^n]&\mapsto (-1)^\sigma\alpha^0_{i_0i_1}[\alpha^1_{i_1i_2}|\alpha^2_{i_2i_3}|\cdots|\alpha^n_{i_ni_0}].
\end{align*}

Now we consider the curved algebra $(R_{G}, W\id)$ and its deformation.
Recall that we obtain a deformation $\mathcal{A}(\bm{\tau}, \bm{s})$ of ring $A[G]$ in \eqref{formula for b}.
By Lemma \ref{end to matrix}, It is easy to see that the super-matrice algebra of type $(2|2)$  with exponents in $\mathcal{A}(\bm{\tau}, \bm{s})$ with the curvature $b_0(\bm{\tau}, \bm{s})\cdot \id$ is a deformation of $(R_G, W\id)$. Notice that the trace map $Tr$ is still a quasi-isomorphism after this small deformation
\[Tr: \big(C^c_{\bullet}(\mathcal{R}(\bm{\tau}, \bm{s})),\p_{b(\bm{\tau}, \bm{s}))}\big) \rightarrow \big(C^c_{\bullet}(\mathcal{A}(\bm{\tau}, \bm{s})),\p_{b(\bm{\tau}, \bm{s}))}\big)\]
It is easy to check $Tr$ commutes with the Geztler operator $\nabla$ in \eqref{GGM connection-chain} and the following Connes operator (be aware that $b_2[\alpha_1|\alpha_2]=(-1)^{|\alpha_1|}\alpha_1\cdot \alpha_2$, see\cite{G93}).
\begin{align*}
	B(\alpha^0[\alpha^1|\alpha^2|\cdots|\alpha^n])=\sum_{k=0}^n (-1)^{\sum_{i=0}^{k-1}\sum_{j=k+1}^n(|\alpha^i|+1)(|\alpha^j|+1)}1[\alpha^{k+1}|\cdots|\alpha^n|\alpha^0|\cdots|\alpha^k].
\end{align*}
So we have
\begin{lemma}
	$Tr$ induces an isomorphism between $\hp^c_\bullet(\mathcal{A}(\bm{\tau},\bm{s}))$ and $\hp^c_\bullet(\mathcal{R}(\bm{\tau},\bm{s}))$, and it is compatible with the Gauss-Manin-Getzler connection.
\end{lemma}

Now we come back to the DGA $DR_{W, G}$ and its deformation. Notice that the cochain isomorphism  
\[\exp(-D_W): C^\bullet_c(R_{W,G}, W\cdot\id)\rightarrow C^{\bullet}(DR_{W, G})\]
is also a morphism between DGLA. From the curved algebra $(\mathcal{R}(\bm{\tau},\bm{s}), W)$, we can obtain a deformation of $DR_{W, G}$, which is a curved DGA denoted by $D\mathcal{R}(\bm{\tau},\bm{s})$. Finally, it suffices to check the isomorphism on Hochschild chain
\[\exp(D_W): C^c_{\bullet}(D\mathcal{R}(\bm{\tau},\bm{s}))\rightarrow C_\bullet^c(\mathcal{R}(\bm{\tau},\bm{s}))\]
intertwine with the Connes operator $B$ and the Getzler operator $\nabla$. We have
\begin{lemma}
	$\exp(D_W)$ induces an isomorphism between $\hp^\bullet(D\mathcal{R}(\bm{\tau},\bm{s}))$ and $\hp^\bullet_c(\mathcal{R}(\bm{\tau},\bm{s}))$, which is compatible with the Gauss-Manin-Getzler connection.
\end{lemma}
Set $H(\bm{\tau},\bm{s}):=H(DR_{W, G})[[\bm{\tau},\bm{s}]]$. Following \cite{G24}, one can further construct a curved $A_\infty$ algebra $\mathfrak{A}(\bm{\tau},\bm{s}):=(H(\bm{\tau},\bm{s}), m_0, m_1, \ldots)$, which is $A_\infty$ quasi-isomorphic to $D\mathcal{R}(\bm{\tau},\bm{s})$ and is a miniversal deformation of the minimal model of $DR_{W, G}$. 

The idea of the above construction in \cite{G24} is using the tensor trick. Notice that an $A_\infty$ structure $m_0, m_1, \ldots$ on a vector space $V$ corresponds to a differential $\delta=\delta_0+\delta_1+\cdots$ on the coalgebra $T^\bullet(V)=\bigoplus_{i=1}^{\infty}V^{\otimes i}$. Suppose $m_0=0$ on $V$, $m_1=d$, and there is a special homotopy retraction

\[\begin{tikzpicture}
\matrix (a) [matrix of math nodes, row sep=3.5em, column sep=4em, text height=2ex, text depth=0.9ex]
{\big( V, d \big) & H(V),\quad\\};
\path[-latex,semithick]
(a-1-1) edge node[above,font=\scriptsize] {$p$} (a-1-2);
\path[latex-,semithick]
(a-1-1.-3) edge node[below,font=\scriptsize] {$i$}(a-1-2.-177);
\draw[-latex,semithick]
(a-1-1.-172) ++ (-1pt,0) arc (-40:-320:11pt) --  ++ (.8pt,-.8pt);
\node[left,outer sep=20pt,font=\scriptsize] at (a-1-1.-180) {$H$};
\end{tikzpicture}\]
Then the above homotopy retraction will induce the following  homotopy retraction 
\[\begin{tikzpicture}
\matrix (a) [matrix of math nodes, row sep=3.5em, column sep=4em, text height=2ex, text depth=0.9ex]
{\big( T^\bullet(V), \delta_1 \big) & T^\bullet H(V),\quad\\};
\path[-latex,semithick]
(a-1-1) edge node[above,font=\scriptsize] {$\mathbf{p}$} (a-1-2);
\path[latex-,semithick]
(a-1-1.-3) edge node[below,font=\scriptsize] {$\mathbf{i}$}(a-1-2.-177);
\draw[-latex,semithick]
(a-1-1.-172) ++ (-1pt,0) arc (-40:-320:11pt) --  ++ (.8pt,-.8pt);
\node[left,outer sep=20pt,font=\scriptsize] at (a-1-1.-180) {$\mathbf{H}$};
\end{tikzpicture}\]
Notice that $\delta=\delta_1+\cdots$ is a perturbation of $\delta_1$, we apply homological perturbation lemma on this homotopy retraction and obtain a perturbed  homotopy retraction
\[\begin{tikzpicture}
\matrix (a) [matrix of math nodes, row sep=3.5em, column sep=4em, text height=2ex, text depth=0.9ex]
{\big( T^\bullet(V), \delta \big) & \big(T^\bullet H(V), b\big),\quad\\};
\path[-latex,semithick]
(a-1-1) edge node[above,font=\scriptsize] {$\widetilde{\mathbf{p}}$} (a-1-2);
\path[latex-,semithick]
(a-1-1.-3) edge node[below,font=\scriptsize] {$\widetilde{\mathbf{i}}$}(a-1-2.-177);
\draw[-latex,semithick]
(a-1-1.-172) ++ (-1pt,0) arc (-40:-320:11pt) --  ++ (.8pt,-.8pt);
\node[left,outer sep=20pt,font=\scriptsize] at (a-1-1.-180) {$\widetilde{\mathbf{H}}$};
\end{tikzpicture}\]
Then $b$ corresponds to the $A_\infty$ structure on the minimal model $H(V)$, which coincides with that constructed by homotopy transform theorem. And $\widetilde{\mathbf{p}}$ and $\widetilde{\mathbf{i}}$ corresponds to the $A_\infty$ quasi-isomorphism between them. In our case, $V=D\mathcal{R}(\bm{\tau},\bm{s})$, and the original homotopy $H$ is constructed in \cite[Section 5.6]{Dyk}\footnote{In fact, \cite{Dyk} only consider the case $G=\<1\>$, but the homotopy $H$ is $G$-invariant, so it is easily generalized to general $G$.}. Notice that in our case, $\delta=\delta_1+\delta_2+\delta(\bm{\tau},\bm{s})$, where $\delta_1$ and $\delta_2$ correspond to the dg algebra structure of $DR_{W, G}$, and $\delta(\bm{\tau},\bm{s})$ corresponds to the miniversal deformation parametrized by $(\bm{\tau},\bm{s})$. The above argument can easily generalized to our setting since the differential and curvature part in the perturbation $\delta-\delta_1$ is small. Then we obtain a curved $A_\infty$ algebra  $\mathfrak{A}(\bm{\tau},\bm{s})$, which is $A_\infty$ quasi-isomorphic to $D\mathcal{R}(\bm{\tau},\bm{s})$. We denote the $A_\infty$ quasi-isomorphism by $F^*$
\begin{lemma}
	$F^*$ induces an isomorphism between $\hp^c_\bullet(\mathfrak{A}(\bm{\tau},\bm{s}))$ and $\hp^c_\bullet(D\mathcal{R}(\bm{\tau},\bm{s}))$, and it is compatible with the Gauss-Manin-Getzler connection.
\end{lemma}
\begin{proof}
	This is the functoriality of Gauss-Manin-Getzler connection, see \cite[Theorem 3.32]{Sheridan}\footnote{All the result in \cite{Sheridan} here and below is originally proved in the case without curvature, but they can be easily generalized to the curved case.}.
	\end{proof}

 \textit{ Proof of Proposition \ref{hpairing}}: Combing Lemma C. 3-5, it suffices to construct higher residue pairing on $\hp^c_\bullet(H(\bm{\tau},\bm{s}))$.  By Lemma \ref{properness}, $H(\bm{\tau},\bm{s})$ is finite dimensional. By \cite[Definition 5.33, Corollary 5.39]{Sheridan} and \cite[Proposition 2.6]{AT}, there exists a higher residue pairing structure $K_F$ on $\hp^\bullet(H(\bm{\tau},\bm{s}))$ which is compatible with the Gauss-Manin-Getzler connection $\nabla^{GM}$.

Furthermore, by \cite[Remark 5.26]{Sheridan}, $K_F|_{u=0}$ is the Mukai pairing on $\hh_\bullet(D\mathcal{R}(\bm{\tau},\bm{s}))$. So $\eta^B=K_F|_{\bm{s}=\bm{\tau}=u=0}$ is exactly the Mukai pairing on $\hh_\bullet(DR_{W, G})\simeq \hh_\bullet(MF_G(W))$, which is calculated in \cite[Corollary 4.1.3 and Theorem 4.2.1]{PV1}. 

Finally, for our purpose to match the invariants of A and B side, we normalize $K_F$ via a scaling $-m^2w_1w_2$, then we obtain the paring $K_F$ in Proposition \ref{hpairing}.

\section{Semisimplicity}
Via A(or B) model invariants, we can define the \textit{quantum product} as follows. Suppose $\{\phi_i\}$ is a basis of $\mathscr{H}_{W,G}$, and $\{\phi^i\}$ is the dual basis with respect to $\eta$. Define the quantum product $\star_{\bm{t}}$ as
\begin{equation}\label{big quantum product}
	\phi_i\star_{\bm{t}}\phi_j:=\sum_{k=1}^\mu\sum_{n\geq 0}\frac{1}{n!}\<\phi_k, \phi_i, \phi_j, \underbrace{\xi, \ldots, \xi}_{n}\>\cdot\phi^k,
\end{equation}
where $\xi=\sum_i t^i\phi_i$. We call a Landau-Ginzbrug theory is \textit{semisimple} if the algebra $(\mathscr{H}_{W,G}, \star_{\bm{t}})$ is semisimple for generic $\bm{t}$. 

In this section, we prove that the Polishchuk-Vaintrob theory of $(W=x^{mw_1}+y^{mw_2}, G)$ is semi-simple. The proof is a slightly generalization of the argument in \cite{FHS}. 

For simplifying the notation, our argument will be performed on B model side and consider $W=x^{mw_1}+y^{mw_2}, G=\Z_m$. 
Firstly suppose $mw_1=2$, then we have
\begin{enumerate}
	\item for $mw_2$ is odd, then $G=\<1\>$ and the semisimplicity in this case has been proved in \cite{HPVS}.
	\item for $mw_2$ is even, then $G=\<1\>$ or $G=\Z_2$. The case $G=G_W$ is solved in \cite{HPVS}. The case $G=\Z_2$ is proved to be equivariant to $(x^2y+y^n, \<1\>)$ in \cite{HLL2}, the semisimplicity of the latter is proved in \cite{HPVS}.
\end{enumerate}

In the remaining part we consider the case $mw_i\geq 3$, $i=1, 2$. Set $\{\phi_i\}_{1\leq i\leq \mu}$ is a basis of $\mathscr{H}_{W,\Z_m}$, $\{\phi^i\}_{1\leq i\leq \mu}$ is the dual basis with respect to $\eta^B$. We can set $\phi_i$ be of the form $1_a$ and $x^ay^b$ as in \eqref{standard form}.  Since semi-simplicity is an open condition, the LG theory is semsimple if it is semisimple after restricted to the slice $txy$. More explicitly, we set 
\begin{equation}\label{small quantum product}
	\phi_i\star_t\phi_j:=\sum_{k=1}^\mu\sum_{n\geq 0}\frac{t^n}{n!}\<\phi_k, \phi_i, \phi_j, \underbrace{xy, \ldots, xy}_{n}\>\cdot\phi^k.
\end{equation}
Especially $\star_t|_{t=0}=\star$. It suffices to prove the algebra $(\mathscr{H}_{W,\Z_m}, \star_t)$ is semisimple for $t\neq 0$.
To prove this, we consider the quantum Euler class which is defined by 
\begin{equation}\label{def of qec}
	\mathbf{E}(t):=\sum_{i=1}^\mu \phi_i\star_t \phi^i
\end{equation}
And the semisimplicity is
\begin{lemma}[\cite{Abrams}]\label{criterion for semisimple}
	The algebra $(\mathscr{H}_{W,G}, \star_t)$ is semisimple if and only if $\mathbf{E}(t)$ is a unit in it.
\end{lemma}
In order to compute $\mathbf{E}(t)$, it is enough to consider the invariants in \eqref{small quantum product} when $\phi_j=\phi_i$
\begin{lemma}\label{D.2}
\begin{equation}
		\mathbf{E}(t)={t^2\over 2}\sum_{i=1}^\mu\<\phi_i, \phi^i, x^{mw_1-2}y^{mw_2-2}, xy, xy\>\cdot 1+\mu x^{mw_1-2}y^{mw_2-2}
\end{equation}
\end{lemma}
\begin{proof}
	It is easy to see 
	\begin{equation*}
		\deg \phi_i+\deg \phi^i=2-\frac{2}{mw_1}-\frac{2}{mw_2}, \quad \deg xy=\frac{1}{mw_1}+\frac{1}{mw_2}.
	\end{equation*}
	Applying Lemma \ref{dim-B} , the invariant 
	$$\<\phi, \phi_i, \phi^i, \underbrace{xy, \ldots, xy}_{n}\>$$
	is nonzero only when
	\begin{equation*}
		\deg \phi=n\cdot \left(1-\frac{1}{mw_1}-\frac{1}{mw_2}\right), \quad \text{for} \quad n=0,1,2.
	\end{equation*}
	There are three cases:
	\begin{enumerate}
		\item if $n=0$, then $\phi=1$, and $\<1, \phi_i, \phi^i\>=1$.
		\item if $n=1$, then $\phi$ should be twisted acceding to Lemma \ref{intdeg-B}. By $G_W$-invariance, $\<\phi, \phi_i, \phi^i, xy\>=0$.
		\item if $n=2$, then $\phi=x^{mw_1-2}y^{mw_2-2}$ and the invariant becomes 
		$$\<\phi_i, \phi^i, x^{mw_1-2}y^{mw_2-2}, xy,  xy\>.$$
	\end{enumerate}
	Then the lemma follows from \eqref{small quantum product} and \eqref{def of qec}.
\end{proof}
We will calculate the invariant $\<\phi_i, \phi^i, x^{mw_1-2}y^{mw_2-2}, xy, xy\>$. For technical reason, we will assume $W\neq x^3+y^3$ in the following unless Theorem \ref{semisimple theorem}
\begin{lemma}\label{basic inv}
	$$\<xy, x^{mw_1-3}y^{mw_2-3}, x^{mw_1-2}y^{mw_2-2}, xy, xy\>=\frac{1}{m^2w_1w_2}.$$
\end{lemma}
\begin{proof}
	After trasforming to the A model via Theorem \ref{main thm}, the above invariant will  satisfy concavity condition and  can be computed via the same argument as in \cite[Section 4]{FHS} with the help of computer. Here we give a different proof.
	
	 Since all the insertions are untwisted, by Lemma \ref{emb-B}, we can calculate the above invariant in $(W, \<1\>)$. Notice that $\mathscr{H}_{W, \<1\>}=Jac(W)$ as a ring. By Proposition \ref{WDVVeq-B}, we have
	\begin{align*}
		&\<x\star y, x^{mw_1-3}y^{mw_2-3}, x^{mw_1-2}y^{mw_2-2}, xy, xy\>\\
		=&\<x\star x^{mw_1-3}y^{mw_2-3}, y, x^{mw_1-2}y^{mw_2-2}, xy, xy\>+\<y\star x^{mw_1-2}y^{mw_2-2}, x, x^{mw_1-3}y^{mw_2-3}, xy, xy\>\\
&-\<x^{mw_1-2}y^{mw_2-2}\star x^{mw_1-3}y^{mw_2-3}, x, y,  xy, xy\>+S\\
=&\<x^{mw_1-2}y^{mw_2-3}, y, x^{mw_1-2}y^{mw_2-2}, xy, xy\>+S,
	\end{align*}
	here $S$ is the sum of lower terms. Using Lemma \ref{dim-B} and Lemma \ref{intdeg-B}, one can prove that $S=0$. For example, one summand of $S$ is 
	$$\<x, y, xy, \phi\>\cdot\<x^{mw_1-3}y^{mw_2-3}, x^{mw_1-2}y^{mw_2-2}, xy, \phi^\vee\>,$$
	by Lemma \ref{dim-B} and Lemma \ref{intdeg-B}, we have $\phi=x^{mw_1-4}y^{2mw_2-4}$ or $x^{2mw_1-4}y^{mw_2-4}$, both vanish.  
	
	Now we calculate $\<x^{mw_1-2}y^{mw_2-3}, y, x^{mw_1-2}y^{mw_2-2}, xy, xy\>$.  By a similar argument as above, we have 
	\begin{align*}
		&\<x\star y, x^{mw_1-2}y^{mw_2-3}, y, x^{mw_1-2}y^{mw_2-2}, xy\>\\
		=&\<x\star x^{mw_1-2}y^{mw_2-3}, y, x^{mw_1-2}y^{mw_2-2}, xy, xy\>+\<y\star x^{mw_1-2}y^{mw_2-2}, x, x^{mw_1-2}y^{mw_2-3}, y, xy\>\\
&-\<x^{mw_1-2}y^{mw_2-2}\star x^{mw_1-2}y^{mw_2-3}, x, y,  y, xy\>+S\\
=&\<x, x^{mw_1-2}y^{mw_2-3}, xy, x^{mw_1-2}\>\cdot \<y, x^{mw_1-2}y^{mw_2-2}, y, y^{mw_2-2}\>.
	\end{align*}
By \cite[Proposition 6.8]{HLSW}, $\<y, x^{mw_1-2}y^{mw_2-2}, y, y^{mw_2-2}\>=\frac{1}{mw_2}$. And by Proposition \ref{WDVVeq-B},
\begin{align*}
	&\<x, x^{mw_1-2}y^{mw_2-3}, x\star y, x^{mw_1-2}\>\\
	=&\<x, x^{mw_1-2}y^{mw_2-3}\star y, x, x^{mw_1-2}\>+\<x, x^{mw_1-2}y^{mw_2-3},  y,x\star x^{mw_1-2}\>\\
	&-\<x, x^{mw_1-2}y^{mw_2-3}\star x^{mw_1-2}, x, y\>\\
	=&\<x, x^{mw_1-2}y^{mw_2-2}, x, x^{mw_1-2}\>=\frac{1}{mw_1}.
\end{align*}
\end{proof}
\begin{lemma}\label{D.4}Suppose $\phi_i, \phi^i\neq 1$ or $x^{mw_1-2}y^{mw_2-2}$,
	\[
\<\phi_i, \phi^i, x^{mw_1-2}y^{mw_2-2}, xy, xy\>=
\begin{dcases}  \frac{1}{m^2w_1w_2},&\text{if $\phi_i$ is untwisted},\\
 -\frac{1}{m^2w_1w_2},\quad &\text{if $\phi_i$ is twisted.}
\end{dcases}
\]
\end{lemma}
\begin{proof}
	Firstly we suppose $\phi_i$ is untwisted, if  $\phi_i$ or $\phi^i$ admits a factor $xy$. WLOG, we assume $\phi_i=xy\star \phi'$. By Proposition \ref{WDVVeq-B}, we have
	\begin{align*}
		&\<\phi_i, \phi^i, x^{mw_1-2}y^{mw_2-2}, xy, xy\>=\<xy\star \phi', \phi^i, x^{mw_1-2}y^{mw_2-2}, xy, xy\>\\
		=&\<\phi', \phi^i, xy\star x^{mw_1-2}y^{mw_2-2}, xy, xy\>+\<xy, \phi^i\star \phi', x^{mw_1-2}y^{mw_2-2}, xy, xy\>\\
		&-\<xy, \phi', \phi^i\star x^{mw_1-2}y^{mw_2-2}, xy, xy\>+S\\
		=&\<xy, x^{mw_1-3}y^{mw_2-3}, x^{mw_1-2}y^{mw_2-2}, xy, xy\>+S.
	\end{align*}
	Here $S$ is a sum of lower terms, which is vanishing by a similar argument as in the proof of Lemma \ref{basic inv}. By Lemma \ref{basic inv}, we have
	\begin{equation*}
		\<\phi_i, \phi^i, x^{mw_1-2}y^{mw_2-2}, xy, xy\>=\<xy, x^{mw_1-3}y^{mw_2-3}, x^{mw_1-2}y^{mw_2-2}, xy, xy\>=\frac{1}{m^2w_1w_2}.
	\end{equation*}
    If $\phi_i$ and $\phi^i$ does not contain a factor $xy$, then $\phi_i=x^{mw_1-2}$, $\phi^i=y^{mw_2-2}$. We have
	\begin{align*}
		&\<x^{mw_1-2}, y^{mw_2-2}, x^{mw_1-2}y^{mw_2-2}, xy, xy\>=\<x\star x^{mw_1-3}, y^{mw_2-2}, x^{mw_1-2}y^{mw_2-2}, xy, xy\>\\
		=&\<x^{mw_1-3}, x\star y^{mw_2-2}, x^{mw_1-2}y^{mw_2-2}, xy, xy\>+\<x, y^{mw_2-2}, x^{mw_1-3}\star x^{mw_1-2}y^{mw_2-2}, xy, xy\>\\
		&-\<x, x^{mw_1-3}, y^{mw_2-2}\star x^{mw_1-2}y^{mw_2-2}, xy, xy\>+S\\
		=&\<x^{mw_1-3}, x\star y^{mw_2-2}, x^{mw_1-2}y^{mw_2-2}, xy, xy\>+S.
	\end{align*}
	Here $S$ is a sum of lower terms, which is vanishing. Then we go back to the case above.
    
	Now suppose $\phi_i$ is twisted. By Proposition \ref{WDVVeq-B}, we have
	\begin{align*}
		&\<\phi_i, \phi^i, x^{mw_1-2}y^{mw_2-2}, xy, xy\>=\<\phi_i, \phi^i, xy\star x^{mw_1-3}y^{mw_2-3}, xy, xy\>\\
		=&\<xy\star\phi_i, \phi^i,  x^{mw_1-3}y^{mw_2-3}, xy, xy\>+\<\phi_i, \phi^i\star x^{mw_1-3}y^{mw_2-3}, xy, xy, xy\>\\
		&-\<\phi_i\star \phi^i, xy, x^{mw_1-3}y^{mw_2-3}, xy, xy\>+S\\
		=&-\<x^{mw_1-2}y^{mw_2-2}, xy, x^{mw_1-3}y^{mw_2-3}, xy, xy\>+S.
	\end{align*}
	Again by a similar argument as in the proof of Lemma \ref{basic inv}, $S=0$. By Lemma \ref{basic inv}, we have
	\begin{equation*}
		\<\phi_i, \phi^i, x^{mw_1-2}y^{mw_2-2}, xy, xy\>=-\<xy, x^{mw_1-3}y^{mw_2-3}, x^{mw_1-2}y^{mw_2-2}, xy, xy\>=-\frac{1}{m^2w_1w_2}.
	\end{equation*}
\end{proof}
By Lemma \ref{D.2} and Lemma \ref{D.4}, we have
\begin{proposition}
	\begin{equation}\label{qec:explicit form}
		\mathbf{E}(t)={t^2\over 2}\frac{\mu-2m}{m^2w_1w_2}\cdot 1+\mu x^{mw_1-2}y^{mw_2-2}
\end{equation}
\end{proposition}

In the following, we will calculate the operator $\mathbf{E}(t)\star_t$. By Lemma \ref{metric axiom-B}, $1\star_t \phi=\phi$ for any $\phi\in \mathscr{H}_{W, G}$. It suffices to calculate the operator  $x^{mw_1-2}y^{mw_2-2}\star_t$.
\begin{lemma}\label{D.6}
	The invariant $\<x^{mw_1-2}y^{mw_2-2}, \phi_i, \phi_j, \underbrace{xy, \ldots, xy}_{n}\>$ does not vanish only if it satisfies one of the following conditions:
	\begin{enumerate}
		\item $n=0$, $\phi_i=\phi_j=1$.
		\item $n=2$, $\phi_i=\phi^j$.
		\item $n=4$, $\phi_i=\phi_j=x^{mw_1-2}y^{mw_2-2}$.
	\end{enumerate}
\end{lemma}
\begin{proof}
	Again, the result follows from Lemma \ref{intdeg-B}, Lemma \ref{dim-B}
and the $G_W$ -invariance property. In fact, if the above invariant does not vanish, the degree formula shows
\begin{equation*}
	n\left(1-\frac{1}{mw_1}-\frac{1}{mw_2}\right)=\deg \phi_i+\deg \phi_j\leq 4\left(1-\frac{1}{mw_1}-\frac{1}{mw_2}\right) 
\end{equation*}
So $n \leq 4$. Let us discuss in cases. 
\begin{enumerate}
	\item  If $n = 0$ or $n = 4$, the result follows from the fact $0\leq \deg \phi\leq 2\left(1-\frac{1}{mw_1}-\frac{1}{mw_2}\right)$.
	\item If $n=1$, suppose $\phi_i=x^{k_1}y^{l_1}$, $\phi_j=x^{k_2}y^{l_2}$, Lemma \ref{dim-B} tells that 
	$$\frac{k_1+k_2+1}{mw_1}+\frac{l_1+l_2+1}{mw_2}=1.$$
	Meanwhile Lemma \ref{intdeg-B} implies that 
	$$\frac{k_1+k_2+1}{mw_1}\in \Z, \quad \frac{l_1+l_2+1}{mw_2}\in \Z.$$
	This contradicts to the fact $k_1+k_2\geq 0$ and $l_1+l_2\geq 0$.
	\item If $n=3$, via a similar argument as the case $n=1$, a contradiction happen since $0\leq k_1+k_2\leq 2mw_1-4$ and $0\leq l_1+l_2\leq 2mw_2-4$.
	\item If $n=2$, the selection rule implies if $\phi_i\in \mathscr{H}_g$, then $\phi_j$
must be in $\mathscr{H}_{g^{-1}}$. Furthermore, when both $\phi_i$
, $\phi_j$ are broad elements, the $G_W$-invariance
property guarantees that they must be dual to each other.
\end{enumerate}
\end{proof}

By Proposition \ref{WDVVeq-B}, we have
\begin{align*}
	&\<x^{mw_1-2}y^{mw_2-2}, x^{mw_1-2}y^{mw_2-2}, x^{mw_1-2}y^{mw_2-2}, \underbrace{xy, \ldots, xy}_{4}\>\\
	=&\<x^{mw_1-2}y^{mw_2-2}, x^{mw_1-2}y^{mw_2-2}, xy\star x^{mw_1-3}y^{mw_2-3}, \underbrace{xy, \ldots, xy}_{4}\>\\
	=&\<xy\star x^{mw_1-2}y^{mw_2-2}, x^{mw_1-2}y^{mw_2-2},  x^{mw_1-3}y^{mw_2-3}, \underbrace{xy, \ldots, xy}_{4}\>\\
	&+\<x^{mw_1-2}y^{mw_2-2}, x^{mw_1-2}y^{mw_2-2}\star x^{mw_1-3}y^{mw_2-3}, xy, \underbrace{xy, \ldots, xy}_{4}\>\\
	&-\<x^{mw_1-2}y^{mw_2-2}\star x^{mw_1-2}y^{mw_2-2}, xy, x^{mw_1-3}y^{mw_2-3}, \underbrace{xy, \ldots, xy}_{4}\>+S\\
	=&S.
\end{align*}
Here $S$ is a sum of lower term. Using Lemma \ref{dim-B}, Lemma \ref{intdeg-B} and Lemma \ref{GI_B}, one can check that $S=6(\<x^{mw_1-2}y^{mw_2-2}, x^{mw_1-3}y^{mw_2-3}, xy, xy, xy\>)^2$. So by Lemma \ref{basic inv},
\begin{equation}\label{D.5}
	\<x^{mw_1-2}y^{mw_2-2}, x^{mw_1-2}y^{mw_2-2}, x^{mw_1-2}y^{mw_2-2}, \underbrace{xy, \ldots, xy}_{4}\>=\frac{6}{m^4w_1^2w_2^2}
\end{equation}
According to \eqref{small quantum product}, Lemma \ref{D.4}, Lemma \ref{D.6} and \eqref{D.5}, we have
\begin{proposition}\label{D.7}
	\[
x^{mw_1-2}y^{mw_2-2}\star_t \phi=
\begin{dcases}  x^{mw_1-2}y^{mw_2-2},&\text{if $\phi=1$},\\
 \frac{t^4}{4m^4w_1^2w_2^2}\cdot 1,\quad &\text{if $\phi=x^{mw_1-2}y^{mw_2-2}$},\\
 -\frac{t^2}{2m^2w_1w_2}\cdot \phi,\quad &\text{if $\phi$ is twisted},\\
 \frac{t^2}{2m^2w_1w_2}\cdot \phi,\quad &\text{otherwise}.
\end{dcases}
\]
\end{proposition}
\begin{theorem}\label{semisimple theorem}
	For $(W, G )=(x^{mw_1}+y^{mw_2}, \Z_m)$, the algebra $(\mathscr{H}_{W,G}, \star_t)$ is semisimple when $t\neq 0$.
\end{theorem}
\begin{proof}
	Suppose $W\neq x^3+y^3$. Set $H$ be the subspace of $\mathscr{H}_{W,G}$ spanned by $1$ and $x^{mw_1-2}y^{mw_2-2}$. Consider the splitting $\mathscr{H}_{W,G}=H\oplus H^\bot$, where $H^\bot$ is the orthogonal complement of $H$. Using \eqref{qec:explicit form} and Proposition \ref{D.7}, we know that $\mathbf{E}(t)\star_t$ acts on narrow and broad part of $H^\bot$ both as nonvanishing scaling.  The operator $\mathbf{E}(t)\star_t$  on $H$ with the basis $\{1, x^{mw_1-2}y^{mw_2-2}\}$ is given by the matrix
	$$\left(
		\begin{matrix}
 {t^2\over 2}\frac{\mu-2m}{m^2w_1w_2} &  \frac{t^4}{4}\frac{\mu}{m^4w_1^2w_2^2} \\
 \mu &  {t^2\over 2}\frac{\mu-2m}{m^2w_1w_2}
 \end{matrix}
	\right)$$
	So $\det (\mathbf{E}(t)\star_t)\neq 0$, for $t\neq 0$, $\mathbf{E}(t)$ is a unit in the algebra $(\mathscr{H}_{W,G}, \star_t)$. By Lemma \ref{criterion for semisimple}, $(\mathscr{H}_{W,G}, \star_t)$ is semisimple.
	
	For $W=x^3+y^3$, if $G=\<1\>$, the semisimplicity is proved in \cite{HPVS}. If $G=\Z_3$, the semisimplity can still be proved via Lemma \ref{criterion for semisimple}. One can calculate the operator $\mathbf{E}(t)\star_t$ via the WDVV reconstruction in Section \ref{WDVV reconstruction}, we list the result below and omit the detail.
	\begin{align*}
	&\mathbf{E}(t)=	\mathbf{E}(t)\star_t 1=-\frac{t^2}{9}\cdot1+4xy,\\
	&\mathbf{E}(t)\star_t xy=\frac{t^4}{81}\cdot1-\frac{t^2}{9}\cdot xy,\\
	&\mathbf{E}(t)\star_t 1_a=-\frac{t^2}{3}\cdot 1_a, \quad a=1,2.
	\end{align*}
	One can check that $\det(\mathbf{E}(t))\star_t\neq 0$, when $t\neq 0$.
\end{proof}
\end{appendices}


\vskip .2in
\noindent


\begin{thebibliography}{9999}

\bibitem{AGV} D. Abramovich, T. Graber and A. Vistoli, Gromov-Witten theory of Deligne-Mumford stacks, Amer. J. Math. {\bf 130} (2008), no.~5, 1337--1398; MR2450211

\bibitem{Abrams}L. Abrams, The quantum Euler class and the quantum cohomology of the Grassmannians, Israel J. Math. {\bf 117} (2000), 335--352; MR1760598



\bibitem{AT}L. Amorim and J. Tu, Categorical primitive forms of Calabi-Yau $A_\infty$-categories with semi-simple cohomology, Selecta Math. (N.S.) {\bf 28} (2022), no.~3, Paper No. 54, 44 pp.; MR4402176

\bibitem{BR}A. Basalaev and A. Rarovskii, Orbifold Saito theory of A and D type singularities, J. Singul. {\bf 30} (2026), 61--80; MR5127077

\bibitem{BHe}
P.~Berglund and M.~Henningson,
P. Berglund and M. Henningson, Landau-Ginzburg orbifolds, mirror symmetry and the elliptic genus, Nuclear Phys. B {\bf 433} (1995), no.~2, 311--332; MR1310310

\bibitem{BH}
P.~Berglund and T.~H\"ubsch,
A generalized construction of mirror manifolds,
Nuclear Phys. B \textbf{393} (1993),
377--391.

\bibitem{CLT}A. C\u ald\u araru, S. Li and J. Tu, Categorical primitive forms and Gromov-Witten invariants of $A_n$ singularities, Int. Math. Res. Not. IMRN {\bf 2021}, no.~24, 18489--18519; MR4365994

\bibitem{CT} A.C\u ald\u araru and J. Tu, Effective Categorical Enumerative Invariants,	arXiv:2404.01499 [math.AG]

\bibitem{CLL}H.-L. Chang, J. Li and W.-P. Li, Witten's top Chern class via cosection localization, Invent. Math. {\bf 200} (2015), no.~3, 1015--1063; MR3348143

\bibitem{C04} Crainic, Marius, On the perturbation lemma, and deformations. \emph{arXiv preprint math/0403266} (2004). 

\bibitem{Dyk} T. Dyckerhoff, Compact generators in categories of matrix factorizations, Duke Math. J. {\bf 159} (2011), no.~2, 223--274; MR2824483










\bibitem{FHS} A. Francis, W. He, Y. Shen, Semisimple FJRW theory of polynomials with two variables, arXiv:2302.10129v3 [math.AG]

\bibitem{FJR} H. Fan, T.~J. Jarvis and Y. Ruan, The Witten equation, mirror symmetry, and quantum singularity theory, Ann. of Math. (2) {\bf 178} (2013), no.~1, 1--106; MR3043578

\bibitem{G93}E. Getzler, Cartan homotopy formulas and the Gauss-Manin connection in cyclic homology, in {\it Quantum deformations of algebras and their representations (Ramat-Gan, 1991/1992; Rehovot, 1991/1992)}, 65--78, Israel Math. Conf. Proc., 7, Bar-Ilan Univ., Ramat Gan, ; MR1261901

\bibitem{G24}E. Getzler, Higher holonomy for curved $L-\infty$-algebras 1: simplicial methods, 	arXiv:2408.11157 [math.AT]


\bibitem{Givental}A.~B. Givental, Semisimple Frobenius structures at higher genus, Internat. Math. Res. Notices {\bf 2001}, no.~23, 1265--1286; MR1866444

\bibitem{Gue1}J. Gu$\acute{e}$r$\acute{e}$, A Landau-Ginzburg mirror theorem without concavity, Duke Math. J. {\bf 165} (2016), no.~13, 2461--2527; MR3546967

\bibitem{Gue}J. Gu$\acute{e}$r$\acute{e}$, Equivariant Landau-Ginzburg mirror symmetry, Ann. Sci. \'Ec. Norm. Sup\'er. (4) {\bf 56} (2023), no.~1, 243--256; MR4637131

\bibitem{G63} M. Gerstenhaber, The cohomology structure of an associative ring, Ann. of Math. (2) {\bf 78} (1963), 267--288; MR0161898

\bibitem{HLL}W. He, S. Li and Y. Li, $G$-twisted braces and orbifold Landau-Ginzburg models, Comm. Math. Phys. {\bf 373} (2020), no.~1, 175--217; MR4050094


\bibitem{HLL2}W. He, S. Li and Y. Li, Unfolding of orbifold LG B-models: a case study, Pure Appl. Math. Q. {\bf 14} (2018), no.~3-4, 443--465; MR4047405

\bibitem{HLSW} W. He, S.Li, Y. Shen and R. Webb, Landau-Ginzburg mirror symmetry conjecture, J. Eur. Math. Soc. (JEMS) {\bf 24} (2022), no.~8, 2915--2978; MR4416593

\bibitem{HPVS} W. He, A. Polishchuk, Y. Shen, and A. Vaintrob, A Landau-Ginzburg mirror theorem via matrix factorizations, J. Reine Angew. Math. {\bf 794} (2023), 55--100; MR4529409

\bibitem{Krawitz} M.Krawitz, FJRW rings and Landau-Ginzburg mirror symmetry, 	arXiv:0906.0796 [math.AG]

\bibitem{KL}Y.-H. Kiem and J. Li, Quantum singularity theory via cosection localization, J. Reine Angew. Math. {\bf 766} (2020), 73--107; MR4145203

\bibitem{KM} M. Kontsevich and Y.~I. Manin, Gromov-Witten classes, quantum cohomology, and enumerative geometry, Comm. Math. Phys. {\bf 164} (1994), no.~3, 525--562; MR1291244

\bibitem{Kon}M. Kontsevich, Deformation quantization of Poisson manifolds, Lett. Math. Phys. {\bf 66} (2003), no.~3, 157--216; MR2062626



\bibitem{KS} M. Kontsevich and Y.~S. Soibelman, Homological mirror symmetry and torus fibrations, in {\it Symplectic geometry and mirror symmetry (Seoul, 2000)}, 203--263, World Sci. Publ., River Edge, NJ, ; MR1882331

\bibitem{LLS} C. Li, S. Li and K. Saito, Primitive forms via polyvector fields, 	arXiv:1311.1659 [math.AG]

\bibitem{LLSS} C. Li, S. Li, K. Saito and Y. Shen, Mirror symmetry for exceptional unimodular singularities, J. Eur. Math. Soc. (JEMS) {\bf 19} (2017), no.~4, 1189--1229; MR3626554

\bibitem{LW}S. Li and H. Wen, On the $L^2$-Hodge theory of Landau-Ginzburg models, Adv. Math. {\bf 396} (2022), Paper No. 108165, 48 pp.; MR4358541

\bibitem{L13} Jean-Louis. Loday, "Cyclic homology." Vol. 301. Springer Science  Business Media (2013)





\bibitem{Pol}A. Polishchuk, Private communication

\bibitem{PV3} A. Polishchuk and A. Vaintrob, Matrix factorizations and singularity categories for stacks, Ann. Inst. Fourier (Grenoble) {\bf 61} (2011), no.~7, 2609--2642; MR3112502



\bibitem{PV1} A. Polishchuk and A. Vaintrob, Chern characters and Hirzebruch-Riemann-Roch formula for matrix factorizations, Duke Math. J. {\bf 161} (2012), no.~10, 1863--1926; MR2954619

\bibitem{PV2}A. Polishchuk and A. Vaintrob, Matrix factorizations and cohomological field theories, J. Reine Angew. Math. {\bf 714} (2016), 1--122; MR3491884

\bibitem{Saito}K. Saito, Primitive forms for a universal unfolding of a function with an isolated critical point, J. Fac. Sci. Univ. Tokyo Sect. IA Math. {\bf 28} (1981), no.~3, 775--792 (1982); MR0656053

\bibitem{Seg} E.~P. Segal, The closed state space of affine Landau-Ginzburg B-models, J. Noncommut. Geom. {\bf 7} (2013), no.~3, 857--883; MR3108698

\bibitem{Seidel} P.Seidel,P. Seidel, Homological mirror symmetry for the quartic surface, Mem. Amer. Math. Soc. {\bf 236} (2015), no.~1116, vi+129 pp.; MR3364859



\bibitem{SW11}A.~V. Shepler and S.~J. Witherspoon, Quantum differentiation and chain maps of bimodule complexes, Algebra Number Theory {\bf 5} (2011), no.~3, 339--360; MR2833794

\bibitem{Sheridan} N. Sheridan, Formulae in noncommutative Hodge theory, J. Homotopy Relat. Struct. {\bf 15} (2020), no.~1, 249--299; MR4062886

\bibitem{Shk}D.~L. Shklyarov, Matrix factorizations and higher residue pairings, Adv. Math. {\bf 292} (2016), 181--209; MR3464022

\bibitem{Shk2}D.~L. Shklyarov, Non-commutative Hodge structures: towards matching categorical and geometric examples, Trans. Amer. Math. Soc. {\bf 366} (2014), no.~6, 2923--2974; MR3180736

\bibitem{Teleman} C. Teleman, The structure of 2D semi-simple field theories, Invent. Math. {\bf 188} (2012), no.~3, 525--588; MR2917177

\bibitem{Tu1}J. Tu, Categorical Saito theory, I: a comparison result, Adv. Math. {\bf 383} (2021), Paper No. 107683, 32 pp.; MR4232553

\bibitem{Tu2}J. Tu, Categorical Saito theory, II: Landau-Ginzburg orbifolds, Adv. Math. {\bf 384} (2021), Paper No. 107744, 36 pp.; MR4246098

\bibitem{VG95}A.~A. Voronov and M. Gerstenhaber, Funct. Anal. Appl. {\bf 29} (1995), no.~1, 1--5; translated from Funktsional. Anal. i Prilozhen. {\bf 29} (1995), no.~1, 1--6, 96; MR1328534

  \end{thebibliography}
  \end{document}